\documentclass[reqno,a4paper,11pt,oneside]{amsart}
\usepackage{fullpage}
\usepackage{pdflscape}

\usepackage[x11names]{xcolor} 

\usepackage[T1]{fontenc}
\usepackage[utf8]{inputenc} 

\usepackage{amsfonts,amsmath,amssymb}
\usepackage[fleqn]{mathtools}
\usepackage{float}
\usepackage{bm}
\usepackage{upgreek}
\usepackage{slashed}
\usepackage{accents}
\usepackage{youngtab}

\usepackage[ddmmyyyy]{datetime}

\usepackage[%
backend=bibtex8,
style=numeric,
giveninits=true,
doi=true,
url=true,
isbn=false,
maxnames=5
]{biblatex}
\AtEveryBibitem{%
	\clearfield{note}%
}
\renewbibmacro{in:}{}
 
\bibliography{biblio}

\usepackage{tikz}
\usepackage{graphicx}
\usepackage[all]{xy}
\usepackage{array}
\usepackage{scalerel}
\usepackage{multirow}
\usepackage[shortlabels]{enumitem}
\usepackage{caption}
\usepackage{hyperref}

\usepackage{amsthm}
\theoremstyle{plain}
\newtheorem{thm}{Theorem}[section]
\newtheorem*{thm*}{Theorem}
\newtheorem{lem}[thm]{Lemma}
\newtheorem{prop}[thm]{Proposition}
\newtheorem{cor}[thm]{Corollary}
\theoremstyle{definition}
\newtheorem{defn}[thm]{Definition}

\theoremstyle{remark}
\newtheorem{rem}[thm]{Remark}

\numberwithin{equation}{section}
\newcommand{\parderv}[2] {\frac{\partial #1}{\partial #2}}

\renewcommand{\d} {\mathrm{d}}

\newcommand{\wh} [1]{\widehat{#1}}
\newcommand{\wt} [1]{\widetilde{#1}}

\newcommand{\mbf} [1]{\mathbf{#1}}

\newcommand{\mc} [1]{\mathcal{#1}}

\renewcommand{\i} {\mathrm{i}}
\newcommand{\e} {\mathrm{e}}

\renewcommand{\bigwedge}{\scaleobj{1.2}{\wedge}}

\renewcommand{\bigodot}{\scaleobj{1.2}{\odot}}
\newcommand{\bigcircledcirc}{\scaleobj{1.2}{\scalerel*{\circledcirc}{\odot}}}
\newcommand{\lpl}{
	\mbox{$
		\begin{picture}(12.7,8)(-.5,-1)
			\put(2,0.2){$+$}
			\put(6.2,2.8){\oval(8,8)[l]}
		\end{picture}$}}

\newcommand{\vol} {\mathsf{vol}}
\newcommand{\Riem} {\mathsf{R}}
\newcommand{\Weyl} {\mathsf{W}}
\newcommand{\Ric} {\mathsf{Ric}}
\newcommand{\Sc} {\mathsf{Sc}}

\newcommand{\Rho} {\mathsf{P}}

\newcommand{\Cot} {\mathsf{Y}}

\DeclareMathOperator{\Ima}{Im}
\newcommand{\End} {\mathrm{End}}
\newcommand{\Hom} {\mathrm{Hom}}
\newcommand{\Ann} {\mathrm{Ann}}

\newcommand{\Cl}{\mathcal{C}\ell}

\newcommand{\R} {\mathbf{R}}
\newcommand{\C} {\mathbf{C}}
\newcommand{\GL} {\mathbf{GL}}
\newcommand{\SL} {\mathbf{SL}}

\newcommand{\SO}{\mathbf{SO}}
\newcommand{\Spin} {\mathbf{Spin}}

\begin{document}

	\title
	{Spinors on conformal Patterson--Walker spaces}

	\begin{abstract}
		We provide an explicit description of the prolongation of the twistor equation on irreducible spinor fields of valence two in even dimensions. In particular, we establish a one-to-one correspondence between solutions thereof and sections of the Cartan square of the spin tractor bundle that are parallel with respect to a (modified) tractor connection.
		
		As an application, we show that if a projective manifold is metrisable, its (weighted) cotangent bundle admits a twistor two-spinor with respect to its Patterson--Walker conformal extension, and we characterise those twistor two-spinors that arise in this way.
		
		In addition, polynomial solutions of the zero-rest-mass field equation on Patterson--Walker geometries are shown to arise from projectively invariant data. We construct a class of zero-rest-mass fields of valence two from arbitrary weighted projective potentials. This is then generalised to higher valence in the projectively flat case. Congruences of projective geodesics are shown to give rise to zero-rest-mass fields.
	\end{abstract}
	
	
	\author{Arman Taghavi-Chabert}\address{Department of Geometry, Faculty of Mathematics and Computer Science, University of {\L}\'{o}d\'{z}, Stefana Banacha 22, 90-238 {\L}\'{o}d\'{z}, Poland}\email{arman.taghavi.chabert@wmii.uni.lodz.pl}
	
	\subjclass[2020]{Primary 53C18, 53A20, 53C27, 53C50, 58J70; Secondary 53C28, 53B30}
	\keywords{conformal geometry, projective geometry, Patterson--Walker geometry, pure spinors, BGG operators}
	
	\maketitle

	\section{Introduction}
The present article is concerned with spinor fields as sections of tensor products of irreducible spinor bundles on even-dimensional conformal manifolds. More specifically, we shall deal with solutions to the twistor equation and, to a lesser extent, the zero-rest-mass field equations, both of which are conformally invariant and of fundamental importance in mathematical and theoretical physics, inasmuch as they are concerned with the geometry of light rays and the propagation of massless particles in vacuum.

Historically, the \emph{twistor equation}, also referred to as the \emph{conformal Killing spinor equation}, made its debut in Penrose's early work  on twistor theory \cite{Penrose1967,Penrose1968,Penrose1973}, a theory aimed at unifying general relativity and quantum mechanics. Eschewing the two-spinor formalism in which it was originally given, this is a first-order geometric differential equation on a section $\sigma$ of one of the chiral spinor bundles $S_\pm$ over a four-dimensional Lorentzian manifold $(M,g)$ and takes the form
\begin{align*}
	\nabla_{v} \sigma +  \tfrac{1}{4} v \cdot \slashed{\nabla} \sigma  & = 0 \, , & \mbox{for all $v \in \Gamma(T M)$.}
\end{align*}
Here $\nabla$ is the Levi-Civita connection, $\slashed{\nabla}$ is its associated Weyl--Dirac operator and $\cdot$ denotes the Clifford multiplication of vector fields on spinors. This equation turns out to be conformally invariant, and for this reason, we shall substitute a conformal structure $\mbf{c}$ for the metric $g$.

Less well-known is the twistor equation on higher-valence spinors, that is, sections $\sigma$ of $\bigodot^\ell S_\pm$, the $\ell$-th symmetric power of one of the irreducible spinor bundles $S_\pm$, that satisfy
\begin{align*}
	\left. \nabla_{v} \sigma +  \tfrac{\ell}{2(\ell+1)} v \cdot \slashed{\nabla} \sigma \right|_{\bigodot^{\ell} S_\pm} & = 0 \, , & \mbox{for all $v \in \Gamma(T M)$.}
\end{align*}
Here, $\left. \cdot \right|_{\bigodot^{\ell} S_\pm}$ denotes the projection onto the $\bigodot^{\ell} S_\pm$-part of the bundle $S_\pm \otimes \bigodot^{\ell-1} S_\pm$. Solutions thereof were originally referred to as \emph{Killing spinors}, a terminology that we will not follow in order to avoid any confusion with different spinor equations of the same name. Instead, we shall refer to these as \emph{twistor $\ell$-spinors}. For $\ell=2$, solutions to the twistor equation, i.e.\ satisfying 
\begin{align*}
	\left. \nabla_{v} \sigma + \tfrac{1}{3} v \cdot \slashed{\nabla} \sigma \right|_{\bigodot^2 S_\pm} & = 0 \, , & \mbox{for all $v \in \Gamma(T M)$,}
\end{align*}
have played an equally, if not more, important r\^{o}le in differential geometry and mathematical physics. This is due to the fact that a symmetric two-spinor can be viewed as an (anti-)self-dual two-form via the correspondence $\bigwedge^2_\pm \C \otimes T^* M \otimes \mc{E}[3] \cong \bigodot^2 S_\pm$ --- here, $\mc{E}[w]$ denotes the bundle of conformal densities of weight $w$ --- and thus, as a weighted endomorphism of the tangent bundle. The twistor equation in this case then reduces to the \emph{conformal Killing--Yano equation} on (anti-)self-dual two-forms
\begin{align*}
	\nabla_{v} F - \tfrac{1}{3} v \lrcorner \d^\nabla F + \tfrac{1}{3} g(v,\cdot) \wedge \delta^\nabla F & = 0 \, , & \mbox{for any $v \in \Gamma(T M)$,}
\end{align*}
where $\d^\nabla$ and $\delta^\nabla$ are the exterior derivative and codifferential operators coupled with the Levi-Civita connection. When the (anti-)self-dual Weyl tensor does not vanish, the existence of non-degenerate twistor two-spinors implies that it is of Petrov type D, which covers a wide class of exact solutions to the Einstein equation.

The twistor equation can be used in other signature, but its geometric interpretation varies according to the signature of the conformal structure. In particular:
\begin{itemize}
	\item In \emph{Lorentzian signature}, twistor two-spinors first arose in the context of solutions to the Einstein equations, notably those describing rotating black holes \cite{Walker1970}, including the Pleba\'{n}ski--Demia\'n{s}ki family of metrics \cite{Plebanski1976,Jeffryes1984,Kubizvnak2007a}. `Squaring' the corresponding two-form $F$ produces a \emph{(conformal) Killing tensor}, i.e.\ a hidden symmetry, which then leads to conserved quantities quadratic in the momenta along geodesics, such as Carter's constant \cite{Carter1968,Hughston1972}.
	\item In \emph{Riemannian signature}, Pontecorvo \cite{Pontecorvo1992} showed that there exists a twistor two-spinor if and only if $(M,\mbf{c})$ is \emph{conformally K\"{a}hler}, that is, there exists a complex structure, compatible with  $\mbf{c}$, and which is parallel with respect to the Levi-Civita connection of some metric in $\mbf{c}$. Here, the appropriate interpretation of $\sigma$, which is assumed to have full rank, is as a weighted almost complex structure $F$, whose norm provides a nowhere-vanishing density that determines a metric in $\mbf{c}$. There has been a renewed interest in twistor two-spinors in recent years in connection with gravitational instantons~\cite{Biquard2023,Aksteiner2024,Araneda2025}, notably with the recent discoveries of the Chen--Teo metrics~\cite{Chen2011}.
	\item Twistor two-spinors were investigated in \emph{split signature} in \cite{Dunajski2010}: there, a Patterson--Walker conformal extension of a given projective surface is constructed, and the authors show that if the surface is metrisable, that is, it admits a metric preserved by some connection in the projective class, then its (weighted) cotangent bundle admits a twistor two-spinor, which in turn, defines a conformally K\"{a}hler or para-K\"{a}hler structure.
\end{itemize}

The twistor equation can be adapted to dimensions greater than four. For the purpose of this article, we shall only work in dimension $2n$. The valence-one case,
\begin{align*}
	\nabla_{v} \sigma +  \tfrac{1}{2n} v \cdot \slashed{\nabla} \sigma & = 0 \, , & \mbox{for all $v \in \Gamma(T M)$,}
\end{align*}
has been well studied \cite{Lichnerowicz1989}, for instance, in the context of Fefferman conformal structures fibred over Levi-non-degenerate CR structures \cite{Lewandowski1988,Baum1999}, and it has spawned many, not necessarily conformally invariant, variations such as the \emph{Killing spinor equation} \cite{Friedrich1980,Baer1993}, some of relevance to supergravity theory \cite{Duff1986}. When it comes to unweighted higher-valence fields, the requirement of conformal invariance leads to the consideration of sections of the $\ell$-th Cartan symmetric product $\bigcircledcirc^\ell S_\pm$ of one of the spinor bundles, which is equivalent to the symmetric product in dimensions four and six. A \emph{twistor $\ell$-spinor} is then a solution to the conformally invariant differential equation
\begin{align*}
	\left. \nabla_{v} \sigma + \tfrac{\ell}{2(n+\ell-1)} v \cdot \slashed{\nabla} \sigma \right|_{\bigcircledcirc^\ell S_\pm} & = 0 \, , & \mbox{for all $v \in \Gamma(T M)$.}
\end{align*}
Using the bundle isomorphism $\bigwedge^n_\pm T^* M \otimes \mc{E}[n+1] \cong \bigcircledcirc^2 S_\pm$, one may identify twistor two-spinors with \emph{(anti-)self-dual conformal Killing--Yano $n$-forms}, which are rather well-understood \cite{Semmelmann2001,Gover2008}. In the context of the present article, however, differential $n$-forms turn out to be rather unwieldy geometric objects, while two-spinors offer computational advantages and a more direct geometric interpretation. Our main focus will be to investigate the geometric properties of twistor $\ell$-spinors, which, to the author's knowledge, have received little attention in dimensions greater than four. More specifically, our primary objective will be to generalise the construction of \cite{Dunajski2010} to arbitrary even dimensions. Among others, we shall answer the following question: how does the metrisability problem on a projective manifold $(M,\mbf{p})$ translate into a conformally invariant statement on its associated conformal Patterson--Walker extension $(\wt{M},\mbf{c}) \stackrel{\pi}{\longrightarrow} (M,\mbf{p})$? Here, we recall \cite{Patterson1952,Dunajski2010,Nurowski2012,Hammerl2019} that $\wt{M}$ is the weighted cotangent bundle $T^* M \otimes \mc{E}(2)$ with its zero section removed, and $\mbf{c}$ a conformal structure of split signature canonically induced from the projective structure $\mbf{p}$: each choice of volume-preserving connection $\nabla$ in $\mbf{p}$ determines a horizontal subbundle $H^\nabla \cong \pi^*(TM)$ of $T \wt{M}$ complementary to the vertical subbundle $V \cong \pi^*(T^*M(2))$, and a so-called \emph{Patterson--Walker metric} $g^\nabla$ can be defined on $\wt{M}$ from the duality between $H^\nabla$ and $V$, and by requiring that each of $H^{\nabla}$ and $V$ be totally null with respect to it. A change of volume-preserving connection in $\mbf{p}$ then induces a conformal change of metric.

The answer to the above question then boils down to finding an appropriate lift $\wt{\sigma}$ of a weighted symmetric two-tensor $\sigma$ on $(M,\mbf{p})$ to $(\wt{M},\mbf{c})$ independent of the choice of connection in $\mbf{p}$, and a suitable conformally invariant differential equation on $\wt{\sigma}$ that reflects the metrisability equation. Just as in four dimensions, a natural candidate for such a lift is a twistor two-spinor. This leads to a number of technical considerations that need to be addressed. The first of these will be the computation of the prolongation of the twistor equation, which will also lead to the construction of a vector bundle on the conformal manifold together with a connection.

The second point to note is that not every solution to the twistor equation on a conformal Patterson--Walker space arises from a solution to the metrisability equation, but we shall characterise those that do. This aspect is rather technical and requires a detailed description of the spinor bundles in this setup. The key idea, here, is that for each choice of volume-preserving connection in $\mbf{p}$, the tangent bundle $T\wt{M}$ is isomorphic to the pullback $\pi^*(TM \oplus T^*M(2))$ to $\wt{M}$. This splitting not only induces a spin structure on $(\wt{M},g)$, but also allows us to identify the spinor bundle $\wt{S}$ as $\bigwedge^\bullet H \otimes |\bigwedge^n H|^{-1/2}$. With this identification, the volume form determined by $\nabla$ pulls back to a parallel pure spinor field, while vectors and multi-vectors, together with their duals, on $(M,\nabla)$ can be lifted to spinor fields and their duals. In particular, solutions to the metrisability equations of $(M,\mbf{p})$ lift to twistor two-spinors that are sections of $\bigodot^2 H \otimes |\bigwedge^n H|^{-1} \subset \bigcircledcirc^2 \wt{S}_-$.

In addition to our investigation of the twistor equation, we shall also consider solutions to the so-called \emph{zero-rest-mass (zrm) field equations} \cite{Dirac1936,Fierz1939}
\begin{equation}
	\wt{\slashed{\nabla}} \wt{\sigma} = 0 \, ,
\end{equation}
where $\wt{\sigma}$ is a section of $\bigcircledcirc^\ell \wt{S}_\pm \otimes \wt{\mc{E}}[-n-\ell+1]$. In dimension four, Lorentzian signature, these equations describe the propagation of massless particles in vacuum: for $\ell=1$, this is the Weyl--Dirac equation, for $\ell=2$, vacuum Maxwell, for $\ell=3$, massless spin-$\tfrac{3}{2}$ zrm fields (vacuum Rarita--Schwinger) and $\ell=4$, linearised gravity. These spinor fields have been investigated in connection with the Penrose transform \cite{Penrose1969,Eastwood1981} and also its real analogues in split signature~\cite{Guillemin1986,Witten2004,Mason2023}. In dimension greater than four, the zrm field equation has attracted the attention of mathematicians and physicists alike \cite{Hughston1988,Baston1989,Sparling2007,Mason2012}. Unlike for the twistor equation, the space of solutions to the zrm field equations is infinite dimensional, and we shall limit ourselves to certain classes thereof, exploiting the Patterson--Walker spinor calculus constructed earlier.

The structure of the paper is as follows. Section \ref{sec:twsp} is dedicated to the twistor equation on spinor fields of valence two, and contains the first main results: we prolong the defining equation in Proposition \ref{prop:prltw2sp} and show in Theorem \ref{thm:prltw2sp} that its solutions correspond to sections of the two-fold Cartan product of the spin tractor bundle that are parallel with respect to a deformation of the standard tractor connection. The integrability equation for the existence of twistor two-spinors is obtained as a by-product in Lemma \ref{lem:ICtwsp2}. A brief section on higher-valence spinors will be found in Section \ref{sec:hi-val}.
			
A background exposition of conformal Patterson--Walker spaces, including a review of projective structures, is developed in Section \ref{sec:PW}. In particular, we build in Section \ref{sec:CPW_spinors} a spinor calculus adapted to this setup, hitherto not sufficiently covered in the extant literature.
			
Applications of the aforementioned concepts are given in Section \ref{sec_Proj_inv_DE}. After a `warm-up' Section \ref{sec:Euler} on the projective Euler equation and the standard twistor equation (see Propositions \ref{prop:up} and \ref{prop:down}), we explore the relation between projective metrisability and twistor two-spinors in Section \ref{sec:met}. Propositions \ref{prop:2twsp} and \ref{prop:met-tw-sp} constitute two of the main results of the article, and may be combined in the following theorem:
\begin{thm}\label{thm:met}
	A projective manifold $(M,\mbf{p})$ is metrisable if and only if its associated conformal Patterson--Walker space $(\wt{M},\mbf{c})$ admits a non-degenerate section $\wt{\sigma}$ of $\bigcircledcirc^2 \wt{S}_-$ that satisfies the twistor equation
	\begin{align*}
		\left. \wt{\nabla}_{v} \wt{\sigma} + \tfrac{1}{n+1} v \cdot \wt{\slashed{\nabla}} \wt{\sigma} \right|_{\bigcircledcirc^2 \wt{S}_-} & = 0 \, , & \mbox{for all $v \in \Gamma(T \wt{M})$,}
	\end{align*}
	the eigenvalue condition $\mathsterling_k \wt{\sigma} = - (n-1) \wt{\sigma}$ and the curvature condition $\wt{\Weyl} \bullet \wt{\sigma}=0$, where $\wt{\Weyl} \bullet$ denotes the Clifford action from $\bigcircledcirc^2 \wt{S}_-$ to itself. 
\end{thm}
Here, $k$ is twice the Euler vector field along the fibres of $(\wt{M},\mbf{c}) \rightarrow (M,\mbf{p})$, and is a homothety for the Patterson--Walker metrics. The notion of non-degeneracy is given in Definition \ref{def:non_deg}. Alternative lifts of weighted symmetric $(2,0)$-tensors are briefly discussed in Section \ref{sec:alt_lift}.

In the final Section \ref{sec:zrm}, we construct a number of solutions of zero-rest-mass fields on Patterson--Walker spaces from projective data, starting with the wave equation in Proposition \ref{prop:ultrahyper_wave}, the Weyl--Dirac equation in Propositions \ref{prop:WeylDirac}, \ref{prop:WeylDirac_d>0} and \ref{prop:WeylDirac'_d>0}, and the higher-valence zrm equations in Propositions \ref{prop:-zrm_j}, \ref{prop:+zrm2} and \ref{prop:+zrm_j}. Interestingly, some of these solutions arise from arbitrary projective tensor fields and, via the Robinson theorem, from congruences of projective geodesics --- see Corollary \ref{cor:-zrm_j}.

The article ends with Appendix \ref{sec:ASD_CKY} which provides the prolongation of the conformal Killing--Yano equations for (anti-)self-dual $n$-forms in Proposition \ref{prop:prol_CKYnASD} and its relation with twistor two-spinors in Lemma \ref{lem:twsp-CKY}. This leads notably to Corollary \ref{cor:CKYn_PW} as a reformulation of Theorem \ref{thm:met} in terms of conformal Killing--Yano $n$-forms.
																
\vspace{3mm}																
\textbf{Acknowledgments}: The author is grateful to Josef \v{S}ilhan and Vojt\v{e}ch \v{Z}\'{a}dn\'{i}k for beneficial interactions in the early days of the project. The author would like to thank the Isaac Newton Institute for Mathematical Sciences, Cambridge, for support and hospitality during the programme \emph{Twistors in Geometry \& Physics} where work on this paper was undertaken. This work was supported by EPSRC grant no EP/R014604/1. The author was also supported by COST Action (European Cooperation in Science and Technology) and this article is based upon work from COST Action CaLISTA, CA21109.

\vspace{3mm}
\textbf{Disclaimer on the use of AI}
The bulk of this article had already been completed by the author by the end of the year 2025. Assistance from Anthropic's Claude (Opus 5.5) was initially used in late September 2026 for the purpose of proofreading the original draft. Section \ref{sec:zrm}, the abstract and the introduction were subsequently added to the paper. Computations were carried out by the author and Claude was used to check a number of these. Feedback provided by AI led to minor corrections that did not affect the main results and to some improvement of the background material. The author takes full responsibility for the content and results of the present article.

	
	\section{Twistor spinors}\label{sec:twsp}
	\subsection{Preliminaries}
	\subsubsection{Conformal geometry}
	Throughout this section, $(M,\mbf{c})$ will denote a conformal manifold of signature $(n,n)$, i.e.\ $\mbf{c}$ is a conformal class of metrics, two metrics $g$ and $\wh{g}$ in $\mbf{c}$ being related via
	\begin{align}\label{eq:confmet}
		\wh{g} & = \e^{2\psi} g \, , & \mbox{for some smooth function $\psi$.} 
	\end{align}
	Clearly, a conformal change of metrics \eqref{eq:confmet} induces a change of Levi-Civita connections that we will write in short-hand notation as $\wh{\nabla} = \nabla + \Upsilon$ where $\Upsilon = \d \psi$. The reader is invited to refer to the literature, for instance, \cite{Bailey1994}, for more details on these transformations.

	 Here, as elsewhere in the article, we shall not distinguish between vector bundles and the spaces of sections thereof, bearing in mind that our consideration will be essentially local. Using the abstract index notation, lower-case Roman indices will refer to sections of the tangent and cotangent bundles, i.e.\ $\mc{E}^a = T M$ and $\mc{E}_a = T^* M$. Symmetrisation and skew-symmetrisation will be denoted by round and square brackets around tensor indices respectively, e.g.\ $S_{(a b)} = \tfrac{1}{2} \left(S_{a b} + S_{b a} \right)$ and $A_{[a b]} = \tfrac{1}{2} \left(A_{a b} - A_{b a} \right)$. For any $w \in \R$, the $\tfrac{w}{2n}$-th power of the top power of the exterior product of $T M$ yields the density bundle $\mc{E}[w]$ of weight $w$. For any vector bundle $E$, we will write $E[w]$ for $E \otimes \mc{E}[w]$. The conformal class of metrics $\mbf{c}$ can be conveniently encoded in terms of a \emph{conformal metric} $\bm{g}_{a b} \in \mc{E}_{(a b)}[2]$, which provides a one-to-one correspondence between metrics $g$ in $\mbf{c}$ and positive densities $\sigma$ in $\mc{E}[1]$ via $g_{a b} = \sigma^{-2} \bm{g}_{a b}$. For each choice of metric $g$ in $\mbf{c}$, the Levi-Civita connection $\nabla$ of $g$ extends to a connection on these density bundles. Indices will be raised and lowered by means of $\bm{g}_{a b}$.
	 
	 We shall also assume that $M$ is oriented. In the context of conformal geometry, this entails the existence of a volume form $\bm{\vol}$ of conformal weight $2n$, which we shall denote $\bm{\varepsilon}_{a_1 \ldots a_{2n}}$ in abstract index notation. We can then define a weighted Hodge duality operator $\star : \mc{E}_{[b_1 \ldots b_k]}[w] \rightarrow \mc{E}_{[a_1 \ldots a_{2n-k}]} [2n-2k+w]$ with the convention that for any $\alpha_{b_1 \ldots b_{k}} \in \mc{E}_{[b_1 \ldots b_k]}[w]$, its (weighted) Hodge dual is given by
	 \begin{equation}\label{eq:Hodge_st_conv}
	 	(\star \alpha)_{a_1 \ldots a_{2n-k}} = \tfrac{1}{k!} \alpha_{b_1 \ldots b_k} \bm{\varepsilon}^{b_1 \ldots b_k}{}_{a_1 \ldots a_{2n-k}} \, .
	 \end{equation}
	 In index free notation, this means that for any two $k$-forms $\alpha$ and $\beta$, we have
	 \begin{align*}
	 	\beta \wedge \star \alpha = \bm{\vol}  \cdot \bm{g} (\alpha , \beta ) \, ,
	 \end{align*}	 
	 using the standard normalisation of $\bm{g}$ on forms.
	 
	 The Riemann tensor $\Riem_{a b c d}$ of a metric $g_{a b}$ in $\mbf{c}$ is given by
	\begin{align*}
		2 \nabla_{[a} \nabla_{b]} v^c & = \Riem_{a b}{}^{c}{}_{d} v^{d} \, , & \mbox{for any $v^a \in \mc{E}^a$,}
	\end{align*}
	which satisfies $\Riem_{a b c d} = \Riem_{c d a b}$ and the Bianchi identities $\Riem_{[a b c] d}=0$. It decomposes into its trace-free part, namely the Weyl tensor $\Weyl_{a b c d}$, and the Schouten tensor $\Rho_{a b}$ as
	\begin{align*}
		\Riem_{a b c d} & = \Weyl_{a b c d} + 4 \bm{g}_{[a|[c} \Rho_{d]|b]} \, .
	\end{align*}
	The trace of the Schouten tensor is referred to as the Schouten scalar, $\Rho := \Rho_{a b} \bm{g}^{a b}$. The Schouten tensor is related to the Ricci tensor $\Ric_{a b} := \Riem_{c a}{}^{c}{}_{b}$ and the Ricci scalar $\Sc := \Ric_{a}{}^{a}$ by
	\begin{align*}
		\Rho_{a b} & = \tfrac{1}{2(n-1)} \left( \Ric_{a b} - \tfrac{1}{2(2n-1)} \Sc \bm{g}_{a b} \right) \, , & \Rho & = \tfrac{1}{2(2n-1)} \Sc \, .
	\end{align*}
	The covariant derivative of $\Rho_{a b}$ gives rise to the Cotton tensor, $\Cot_{a b c} := 2 \nabla_{[b} \Rho_{c] a}$, which is trace-free and satisfies $\Cot_{[a b c]}=0$.
	
	The Weyl tensor is conformally invariant, while under a conformal change of metrics, the Schouten and Cotton tensors transform as
	\begin{align}\label{eq:Sch+Cot_tr}
		\wh{\Rho}_{a b} & = \Rho_{a b} - \nabla_{a} \Upsilon_{b} + \Upsilon_{a} \Upsilon_{b} - \tfrac{1}{2} \Upsilon_{c} \Upsilon^{c} \bm{g}_{a b} \, , &
		\wh{\Cot}_{a b c} & = \Cot_{a b c} + \Upsilon^{d} \Weyl_{d a b c} \, .	
	\end{align}
	
	\subsubsection{Conformal Clifford bundle}
	We shall henceforth assume that $(M,\mbf{c})$ is \emph{spin}, i.e.\ $M$ is endowed with a spin conformal structure of signature $(n,n)$. This means that for a given choice of metric $g$ in $\mbf{c}$, $(M,g)$ is spin. We shall essentially follow the treatment and conventions of \cite[Appendix B]{Penrose1986} and \cites{Hughston1988,Taghavi-Chabert2016} with the slight change of notation introduced in \cite{TaghaviChabert2017}. Since we are dealing with a conformal structure rather than a metric structure, the only departure will be the use of the \emph{weighted Clifford bundle} $\Cl(T M, \bm{g})$, which is isomorphic as a vector bundle to
	\begin{align*}
		\bigoplus_{k=0}^{2n} \bigwedge^k T^* M \otimes \mc{E}[k] \, .
	\end{align*}
	Concretely, $\Cl(T M, \bm{g})$ is generated, as an algebra bundle, by weighted $\gamma$-matrices $\gamma_{a}$ of \emph{conformal weight} $1$, which satisfy the Clifford property
	\begin{align}\label{eq:Clprop}
		\gamma_{a} \gamma_{b} + \gamma_{b} \gamma_{a} = - 2 \bm{g}_{a b} \, .
	\end{align}
	Here, the Clifford multiplication is simply denoted by juxtaposition. For any $1 \leq k \leq 2n$, we shall also write
	\begin{align*}
		\gamma_{a_1 a_2 \ldots a_k} & := \gamma_{[a_1} \gamma_{a_2} \ldots \gamma_{a_k]} \, ,
	\end{align*}
	which carries a conformal weight of $k$. From the Clifford identity \eqref{eq:Clprop}, we can derive other commutation relations such as
	\begin{align}\label{eq:ClComrel}
		\gamma_{a} \gamma_{b c} - \gamma_{b c} \gamma_{a} = - 4 \bm{g}_{a [b} \gamma_{c]} \, ,
	\end{align}
	and so on.
	
	The Hodge duality operator $\star$ interchanges $\gamma_{a_1 \ldots a_k}$ and $\gamma_{a_1 \ldots a_{2n-k}}$, for any $k=0, \ldots, 2n$. For $k=n$, there is a splitting of $\bigwedge^n T^* M$ into the $\pm$-eigenbundles of $\star$, denoted $\bigwedge^n_+ T^* M$ and $\bigwedge^n_- T^* M$, i.e.\ the bundles of self-dual and anti-self-dual $n$-forms respectively. Correspondingly, the element $\gamma_{a_1 \ldots a_n}$ splits into a self-dual part $\gamma^+_{a_1 \ldots a_n}$ and an anti-self-dual part $\gamma^-_{a_1 \ldots a_n}$.
	
	\subsubsection{Conformal spinor calculus}
	In even dimensions, split signature, the spinor bundle $S$ splits into two irreducible real spinor bundles $S_+$ and $S_-$. Sections of $S_+$ and $S_-$ are said to be of \emph{positive} and \emph{negative chirality} respectively. Following the notation of \cite{TaghaviChabert2017}, we shall employ bold upper-case Roman indices, primed for $S_+ = \mc{E}^{\mbf{A}'}$ and unprimed for $S_- = \mc{E}^{\mbf{A}}$, and similarly for their duals. As for tensors, symmetrisation and skew-symmetrisation will be denoted by round and square brackets around spinor indices respectively, e.g.\ $\mc{E}^{(\mbf{A}\mbf{B})} = \bigodot^2 S_-$, $\mc{E}_{[\mbf{A}'\mbf{B}'\mbf{C}']} = \bigwedge^3 S^*_+$, etc.
	
	As an algebra bundle, the Clifford bundle is isomorphic to the bundle of endomorphisms of $S$. More specifically, for $k=1,\ldots,2n$, $\gamma_{a_1 \ldots a_k}$ can be viewed as $k$-forms taking values in $\Hom(S_+,S_-) \oplus \Hom(S_-,S_+)$ for each odd $k$, and in $\End(S_+) \oplus \End(S_-)$ for each even $k$. Accordingly, and following \cite[equation (B.14)]{Penrose1986}, we shall adorn our weighted $\gamma$-matrices with spinor indices, i.e.\ $\gamma_a{}^{\mbf{A}}{}_{\mbf{B}'}$ and $\gamma_a{}^{\mbf{A}'}{}_{\mbf{B}}$, and their products, $\gamma_{a b}{}^{\mbf{A}}{}_{\mbf{B}}$, $\gamma_{a b}{}^{\mbf{A}'}{}_{\mbf{B}'}$, $\gamma_{a b c}{}^{\mbf{A}}{}_{\mbf{B}'}$, $\gamma_{a b c}{}^{\mbf{A}'}{}_{\mbf{B}}$, etc. These are sometimes referred to as \emph{van der Waerden matrices}.
	
	In addition, the spin bundle $S$ is endowed with a spin invariant non-degenerate bilinear form of conformal weight one, which restricts to two weighted non-degenerate bilinear forms $\varepsilon_{\mbf{A} \mbf{B}}$ and $\varepsilon_{\mbf{A}' \mbf{B}'}$ on $S_\pm$ when $n$ is even, while it gives rise to weighted bilinear forms $\varepsilon_{\mbf{A} \mbf{B}'}$ and $\varepsilon_{\mbf{A}' \mbf{B}}$ when $n$ is odd. These satisfy some specific symmetry properties according to the value of $n \pmod 4$ as explained in \cite{Penrose1986}.
	
	These bilinear forms and their inverses can be used to lower and raise spinor indices, with primed and unprimed indices interchanged as well when $n$ is odd. Thus, $\mc{E}^{\mbf{A}} \cong \mc{E}_{\mbf{A}}[1]$ and $\mc{E}^{\mbf{A}'} \cong \mc{E}_{\mbf{A}'}[1]$ when $n$ is even, and $\mc{E}^{\mbf{A}'} \cong \mc{E}_{\mbf{A}} [1]$ and $\mc{E}^{\mbf{A}} \cong \mc{E}_{\mbf{A}'}[1]$ when $n$ is odd. By convention, spinor indices will be lowered by contraction on the first index, and raised by contraction on the second index, i.e.\ $\sigma^{\mbf{A}} \varepsilon_{\mbf{A} \mbf{B}} = \sigma_{\mbf{B}}$, $\varepsilon^{\mbf{A} \mbf{B}} \sigma_{\mbf{B}} = \sigma^{\mbf{A}}$, and so on.
	
	For any $1 \leq k \leq 2n$, the compositions of the spin bilinear forms with the van der Waerden $\gamma$-matrices of degree $k$ yield $k$-form-valued bilinear forms on $S$ of conformal weight $k+1$:
	\begin{align*}
		\left. \begin{aligned}
		\gamma^{(k)}_{\mbf{A} \mbf{B}} & : S_- \otimes S_- \longrightarrow \bigwedge^k T^* M \otimes \mc{E} [k+1] \, , \\
		\gamma^{(k)}_{\mbf{A}' \mbf{B}'} & : S_+ \otimes S_+ \longrightarrow \bigwedge^k T^* M \otimes \mc{E} [k+1] \, , 
		\end{aligned}
		\right\}
		& & \mbox{for $k \equiv n \pmod{2}$,} \\
		\left. \begin{aligned}
		\gamma^{(k)}_{\mbf{A} \mbf{B}'} & : S_- \otimes S_+ \longrightarrow \bigwedge^{k} T^* M  \otimes \mc{E} [k+1] \, , \\
		\gamma^{(k)}_{\mbf{A}' \mbf{B}} & : S_+ \otimes S_- \longrightarrow \bigwedge^{k} T^* M  \otimes \mc{E} [k+1] \, ,
	\end{aligned}
		\right\}	& & \mbox{for $k \equiv n-1 \pmod{2}$.} 
	\end{align*}
	Here, we have suppressed the differential form indices for conciseness. Thus,
	\begin{align*}
		\gamma^{(k)}_{\mbf{A} \mbf{B}} & & \mbox{means} & & \gamma^{(k)}_{a_1 \ldots a_k \mbf{A} \mbf{B}} \, ,
	\end{align*}
	and so on. Following \cite{Harnad1992}, we shall refer to these as \emph{Cartan maps}, reflecting the fact that their unweighted version first appeared in \cite{Cartan1967}. In fact, these definitions can be extended to the case $k=0$, where the Cartan maps coincide with the spin bilinear forms, i.e.\ $\varepsilon_{\mbf{A} \mbf{B}} = \gamma^{(0)}_{\mbf{B} \mbf{A}}$, etc. 
	
	These bilinear forms satisfy specific symmetry properties \cite[equations (B.55b) and (B.55c)]{Penrose1986}:
	\begin{align*}
		\gamma^{(k)}_{\mbf{B} \mbf{C}} & = \gamma^{(k)}_{\mbf{C} \mbf{B}} \, , & 
		\gamma^{(k)}_{\mbf{B}' \mbf{C}'} & = \gamma^{(k)}_{\mbf{C}' \mbf{B}'} \, , & \mbox{for $k \equiv n \pmod{4}$,} \\
		\gamma^{(k)}_{\mbf{B} \mbf{C}} & = - \gamma^{(k)}_{\mbf{C} \mbf{B}} \, , & 
		\gamma^{(k)}_{\mbf{B}' \mbf{C}'} & = - \gamma^{(k)}_{\mbf{C}' \mbf{B}'} \, , & \mbox{for $k \equiv n-2 \pmod{4}$,} \\
		\gamma^{(k)}_{\mbf{B} \mbf{C}'} & = \gamma^{(k)}_{\mbf{C}' \mbf{B}} \, , & & & \mbox{for $k \equiv -n-1 \pmod{4}$,} \\
		\gamma^{(k)}_{\mbf{B} \mbf{C}'} & = -\gamma^{(k)}_{\mbf{C}' \mbf{B}} \, , & & & \mbox{for $k \equiv -n+1 \pmod{4}$.}
	\end{align*}
	These maps are injective, and their images define irreducible spinor subbundles of $S_\pm \otimes S_\pm$ or $S_\mp \otimes S_\pm$ accordingly.

Of particular interest is the case $k=n$, in which case the Cartan maps split into self-dual and anti-self-dual parts. By convention, we shall assume that the orientation on $(M,\mbf{c})$ is so chosen that primed spinors map into self-dual $n$-forms and unprimed spinors into anti-self-dual $n$-forms, i.e.\
\begin{subequations}\label{eq:Cartan_maps}
	\begin{align}
		\gamma^{(n)}_{\mbf{A} \mbf{B}} & : S_- \otimes S_- \longrightarrow \bigwedge^n_- T^* M \otimes \mc{E} [n+1] \, , &
		\gamma^{(n)}_{\mbf{A}' \mbf{B}'} & : S_+ \otimes S_+ \longrightarrow \bigwedge^n_+ T^* M \otimes \mc{E} [n+1] \, .
	\end{align}
\end{subequations}
These maps allow us to define the following irreducible spinor bundles:
\begin{subequations}\label{eq:irr_sp}
\begin{align}
	\mc{E}^{(\mbf{A} \mbf{B})}_\circ & := \{ \sigma^{\mbf{A} \mbf{B}} \in \mc{E}^{(\mbf{A} \mbf{B})} | \, \gamma^{(k)}_{\mbf{A} \mbf{B}} \sigma^{\mbf{A} \mbf{B}} = 0 \, , \, \mbox{for $k \equiv n \pmod{4}$, $k < n$} \} \, , \\
	\mc{E}^{(\mbf{A}' \mbf{B}')}_\circ & := \{ \rho^{\mbf{A}' \mbf{B}'} \in \mc{E}^{(\mbf{A}' \mbf{B}')} | \, \gamma^{(k)}_{\mbf{A}' \mbf{B}'} \rho^{\mbf{A}' \mbf{B}'} = 0 \, , \, \mbox{for $k \equiv n \pmod{4}$, $k < n$} \} \, , \\
	\mc{E}^{\mbf{A} \mbf{B}'}_\circ & :=  \{ \nu^{\mbf{A} \mbf{B}'} \in \mc{E}^{\mbf{A} \mbf{B}'} | \, \gamma^{(k)}_{\mbf{A} \mbf{B}'} \nu^{\mbf{A} \mbf{B}'} = 0 \, , \, \mbox{for $k \equiv n-1 \pmod{2}$, $k < n-1$} \} \, .
\end{align}
\end{subequations}
We can also characterise sections of these spinor bundles as follows:
\begin{subequations}\label{eq:pure}
	\begin{align}
		\sigma^{\mbf{A} \mbf{B}} \in \mc{E}^{(\mbf{A} \mbf{B})}_\circ & & \Longleftrightarrow & & \gamma^{a \mbf{A}'}{}_{\mbf{C}} \gamma_{a}{}^{\mbf{B}'}{}_{\mbf{D}} \sigma^{\mbf{C} \mbf{D}} & = 0 \, , \label{eq:pure+} \\
		\rho^{\mbf{A}' \mbf{B}'} \in \mc{E}^{(\mbf{A}' \mbf{B}')}_\circ & & \Longleftrightarrow & &   	\gamma^{a \mbf{A}}{}_{\mbf{C}'} \gamma_{a}{}^{\mbf{B}}{}_{\mbf{D}'} \rho^{\mbf{C}' \mbf{D}'} & = 0 \, , \label{eq:pure-} \\
		\nu^{\mbf{A} \mbf{B}'} \in \mc{E}^{\mbf{A} \mbf{B}'}_\circ & & \Longleftrightarrow & &	\gamma^{a \mbf{B}'}{}_{\mbf{C}} \gamma_{a}{}^{\mbf{A}}{}_{\mbf{D}'} \nu^{\mbf{C} \mbf{D}'} & = - 2 \nu^{\mbf{A} \mbf{B}'} \, . \label{eq:pure0}
	\end{align}
\end{subequations}
Criteria \eqref{eq:pure+} and \eqref{eq:pure-} were introduced in \cite{Hughston1988}, see also \cite[Appendix B]{Penrose1986}. Criterion \eqref{eq:pure0} can be proved as an application of \cite[Lemma 2.1]{Taghavi-Chabert2016}, and was indeed used in \cite[Proposition 2.9]{Taghavi-Chabert2016}.

\begin{rem}
From the point of view of representation theory, the irreducible spinor bundles \eqref{eq:irr_sp} can be defined as the \emph{Cartan product}, denoted by $\circledcirc$, of $S_\pm$, i.e.\
\begin{align*}
	\mc{E}^{(\mbf{A} \mbf{B})}_\circ & = S_- \circledcirc S_- \, , & \mc{E}^{(\mbf{A}' \mbf{B}')}_\circ & = S_+ \circledcirc S_+ \, , &
	\mc{E}^{\mbf{A} \mbf{B}'}_\circ & = S_- \circledcirc S_+ \, .
\end{align*}
This means that $S_\pm \circledcirc S_\pm$, respectively $S_{\mp} \circledcirc S_{\pm}$, are the irreducible subbundles of  $S_\pm \otimes S_\pm$, respectively, $S_\pm \otimes S_\mp$, corresponding to the components of highest weight. These are of rank $\frac{(2n)!}{2(n!)^2}$ and $\frac{(2n)!}{(n-1)!(n+1)!}$ respectively.
\end{rem}

These can naturally be tensored with conformal density bundles, and in fact, we shall subsequently be interested in the bundles $\mc{E}^{(\mbf{A} \mbf{B})}_\circ$, $\mc{E}^{\mbf{A} \mbf{B}'}_\circ[-1]$ and $\mc{E}^{(\mbf{A}' \mbf{B}')}_\circ[-2]$.

\subsubsection{Pure spinors}
To any nowhere-vanishing spinor field $\chi^{\mbf{A}'}$, we associate the map $\chi^{\mbf{A}}_{a} := \chi^{\mbf{B}'} \gamma_{a}{}^{\mbf{A}}{}_{\mbf{B}'} : \mc{E}^{a} \rightarrow \mc{E}^{\mbf{A}}$. At any point, the kernel of $\chi^{\mbf{A}}_{a}$ is totally null, and we shall say that $\chi^{\mbf{A}'}$ is \emph{pure} if this kernel has dimension $n$ at every point \cite{Cartan1967,Hughston1988,Budinich1989,Taghavi-Chabert2016}. This imposes quadratic conditions on $\chi^{\mbf{A}'}$, namely,
\begin{align*}
	\gamma^{(k)}_{\mbf{A}' \mbf{B}'} \chi^{\mbf{A}'} \chi^{\mbf{B}'} & = 0 \, , & \mbox{for $k \equiv n \pmod{4}$, $k < n$,}
\end{align*}
or equivalently,
\begin{align}
	\gamma^{a \mbf{A}}{}_{\mbf{C}'} \gamma_{a}{}^{\mbf{B}}{}_{\mbf{D}'} \chi^{\mbf{C}'} \chi^{\mbf{D}'} & = 0 \, . \label{eq:HM_pure}
\end{align}
Hence, for a pure spinor, the only non-zero Cartan map defines a totally null $n$-form
\begin{equation*}
	\gamma^{(n)}_{a_1 \ldots a_n \mbf{B}' \mbf{C}'} \chi^{\mbf{B}'} \chi^{\mbf{C}'} \, ,
\end{equation*}
and thus a totally null $n$-plane distribution, which, by convention, is self-dual. Pure spinor fields of the opposite chirality, that is, sections of $\mc{E}^{\mbf{A}}$ will define anti-self-dual totally null $n$-forms, and thus anti-self-dual totally null $n$-plane distributions.

\begin{lem}\label{lem:subpure}
	Any pure spinor $\chi^{\mbf{A}'}$, up to scale, determines the following subbundles:
\begin{subequations}
	\begin{align}
		& \otimes^2 \langle \chi^{\mbf{A}'} \rangle \subset \mc{E}^{(\mbf{A}' \mbf{B}')}_\circ \, , \label{eq:pure_sq} \\
		& \Ima \chi_{a}^{\mbf{A}} \otimes \langle \chi^{\mbf{B}'} \rangle \subset \mc{E}^{\mbf{A} \mbf{B}'}_\circ\, , \label{eq:Im*pure}\\
		& \Ima \chi_{a}^{\mbf{A}} \odot \Ima \chi_{b}^{\mbf{B}} \subset \mc{E}^{(\mbf{A} \mbf{B})}_\circ \, . \label{eq:Im_sq}
	\end{align}
\end{subequations}
\end{lem}

\begin{proof}
	Statement \eqref{eq:pure_sq} is clear --- it follows from \eqref{eq:HM_pure}, which can be compared to \eqref{eq:pure-}. Statement \eqref{eq:Im*pure} follows from \cite[Proposition 2.9]{Taghavi-Chabert2016}: for any section $\sigma^{\mbf{A}}$ of $\Ima \chi^{\mbf{A}}_{a}$, we have
	\begin{equation}\label{eq:useful}
		\gamma^{a \mbf{A}'}{}_{\mbf{C}} \gamma_{a}{}^{\mbf{B}}{}_{\mbf{D'}} \sigma^{\mbf{C}} \chi^{\mbf{D}'} = - 2 \sigma^{\mbf{B}} \chi^{\mbf{A}'} \, ,
	\end{equation}
	to be compared with \eqref{eq:pure0}.
	Statement \eqref{eq:Im_sq} follows from \cite[Lemma 2.1 or Corollary 2.10]{Taghavi-Chabert2016}: for any section $\sigma^{\mbf{A}}$ and $\tau^{\mbf{B}}$ of $\Ima \chi^{\mbf{A}}_{a}$, we have
	\begin{equation*}
		\gamma^{a \mbf{A}'}{}_{\mbf{C}} \gamma_{a}{}^{\mbf{B}'}{}_{\mbf{D}} \sigma^{\mbf{C}} \tau^{\mbf{D}} = 0 \, ,
	\end{equation*}
	which is none other than \eqref{eq:pure+}.
\end{proof}

\begin{rem}
In analogy to \eqref{eq:useful}, we may in fact show that a section $\sigma^{\mbf{A} \mbf{B}}$ of $\mc{E}^{(\mbf{A} \mbf{B})}_\circ$ is a section of $\Ima \chi_{a}^{\mbf{A}} \odot \Ima \chi_{b}^{\mbf{B}}$ if and only if
\begin{align*}
	\chi^{a \mbf{A}} \gamma_a{}^{\mbf{D}'}{}_{\mbf{C}} \sigma^{\mbf{B} \mbf{C}}  & = - 2 \chi^{\mbf{D}'} \sigma^{\mbf{A} \mbf{B}} \, ,
	& \mbox{or equivalently,} && \chi^{a_1 \mbf{A}} \chi^{a_2 \mbf{B}} \gamma^{(n)}_{a_1 a_2 \ldots a_n \mbf{C} \mbf{D}} \sigma^{\mbf{C} \mbf{D}} & = 0 \, .
\end{align*}
\end{rem}

\begin{rem}
	Evidently, any of these statements and subsequent ones apply to spinors of any chirality.
\end{rem}

\subsubsection{Spinor connection}
The Levi-Civita connection $\nabla$ on $M$ induces a linear connection, denoted by $\nabla$, on the spinor bundles $S_\pm$ and which is compatible with the van der Waerden matrices. In addition, we introduce the \emph{Weyl--Dirac operators}
\begin{align*}
	\slashed{\nabla}{}^{\mbf{A}}{}_{\mbf{B}'} := \gamma^{a \mbf{A}}{}_{\mbf{B}'} \nabla_{a} & : \mc{E}^{\mbf{B}'} \longrightarrow \mc{E}^{\mbf{A}} [-1] \, , &
	\slashed{\nabla}{}^{\mbf{A}'}{}_{\mbf{B}} := \gamma^{a \mbf{A}'}{}_{\mbf{B}} \nabla_{a} & : \mc{E}^{\mbf{B}} \longrightarrow \mc{E}^{\mbf{A}'} [-1] \, .
\end{align*}
The commutator of two covariant derivatives is given by the formula:
\begin{align*}
	2 \nabla_{[a} \nabla_{b]} \xi^{\mbf{C}} & = - \tfrac{1}{4} \Riem_{a b c d} \gamma^{c d \mbf{C}}{}_{\mbf{D}} \xi^{\mbf{D}} \, , & \mbox{for any $\xi^{\mbf{A}} \in \mc{E}^{\mbf{A}}$,}
\end{align*}
and similarly for spinor fields of the opposite chirality.

\begin{rem}
	The ideas presented here can be easily adapted to other metric signatures (or indeed, to the complex Riemannian setting), in which case the spinor fields at play may be complex-valued.
\end{rem}

We also record the formula for the Lie derivative of a weighted spinor $\sigma^{\mbf{A}} \in \mc{E}^{\mbf{A}}[w]$ along any vector field $v^{a}$ --- see, e.g.\ \cite{Hammerl2019}:
	\begin{align}
		\mathsterling_{v} \sigma^{\mbf{A}} = v^{a} \nabla_{a} \sigma^{\mbf{A}} - \tfrac{1}{4} (\nabla_{a} v_{b}) \gamma^{a b \mbf{A}}{}_{\mbf{B}} \sigma^{\mbf{B}} - \tfrac{2w + 1}{4n} (\nabla_{a} v^{a}) \sigma^{\mbf{A}} \, , \label{eq:Liek}
	\end{align}	
and similarly for spinor fields of the opposite chirality.

\subsection{Tractor spin bundle}
We define the \emph{tractor spin bundle} over $(M,\mbf{c})$ to be the composition series bundle $\mc{T}_{\mathrm{spin}}$
\begin{align*}
	0 \rightarrow \mc{E}^{\mbf{B}'}[-1] \rightarrow \mc{T}_{\mathrm{spin}} \rightarrow \mc{E}^{\mbf{A}}  \rightarrow 0 \, .
\end{align*}
We shall write $\mc{T}_{\mathrm{spin}} = \mc{E}^{\mbf{A}} \lpl \mc{E}^{\mbf{B}'}[-1]$. This means that for any two metrics $g$ and $\wh{g}$ in $\mbf{c}$, a (local) section of $\mc{T}_{\mathrm{spin}}$ will be given by two representatives of  $(\sigma^{\mbf{A}} , \nu^{\mbf{A}'}) \in \mc{E}^{\mbf{A}} \oplus \mc{E}^{\mbf{A}'}[-1]$ and $(\wh{\sigma}^{\mbf{A}} , \wh{\nu}^{\mbf{A}'}) \in \mc{E}^{\mbf{A}} \oplus \mc{E}^{\mbf{A}'}[-1]$ related by 
\begin{align}\label{eq:tw_sp_Ch}
	& \wh{\sigma}^{\mbf{A}} = {\sigma}^{\mbf{A}} \, , & \wh{\nu}^{\mbf{A}'} = {\nu}^{\mbf{A}'} + \tfrac{1}{2} \Upsilon^{a} \gamma_{a}{}^{\mbf{A}'}{}_{\mbf{B}} \sigma^{\mbf{B}} \, .
\end{align}
This bundle is equipped with the tractor spin connection
\begin{align}\label{eq:spin_tractor}
	\nabla_{a}
	\begin{pmatrix}
		\sigma^{\mbf{B}} \\
		\nu^{\mbf{B}'}
	\end{pmatrix}
	& = 
	\begin{pmatrix}
		\nabla_a \sigma^{\mbf{B}} + \gamma_a{}^{\mbf{B}}{}_{\mbf{D}'} \nu^{\mbf{D}'} \\
		\nabla_a \nu^{\mbf{B}'} + \tfrac{1}{2} \Rho_{a b} \gamma^{b \mbf{B}'}{}_{\mbf{D}} \sigma^{\mbf{D}}
	\end{pmatrix} \, .
\end{align}

Taking the Cartan product of $\mc{T}_{\mathrm{spin}}$ with itself leads to the construction of the composition series of spinor bundles
\begin{align*}
	\bigcircledcirc^2 \mc{T}_{\mathrm{spin}} = \mc{E}^{(\mbf{A} \mbf{B})}_\circ \lpl \mc{E}^{\mbf{A} \mbf{B}'}_\circ[-1] \lpl \mc{E}^{(\mbf{A}' \mbf{B}')}_\circ[-2] \, ,
\end{align*}
whereby two representatives $(\sigma^{\mbf{A}\mbf{B}}, \nu^{\mbf{A}\mbf{B}'}, \rho^{\mbf{A}'\mbf{B}'})$ and $(\wh{\sigma}^{\mbf{A}\mbf{B}}, \wh{\nu}^{\mbf{A}\mbf{B}'}, \wh{\rho}^{\mbf{A}'\mbf{B}'})$ corresponding to two metrics $g$ and $\wh{g}$ in $\mbf{c}$ are related via
\begin{subequations}\label{eq:trans_twsp}
	\begin{align}
		\wh{\sigma}{}^{\mbf{A} \mbf{B}} & = \sigma{}^{\mbf{A} \mbf{B}} \, , \\
		\wh{\nu}{}^{\mbf{A} \mbf{B}'} & = \nu{}^{\mbf{A} \mbf{B}'} + \Upsilon_{b} \gamma^{b \mbf{B}'}{}_{\mbf{C}} \sigma{}^{\mbf{A} \mbf{C}} \, , \\
		\wh{\rho}{}^{\mbf{B}'\mbf{C}'} & = \rho^{\mbf{B}'\mbf{C}'} + \Upsilon_{b} \gamma^{b (\mbf{B}'}{}_{\mbf{D}} \nu{}^{\mbf{D} \mbf{C}')} + \tfrac{1}{2} \Upsilon_{b} \Upsilon_{c} \gamma^{b \mbf{B}'}{}_{\mbf{D}} \gamma^{c \mbf{C}'}{}_{\mbf{E}} \sigma{}^{\mbf{D} \mbf{E}} \, .
	\end{align}
\end{subequations}
The connection \eqref{eq:spin_tractor} induces one on $\bigcircledcirc^2 \mc{T}_{\mathrm{spin}}$ given by
\begin{align}\label{eq:spin_tractor2}
	\nabla_{a}
	\begin{pmatrix}
		\sigma^{\mbf{B} \mbf{C}} \\
		\nu{}^{\mbf{B} \mbf{C}'} \\
		\rho^{\mbf{B}'\mbf{C}'}
	\end{pmatrix}
	& = 
	\begin{pmatrix}
			\nabla_a\sigma^{\mbf{B} \mbf{C}} + \gamma_a{}^{(\mbf{B}}{}_{\mbf{D}'} \nu^{\mbf{C}) \mbf{D}'} \\
		\nabla_{a} \nu^{\mbf{B}\mbf{C}'} + \gamma_{a}{}^{\mbf{B}}{}_{\mbf{D}'} \rho^{\mbf{C}'\mbf{D}'} + \Rho_{a b} \gamma^{b \mbf{C}'}{}_{\mbf{D}} \sigma^{\mbf{B}\mbf{D}} \\
		\nabla_{a} \rho^{\mbf{B}'\mbf{C}'} + \Rho_{a b} \gamma^{b (\mbf{B}'}{}_{\mbf{D}} \nu^{\mbf{D}\mbf{C}')}
	\end{pmatrix}
\end{align}
for any section $(\sigma^{\mbf{A} \mbf{B}} , \nu{}^{\mbf{A} \mbf{B}'} ,\rho^{\mbf{B}'\mbf{C}'})$ of $\bigcircledcirc^2 \mc{T}_{\mathrm{spin}}$. Again, this does not depend on the choice of representatives.

It is clear that the procedure generalises by taking the $\ell$-th Cartan product of the spin tractor bundle to obtain the composition series of spinor bundles
\begin{equation}\label{eq:CartanSpinTr}
	\bigcircledcirc^\ell \mc{T}_{\mathrm{spin}} = \mc{E}^{(\mbf{A}_1 \ldots \mbf{A}_\ell)}_\circ \lpl \mc{E}^{(\mbf{A}_1 \ldots \mbf{A}_{\ell-1}) \mbf{B}'_\ell}_\circ [-1] \lpl \ldots \lpl \mc{E}^{\mbf{A}_1 (\mbf{B}'_2 \ldots \mbf{B}'_{\ell})}_\circ [1-\ell] \lpl \mc{E}^{(\mbf{B}'_1 \mbf{B}'_2 \ldots \mbf{B}'_{\ell})}_\circ [-\ell] \, ,
\end{equation}
which inherits the connection on $\mc{T}_{\mathrm{spin}}$.

	\subsection{Twistor spinors}
	As a warm-up, we recall that a \emph{twistor spinor} (of negative chirality) is a spinor field $\sigma^{\mbf{A}}$ that is a solution to the \emph{twistor equation}
	\begin{align}\label{eq:twistor}
	\nabla_a \sigma^{\mbf{B}} + \gamma_a{}^{\mbf{B}}{}_{\mbf{D}'} \nu^{\mbf{D}'}=0 \, ,
	\end{align}
	where $\nu^{\mbf{B}'} := \tfrac{1}{2n} \slashed{\nabla}{}^{\mbf{B}'}{}_{\mbf{C}} \sigma^{\mbf{C}}$. It is well known, see e.g.~\cite{Penrose1973,Lichnerowicz1989}, that solutions to \eqref{eq:twistor} are in one-to-one correspondence with solutions to the system of conformally invariant differential equations on the spinors $\sigma^{\mbf{A}} \in \mc{E}^{\mbf{A}}$, $\nu^{\mbf{A}'} \in \mc{E}^{\mbf{A}'}[-1]$:
	\begin{subequations}\label{eq:twistor2}
	\begin{align}
	\nabla_a \sigma^{\mbf{B}} & = - \gamma_a{}^{\mbf{B}}{}_{\mbf{D}'} \nu^{\mbf{D}'}  \, , \\
	\nabla_a \nu^{\mbf{B}'} & = - \tfrac{1}{2} \Rho_{a b} \gamma^{b \mbf{B}'}{}_{\mbf{D}} \sigma^{\mbf{D}}  \, . 
	\end{align}
	\end{subequations}
	Under a conformal change of metrics, these spinor fields transform as \eqref{eq:tw_sp_Ch} as can be checked using the transformation rule \cite[equation (C.2)]{Taghavi-Chabert2016} for the induced change of spinor connection. On comparing with the connection \eqref{eq:spin_tractor}, we immediately conclude that there is a one-to-one correspondence between solutions to the twistor equation \eqref{eq:twistor} and sections of the tractor spin bundle $\mc{T}_{\mathrm{spin}}$ parallel with respect to the connection \eqref{eq:spin_tractor}.
	
	Finally, as is well-known, see e.g.\ \cite{Lichnerowicz1989}, we record the integrability condition for the existence of a twistor spinor $\sigma^{\mbf{A}}$:
	\begin{equation*}
		\Weyl_{a b c d} \gamma^{c d \mbf{C}}{}_{\mbf{D}} \sigma^{\mbf{D}} = 0 \, .
	\end{equation*}

	\subsection{Twistor two-spinors}
	
	At present, we introduce the valence-two analogue of \eqref{eq:twistor}: 
	\begin{defn}
		A two-spinor $\sigma^{\mbf{A} \mbf{B}} \in \mc{E}^{(\mbf{A} \mbf{B})}_\circ$ on $(M,\mbf{c})$ is said to be a \emph{twistor two-spinor} if it satisfies
		\begin{align}\label{eq:twsp2}
			\nabla_a\sigma^{\mbf{B} \mbf{C}} + \gamma_a{}^{(\mbf{B}}{}_{\mbf{D}'} \nu^{\mbf{C}) \mbf{D}'} & = 0 \, ,
		\end{align}
		where $\nu^{\mbf{A} \mbf{B}'} := \tfrac{1}{n+1} \slashed{\nabla}{}^{\mbf{B}'}{}_{\mbf{C}} \sigma^{\mbf{C} \mbf{A}} \in \mc{E}_\circ^{\mbf{A} \mbf{B}'}[-1]$.
	\end{defn}

	\begin{rem}\label{rem:irr}
		It is straightforward to check that this equation is irreducible --- this follows from the symmetrisation over the indices in \eqref{eq:twsp2}. The factor in \eqref{eq:twsp2} with the adopted definition for $\nu^{\mbf{A}\mbf{B}'}$ is obtained by direct contraction with $\gamma^{a \mbf{A}'}{}_{\mbf{B}}$ and using \eqref{eq:pure0}.
	\end{rem}	
	
	We shall shortly prolong equation \eqref{eq:twsp2} in analogy to the system \eqref{eq:twistor2}. But first, for ease of readability, we streamline notation in order to denote the various Clifford actions of the Weyl and Cotton tensors on $\sigma^{\mbf{A}\mbf{B}} \in \mc{E}^{(\mbf{A} \mbf{B})}_\circ$ and $\nu^{\mbf{A}\mbf{B}'} \in \mc{E}^{\mbf{A} \mbf{B}'}_\circ$ --- here, no differential assumption is made on these spinor fields:
		\begin{subequations}\label{eq:ClifWeyl}
	\begin{align}
		(\Weyl \diamond \sigma)^{\mbf{B}' \mbf{D}'}_{a c} & := \Weyl_{a b c d} \gamma^{b \mbf{B}'}{}_{\mbf{A}} \gamma^{d \mbf{D}'}{}_{\mbf{C}} \sigma^{\mbf{A}\mbf{C}}\, , \\
		(\Weyl \cdot \sigma)_{a b}^{\mbf{C} \mbf{D}} & := \Weyl_{a b c d} \gamma^{c d \mbf{C}}{}_{\mbf{E}} \sigma^{\mbf{D} \mbf{E}} \, , \\
		(\Weyl \circ \sigma)_{a}^{\mbf{B}' \mbf{C}} & := \Weyl_{a b c d} \gamma^{b \mbf{B}'}{}_{\mbf{D}} \gamma^{c d \mbf{C}}{}_{\mbf{E}}  \sigma^{\mbf{D} \mbf{E}}  \, , \\
		(\Weyl \bullet \sigma)^{\mbf{A} \mbf{B}} & := \Weyl_{a b c d} \gamma^{a b \mbf{A}}{}_{\mbf{C}} \gamma^{c d \mbf{B}}{}_{\mbf{D}} \sigma^{\mbf{C} \mbf{D}} \, , \\
		(\Cot \diamond \sigma)^{\mbf{A}' \mbf{C}'}_{b} & := \Cot_{a b c} \gamma^{a \mbf{A}'}{}_{\mbf{B}} \gamma^{c \mbf{C}'}{}_{\mbf{D}} \sigma^{\mbf{B}\mbf{D}}\, , \\
		(\Cot \bullet \sigma)^{\mbf{A}' \mbf{B}} & := \Cot_{a b c} \gamma^{a \mbf{A}'}{}{}_{\mbf{D}} \gamma^{b c \mbf{B}}{}_{\mbf{E}} \sigma^{\mbf{D} \mbf{E}}\, , \\
		(\Weyl \circ \nu)_{a}^{\mbf{A}' \mbf{B}'} & := \Weyl_{a b c d} \gamma^{b \mbf{A}'}{}_{\mbf{C}} \gamma^{c d \mbf{B}'}{}_{\mbf{D}'} \nu^{\mbf{C} \mbf{D}'}  \, , \\
		(\Weyl \bullet \nu)^{\mbf{A} \mbf{B}'} & := \Weyl_{a b c d} \gamma^{a b \mbf{A}}{}_{\mbf{C}} \gamma^{c d \mbf{B}'}{}{}_{\mbf{D}'} \nu^{\mbf{C} \mbf{D}'} \, .
	\end{align}
\end{subequations}
We note that $(\Weyl \bullet \sigma)^{\mbf{B} \mbf{D}} \in \mc{E}^{(\mbf{B} \mbf{D})}_\circ$, $(\Weyl \bullet \nu)^{\mbf{B} \mbf{C}'} \in \mc{E}^{\mbf{B}\mbf{C}'}_\circ$ and $(\Cot \bullet \sigma)^{\mbf{C}'\mbf{B}} \in \mc{E}^{\mbf{C}'\mbf{B}}_\circ$. However, we find
\begin{subequations}\label{eq:curv_id}
	\begin{align}
		\gamma^{a}{}^{\mbf{D}}{}_{\mbf{B}'} (\Weyl \diamond \sigma)^{\mbf{B}' \mbf{C}'}_{a d} & = (\Weyl \circ \sigma)_{d}^{\mbf{C}' \mbf{D}} \, , &
		\gamma^{a}{}^{\mbf{D}}{}_{\mbf{C}'} (\Weyl \diamond \sigma)^{\mbf{B}' \mbf{C}'}_{a d} & = \tfrac{1}{2} (\Weyl \circ \sigma)_{d}^{\mbf{B}' \mbf{D}} \, ,  \\
		\gamma^{b}{}^{\mbf{B}'}{}_{\mbf{D}} (\Weyl \cdot \sigma)_{a b}^{\mbf{C} \mbf{D}} & = (\Weyl \circ \sigma)_{a }^{\mbf{B}' \mbf{C}} \, , & 
		\gamma^{b}{}^{\mbf{B}'}{}_{\mbf{C}} (\Weyl \cdot \sigma)_{a b}^{\mbf{C} \mbf{D}} & = 0 \, , \\
		\gamma^{a}{}^{\mbf{B}}{}_{\mbf{C}'} (\Weyl \circ \sigma)_{a}^{\mbf{C}' \mbf{D}} & = (\Weyl \bullet \sigma)^{\mbf{B} \mbf{D}} \, , &
		\gamma^{a}{}^{\mbf{B}'}{}_{\mbf{D}} (\Weyl \circ \sigma)_{a}^{\mbf{C}' \mbf{D}} & = 0 \, , \\
		\gamma^{a}{}^{\mbf{B}}{}_{\mbf{D}'} (\Cot \diamond \sigma)^{\mbf{C}' \mbf{D}'}_{a} & = (\Cot \bullet \sigma)^{\mbf{C}' \mbf{B}}\, , & 
		\gamma^{a}{}^{\mbf{B}}{}_{\mbf{C}'} (\Cot \diamond \sigma)^{\mbf{C}' \mbf{D}'}_{a} & = \tfrac{1}{2} (\Cot \bullet \sigma)^{\mbf{D}' \mbf{B}}\, , \\ 
		\gamma^{a}{}^{\mbf{B}}{}_{\mbf{C}'} (\Weyl \circ \nu)_{a}^{\mbf{C}' \mbf{D}'} & = (\Weyl \bullet \nu)^{\mbf{B} \mbf{D}'}  \, , & 
		\gamma^{a}{}^{\mbf{B}}{}_{\mbf{D}'} (\Weyl \circ \nu)_{a}^{\mbf{C}' \mbf{D}'} & = 0  \, . 
	\end{align}
\end{subequations}
These identities can be derived using the symmetries of the Weyl and Cotton tensors. Similarly, one can show that the tensors $(\Weyl \circ \nu)_{a}^{\mbf{B}' \mbf{C}'}$, $(\Cot \diamond \sigma)^{\mbf{B}' \mbf{C}'}_{a}$, $(\Weyl \diamond \sigma)^{\mbf{B}' \mbf{C}'}_{a d}$ and $(\Weyl \cdot \sigma)_{a b}^{\mbf{C} \mbf{D}}$ split further into their symmetric and skew-symmetric parts, and satisfy:
\begin{align*}
	& (\Weyl \circ \nu)_{a}^{\mbf{B}' \mbf{C}'} \gamma^{(k)}_{\mbf{B}'\mbf{C}'} = (\Cot \diamond \sigma)^{\mbf{B}' \mbf{C}'}_{a} \gamma^{(k)}_{\mbf{B}'\mbf{C}'} = (\Weyl \cdot \sigma)_{a b}^{\mbf{C} \mbf{D}} \gamma^{(k)}_{\mbf{C}\mbf{D}} = 0 \, , & k \equiv n-2 \pmod{2} \, , k<n-2 \, ,
\end{align*}
while
\begin{align*}
	& (\Weyl \circ \sigma)_{a}^{\mbf{B}' \mbf{C}} \gamma^{(k)}_{\mbf{C}\mbf{B}'} = (\Cot \bullet \sigma)^{\mbf{A}' \mbf{B}} \gamma^{(k)}_{\mbf{B}\mbf{A}'} = (\Weyl \bullet \nu)^{\mbf{A} \mbf{B}'} \gamma^{(k)}_{\mbf{A}\mbf{B}'} = 0 \, ,& k \equiv n-1 \pmod{2} \, , k<n-1 \, ,
\end{align*}
and $(\Weyl \diamond \sigma)^{\mbf{B}' \mbf{C}'}_{a d} = (\Weyl \diamond \sigma)^{\mbf{C}' \mbf{B}'}_{d a}$.

We proceed with the following technical lemma:
\begin{lem}\label{lem:Dsig}
	Let $\sigma^{\mbf{A} \mbf{B}} \in \mc{E}^{(\mbf{A} \mbf{B})}_\circ$ be a solution to the twistor equation \eqref{eq:twsp2} with $\nu^{\mbf{A} \mbf{B}'} \in \mc{E}_\circ^{\mbf{A} \mbf{B}'}[-1]$ determined by it. Then
	\begin{multline}\label{eq:DircWeylsig}
		\slashed{\nabla}{}^{\mbf{B}'}{}_{\mbf{D}} (\Weyl \circ \sigma)_{a}^{\mbf{C}' \mbf{D}} = (n-1) 	(\Weyl \circ \nu)_{a}^{\mbf{C}' \mbf{B}'}  -  (\Weyl \circ \nu)_a^{\mbf{B}' \mbf{C}'} \\
		+ 4 (\Cot \diamond \sigma)_{a}^{\mbf{C}' \mbf{B}'} - 4 (n-1)  (\Cot \diamond \sigma)_{a}^{\mbf{B}' \mbf{C}'} +  \gamma_{a}{}^{\mbf{B}'}{}_{\mbf{G}} (\Cot \bullet \sigma)^{\mbf{C}' \mbf{G}} \, ,
	\end{multline}
	and in particular
	\begin{subequations}\label{eq:DircWeyl}
	\begin{align}
		\slashed{\nabla}{}^{\mbf{B}'}{}_{\mbf{D}} (\Weyl \bullet \sigma)^{\mbf{D} \mbf{E}} & = (n-1) \left(	(\Weyl \bullet \nu)^{\mbf{E} \mbf{B}'} - 4 (\Cot \bullet \sigma)^{\mbf{B}' \mbf{E}} \right) \, , \label{eq:DircWeylsigTr} \\
\gamma^{a \mbf{A}}{}_{\mbf{B}'} \slashed{\nabla}{}^{\mbf{B}'}{}_{\mbf{D}} (\Weyl \circ \sigma)_{a}^{\mbf{C}' \mbf{D}} & = -  (\Weyl \bullet \nu)^{\mbf{A} \mbf{C}'} - 2 (2n-3)  (\Cot \bullet \sigma)^{\mbf{C}' \mbf{A}} \, , \label{eq:DircWeylsigTr2} \\
		\slashed{\nabla}{}^{(\mbf{B}'}{}_{\mbf{D}} (\Weyl \circ \sigma)_{a}^{\mbf{C}') \mbf{D}} & = (n-2) \left(	(\Weyl \circ \nu)_{a}^{(\mbf{B}' \mbf{C}')} - 4 (\Cot \diamond \sigma)_{a}^{(\mbf{B}' \mbf{C}')} \right) +  \gamma_{a}{}^{(\mbf{B}'}{}_{\mbf{G}} (\Cot \bullet \sigma)^{\mbf{C}') \mbf{G}}  \, , \label{eq:DircWeylsigSym} \\
		\slashed{\nabla}{}^{[\mbf{B}'}{}_{\mbf{D}} (\Weyl \circ \sigma)_{a}^{ \mbf{C}'] \mbf{D}} & =  -n \left(	(\Weyl \circ \nu)_{a}^{[\mbf{B}' \mbf{C}']} + 4 (\Cot \diamond \sigma)_{a}^{[\mbf{B}' \mbf{C}']} \right) +  \gamma_{a}{}^{[\mbf{B}'}{}_{\mbf{G}} (\Cot \bullet \sigma)^{\mbf{C}'] \mbf{G} } \, . \label{eq:DircWeylsigSkew}
	\end{align}
	\end{subequations}
\end{lem}

\begin{proof}
	This is a direct computation:
		\begin{align*}
		\slashed{\nabla}{}^{\mbf{B}'}{}_{\mbf{D}} (\Weyl \circ \sigma)_{a}^{\mbf{C}' \mbf{D}} & = \Weyl_{a b c d} \gamma^{c d \mbf{D}}{}_{\mbf{E}} \gamma^{b \mbf{C}'}{}_{\mbf{F}} \gamma^{e \mbf{B}'}{}_{\mbf{D}} \nabla_{e} \sigma^{\mbf{E} \mbf{F}} + \nabla_{e} \Weyl_{c d a b} \gamma^{e \mbf{B}'}{}_{\mbf{D}} \gamma^{c d \mbf{D}}{}_{\mbf{E}} \gamma^{b \mbf{C}'}{}_{\mbf{F}}  \sigma^{\mbf{E} \mbf{F}} \, .
	\end{align*}
	Using \eqref{eq:ClComrel}, the first term reduces to
	\begin{align*}
		\Weyl_{a b c d}  \gamma^{b \mbf{C}'}{}_{\mbf{F}} \gamma^{e \mbf{B}'}{}_{\mbf{D}} \gamma^{c d \mbf{D}}{}_{\mbf{E}} \nabla_{e} \sigma^{\mbf{E} \mbf{F}} & = (n+1) \Weyl_{a b c d} \gamma^{b \mbf{C}'}{}_{\mbf{F}} \gamma^{c d \mbf{B}'}{}_{\mbf{E}'} \nu^{\mbf{F} \mbf{E}'} \\
		& \qquad + 2 \Weyl_{a b c d } \gamma^{b \mbf{C}'}{}_{\mbf{F}} \gamma^{d \mbf{B}'}{}_{\mbf{E}} \left(  \gamma^{c \mbf{E}}{}_{\mbf{G}'} \nu^{\mbf{F} \mbf{G}'} + \gamma^{c \mbf{F}}{}_{\mbf{G}'} \nu^{\mbf{E} \mbf{G}'} \right) \\
		& = (n-1) 	(\Weyl \circ \nu)_{a}^{\mbf{C}' \mbf{B}'}  - (\Weyl \circ \nu)_a^{\mbf{B}' \mbf{C}'}  \, ,
	\end{align*}
	by definition of $\nu^{\mbf{A} \mbf{B}'}$ and the Bianchi identity.
	
	For the second term, we first compute
	\begin{align*}
		\nabla_{e} \Weyl_{c d a b} \gamma^{e \mbf{B}'}{}_{\mbf{D}} \gamma^{c d \mbf{D}}{}_{\mbf{E}}  & = \nabla_{e} \Weyl_{c d a b} \left( \gamma^{e c d \mbf{B}'}{}_{\mbf{E}} - 2 g^{e c} \gamma^{d \mbf{B}'}{}_{\mbf{E}} \right) \\
		& = \left( g_{e a} \Cot_{b c d} - g_{e b} \Cot_{a c d} \right) \gamma^{e c d \mbf{B}'}{}_{\mbf{E}} - 2 (2n-3) \Cot_{d a b} \gamma^{d \mbf{B}'}{}_{\mbf{E}} \\
		& =  g_{e a} \Cot_{b c d} \left( \gamma^{e \mbf{B}'}{}_{\mbf{G}} \gamma^{c d \mbf{G}}{}_{\mbf{E}} + 2 g^{e c} \gamma^{d \mbf{B}'}{}_{\mbf{E}} \right) \\
		& \qquad  - g_{e b} \Cot_{a c d} \left( \gamma^{c d \mbf{B}'}{}_{\mbf{G}'} \gamma^{e \mbf{G}'}{}_{\mbf{E}} + 2 \gamma^{c \mbf{B}'}{}_{\mbf{E}} g^{d e} \right) - 2 (2n-3) \Cot_{d a b} \gamma^{d \mbf{B}'}{}_{\mbf{E}} \\
		& =  \gamma_{a}{}^{\mbf{B}'}{}_{\mbf{G}} \Cot_{b c d} \gamma^{c d \mbf{G}}{}_{\mbf{E}} + 2 \Cot_{b a d} \gamma^{d \mbf{B}'}{}_{\mbf{E}} \\
		& \qquad  - \Cot_{a c d} \gamma^{c d \mbf{B}'}{}_{\mbf{G}'} \gamma_{b}{}^{\mbf{G}'}{}_{\mbf{E}} -  2 \Cot_{a c b} \gamma^{c \mbf{B}'}{}_{\mbf{E}}  - 2 (2n-3) \Cot_{d a b} \gamma^{d \mbf{B}'}{}_{\mbf{E}} \, .
	\end{align*}
	It then follows that
	\begin{multline*}
		\nabla_{e} \Weyl_{c d a b} \gamma^{e \mbf{B}'}{}_{\mbf{D}} \gamma^{c d \mbf{D}}{}_{\mbf{E}} \gamma^{b \mbf{C}'}{}_{\mbf{F}}  \sigma^{\mbf{E} \mbf{F}} =  \gamma_{a}{}^{\mbf{B}'}{}_{\mbf{G}} (\Cot \bullet \sigma)^{\mbf{C}' \mbf{G}} + 2 (\Cot \diamond \sigma)_{a}^{\mbf{C}' \mbf{B}'} \\
		- 4 (\Cot \diamond \sigma)_{a}^{[\mbf{B}' \mbf{C}']} - 2 (2n-3)  (\Cot \diamond \sigma)_{a}^{\mbf{B}' \mbf{C}'} \, ,
	\end{multline*}
	where we have made use of \eqref{eq:pure+} and the fact that $\Cot_{a b c} \gamma^{b \mbf{B}'}{}_{\mbf{E}} \gamma^{c \mbf{C}'}{}_{\mbf{F}}  \sigma^{\mbf{E} \mbf{F}} = 2  (\Cot \diamond \sigma)_{a}^{[\mbf{B}' \mbf{C}']}$. Putting things together, we arrive at \eqref{eq:DircWeylsig}.	Now contracting with $\gamma^{a \mbf{E}}{}_{\mbf{C}'}$ and making use of the identities \eqref{eq:curv_id} leads to \eqref{eq:DircWeylsigTr} and \eqref{eq:DircWeylsigTr2}, while symmetrising and skew-symmetrising yields \eqref{eq:DircWeylsigSym} and \eqref{eq:DircWeylsigSkew} respectively.
\end{proof}

We now have all the technical prerequisites to prolong equation \eqref{eq:twsp2}:
	\begin{prop}\label{prop:prltw2sp}
			Solutions to the valence-two twistor equation \eqref{eq:twsp2} are in one-to-one correspondence
			with solutions to the following system on $\sigma^{\mbf{A} \mbf{B}} \in \mc{E}^{(\mbf{A} \mbf{B})}_\circ$, $\nu^{\mbf{A} \mbf{B}'} \in \mc{E}^{\mbf{A} \mbf{B}'}_\circ[-1]$ and $\rho^{\mbf{A}' \mbf{B}'} \in \mc{E}^{(\mbf{A}' \mbf{B}')}_\circ[-2]$:
				\begin{subequations}\label{eq:TwSp2prol}
			\begin{align}
				\nabla_a\sigma^{\mbf{B} \mbf{C}} & = - \gamma_a{}^{(\mbf{B}}{}_{\mbf{D}'} \nu^{\mbf{C}) \mbf{D}'} \, , \label{eq:TwSp2prol0} \\
				\nabla_{a} \nu^{\mbf{B}\mbf{C}'} & = - \gamma_{a}{}^{\mbf{B}}{}_{\mbf{D}'} \rho^{\mbf{C}'\mbf{D}'} - \Rho_{a b} \gamma^{b \mbf{C}'}{}_{\mbf{D}} \sigma^{\mbf{B}\mbf{D}} - \tfrac{1}{4n} (\Weyl \circ \sigma)_{a}^{\mbf{C}' \mbf{B}} - \tfrac{1}{16n^2}  \gamma_{a}{}^{\mbf{C}'}{}_{\mbf{D}} (\Weyl \bullet \sigma)^{\mbf{B} \mbf{D}} \, , \label{eq:TwSp2prol1} \\
				\nabla_{a} \rho^{\mbf{B}'\mbf{C}'} & = - \Rho_{a b} \gamma^{b (\mbf{B}'}{}_{\mbf{D}} \nu^{\mbf{D}\mbf{C}')} + \tfrac{1}{n} (\Cot \diamond \sigma)^{(\mbf{B}' \mbf{C}')}_{a} + \tfrac{1}{4n^2} \gamma_{a}{}^{(\mbf{B}'}{}_{\mbf{F}} (\Cot \bullet \sigma)^{\mbf{C}') \mbf{F}} \nonumber\\
				& \qquad - \tfrac{1}{4n} (\Weyl \circ \nu)_{a}^{(\mbf{B}' \mbf{C}')} 
				-\tfrac{1}{16n^2} \gamma_{a}{}^{(\mbf{B}'}{}_{\mbf{F}}   (\Weyl \bullet \nu)^{\mbf{F} \mbf{C}')} \, . \label{eq:TwSp2prol2}
			\end{align}
		\end{subequations}
Each solution $\sigma^{\mbf{A}\mbf{B}}$ to \eqref{eq:twsp2} is mapped to a solution $\left( \sigma^{\mbf{A} \mbf{B}}, \nu^{\mbf{A} \mbf{B}'}, \rho^{\mbf{A}' \mbf{B}'} \right)$ to \eqref{eq:TwSp2prol} where
\begin{align}
	\nu^{\mbf{A} \mbf{B}'} & = \tfrac{1}{n+1} \gamma^{a \mbf{B}'}{}_{\mbf{C}} \nabla_a \sigma^{\mbf{C} \mbf{A}} \, , \label{eq:nu_def} \\
	\rho^{\mbf{B}'\mbf{C}'} & = \tfrac{1}{2n} \gamma^{a (\mbf{B}'}{}_{\mbf{E}} \nabla_{a} \nu^{\mbf{E}\mbf{C}')} + \tfrac{1}{2n} \Rho_{a b} \gamma^{a \mbf{B}'}{}_{\mbf{D}} \gamma^{b \mbf{C}'}{}_{\mbf{E}} \sigma^{\mbf{D}\mbf{E}} \, . \label{eq:rho_def}
\end{align}
		
	\end{prop}

\begin{proof}
	Equation \eqref{eq:TwSp2prol0} is simply a restatement of the twistor equation \eqref{eq:twsp2}. We apply the Weyl--Dirac operator to it to get
	\begin{align}\label{eq:Dprol0}
		\slashed{\nabla}{}^{\mbf{D}'}{}_{\mbf{C}} \nabla_a\sigma^{\mbf{B} \mbf{C}} & = - \tfrac{1}{2} \left( \gamma_a{}^{\mbf{B}}{}_{\mbf{E}'} \slashed{\nabla}{}^{\mbf{D}'}{}_{\mbf{C}} \nu^{\mbf{C} \mbf{E}'} + \gamma_a{}^{\mbf{C}}{}_{\mbf{E}'} \gamma^{e \mbf{D}'}{}_{\mbf{C}} \nabla_{e} \nu^{\mbf{B} \mbf{E}'}  \right) \, .
	\end{align}
	Commuting the Weyl--Dirac operator and the covariant derivative on the left-hand side yields
	\begin{align*}
		(n+1) \nabla_{a} \nu^{\mbf{B}\mbf{D}'} + \tfrac{1}{2} \Ric_{a d} \gamma^{d \mbf{D}'}{}_{\mbf{E}} \sigma^{\mbf{B} \mbf{E}} + \tfrac{1}{4} \Riem_{a b c d} \gamma^{b \mbf{D}'}{}_{\mbf{C}} \gamma^{c d \mbf{B}}{}_{\mbf{D}} \sigma^{\mbf{C} \mbf{D}} \, ,
	\end{align*}
	while commuting the $\gamma$-matrices on the right-hand side of \eqref{eq:Dprol0} leads to
	\begin{align*}
		- \tfrac{1}{2} \gamma_a{}^{\mbf{B}}{}_{\mbf{E}'} \slashed{\nabla}{}^{\mbf{D}'}{}_{\mbf{C}} \nu^{\mbf{C} \mbf{E}'} + \tfrac{1}{2} \gamma_{a}{}^{\mbf{D}'}{}_{\mbf{C}} \slashed{\nabla}^{\mbf{C}}{}_{\mbf{E}'}  \nu^{\mbf{B} \mbf{E}'} + \nabla_{a} \nu^{\mbf{B} \mbf{D}'} \, .
	\end{align*}
	With this information at disposal, we solve for $\nabla_{a} \nu^{\mbf{B}\mbf{D}'}$ in \eqref{eq:Dprol0} to find
	\begin{multline}\label{eq:nab_nu}
				n \nabla_{a} \nu^{\mbf{B}\mbf{D}'}  = - \tfrac{1}{2} \Ric_{a d} \gamma^{d \mbf{D}'}{}_{\mbf{E}} \sigma^{\mbf{B} \mbf{E}} - \tfrac{1}{4} \Riem_{a b c d} \gamma^{b \mbf{D}'}{}_{\mbf{C}} \gamma^{c d \mbf{B}}{}_{\mbf{D}} \sigma^{\mbf{C} \mbf{D}}	\\	- \tfrac{1}{2} \gamma_a{}^{\mbf{B}}{}_{\mbf{E}'} \slashed{\nabla}{}^{\mbf{D}'}{}_{\mbf{C}} \nu^{\mbf{C} \mbf{E}'} + \tfrac{1}{2} \gamma_{a}{}^{\mbf{D}'}{}_{\mbf{C}} \slashed{\nabla}^{\mbf{C}}{}_{\mbf{E}'}  \nu^{\mbf{B} \mbf{E}'}  \, .
	\end{multline}
	 Tracing \eqref{eq:nab_nu} with respect to $\gamma^{a \mbf{E}'}{}_{\mbf{B}}$ yields
	 \begin{equation}\label{eq:Dnu_skew}
	 	\slashed \nabla^{[\mbf{D}'}{}_{\mbf{C}} \nu^{\mbf{C} \mbf{E}']} = 0 \, .
	 \end{equation}
	 On the other hand, tracing \eqref{eq:nab_nu} with respect to $\gamma^{a \mbf{E}}{}_{\mbf{D}'}$ and rearranging we find
	\begin{align}\label{eq:D_nu}
		2 n \slashed \nabla^{\mbf{E}}{}_{\mbf{D}'} \nu^{\mbf{B}\mbf{D}'}  = \tfrac{1}{2} \Sc \, \sigma^{\mbf{B} \mbf{E}} - \tfrac{1}{4} \Riem_{a b c d} \gamma^{a b \mbf{E}}{}_{\mbf{C}} \gamma^{c d \mbf{B}}{}_{\mbf{D}} \sigma^{\mbf{C} \mbf{D}} - \tfrac{1}{2} \gamma^{a \mbf{E}}{}_{\mbf{D}'} \gamma_{a}{}^{\mbf{B}}{}_{\mbf{E}'} \slashed{\nabla}^{\mbf{D}'}{}_{\mbf{C}} \nu^{\mbf{C} \mbf{E}'} \, .
	\end{align}
	Skewing over the free indices of this expression, we find that $\slashed \nabla^{[\mbf{E}}{}_{\mbf{D}'} \nu^{\mbf{B}]\mbf{D}'} = 0$, where we have used the symmetries of the objects on the right-hand side and the fact that the skewed last term vanishes by \eqref{eq:Dnu_skew}. Equation \eqref{eq:D_nu} does not determine $\slashed \nabla^{(\mbf{D}'}{}_{\mbf{C}} \nu^{\mbf{C} \mbf{E}')}$, so we introduce a new spinor field $\rho^{\mbf{A}' \mbf{B}'}$ defined by \eqref{eq:rho_def}.
	
	Using the decomposition of the Riemann tensor, we find
	\begin{subequations}
	\begin{align}
		\Riem_{a b c d} \gamma^{c d \mbf{B}}{}_{\mbf{D}} \sigma^{\mbf{C} \mbf{D}} & = \Weyl_{a b c d} \gamma^{c d \mbf{B}}{}_{\mbf{D}} \sigma^{\mbf{C} \mbf{D}} + 4 \Rho_{c [a} \gamma^{c}{}_{b]}{}^{\mbf{B}}{}_{\mbf{D}} \sigma^{\mbf{C} \mbf{D}} \, , \label{eq:R->WP0} \\
		\Riem_{a b c d} \gamma^{b \mbf{E}'}{}_{\mbf{C}} \gamma^{c d \mbf{B}}{}_{\mbf{D}} \sigma^{\mbf{C} \mbf{D}} & = \Weyl_{a b c d} \gamma^{b \mbf{E}'}{}_{\mbf{C}} \gamma^{c d \mbf{B}}{}_{\mbf{D}} \sigma^{\mbf{C} \mbf{D}} + 4 \Rho_{a b} \gamma^{b \mbf{E}'}{}_{\mbf{C}} \sigma^{\mbf{B} \mbf{C}} + 2 \gamma_{a}{}^{\mbf{B}}{}_{\mbf{F'}} \Rho_{b c} \gamma^{b \mbf{F}'}{}_{\mbf{C}} \gamma^{c \mbf{E}'}{}_{\mbf{D}} \sigma^{\mbf{C} \mbf{D}} \, , \label{eq:R->WP1} \\
		\Riem_{a b c d} \gamma^{a b \mbf{A}}{}_{\mbf{C}} \gamma^{c d \mbf{B}}{}_{\mbf{D}} \sigma^{\mbf{C} \mbf{D}} & = \Weyl_{a b c d} \gamma^{a b \mbf{A}}{}_{\mbf{C}} \gamma^{c d \mbf{B}}{}_{\mbf{D}} \sigma^{\mbf{C} \mbf{D}} - 4 \Rho \sigma^{\mbf{A} \mbf{B}} \, . \label{eq:R->WP2}
	\end{align}
	\end{subequations}
	Substituting \eqref{eq:D_nu} into \eqref{eq:nab_nu} while making use of \eqref{eq:rho_def} and \eqref{eq:R->WP2}, we obtain \eqref{eq:TwSp2prol1}.
	
	We proceed similarly for the second step of the prolongation.  We apply the Weyl--Dirac operator to equation \eqref{eq:TwSp2prol1} to get
\begin{multline}\label{eq:Dprol1}
	\slashed{\nabla}{}^{\mbf{C}'}{}_{\mbf{B}} \nabla_{a} \nu^{\mbf{B}\mbf{D}'} = - \gamma_{a}{}^{\mbf{B}}{}_{\mbf{E}'} \gamma^{b \mbf{C}'}{}_{\mbf{B}} \nabla_{b} \rho^{\mbf{D}'\mbf{E}'} - \nabla_{b} \Rho_{a c} \gamma^{b \mbf{C}'}{}_{\mbf{B}} \gamma^{c \mbf{D}'}{}_{\mbf{E}} \sigma^{\mbf{B}\mbf{E}} - \Rho_{a b} \gamma^{b \mbf{D}'}{}_{\mbf{E}} \slashed{\nabla}{}^{\mbf{C}'}{}_{\mbf{B}} \sigma^{\mbf{B}\mbf{E}} \\ - \tfrac{1}{4n} \slashed{\nabla}{}^{\mbf{C}'}{}_{\mbf{B}} (\Weyl \circ \sigma)_{a}^{\mbf{D}' \mbf{B}} - \tfrac{1}{16 n^2}  \gamma_{a}{}^{\mbf{D}'}{}_{\mbf{E}} \slashed{\nabla}{}^{\mbf{C}'}{}_{\mbf{B}} (\Weyl \bullet \sigma)^{\mbf{B} \mbf{E}} \, ,
\end{multline}
Again, we commute the Weyl--Dirac operator and the covariant derivative on the left-hand side, and after making use of the identity
\begin{multline*}
	\Riem_{a b c d} \gamma^{b \mbf{C}'}{}_{\mbf{B}} \gamma^{c d \mbf{D}'}{}_{\mbf{E}'} \nu^{\mbf{B} \mbf{E}'} = \Weyl_{a b c d} \gamma^{b \mbf{C}'}{}_{\mbf{B}} \gamma^{c d \mbf{D}'}{}_{\mbf{E}'} \nu^{\mbf{B} \mbf{E}'} \\
	- 8 \Rho_{a c} \gamma^{c [\mbf{D}'}{}_{\mbf{F}} \nu^{\mbf{F} \mbf{C}']} 
	+ 2 \gamma_{a}{}^{\mbf{D}'}{}_{\mbf{F}} \Rho_{b c} \gamma^{b \mbf{C}'}{}_{\mbf{B}} \gamma^{c \mbf{F}}{}_{\mbf{E}'} \nu^{\mbf{B} \mbf{E}'} \, ,
\end{multline*}
we find the left-hand side of \eqref{eq:Dprol1} to be
\begin{multline*}
	2 n \nabla_{a} \rho^{\mbf{C}' \mbf{D}'} - \nabla_{a} \Rho_{b c} \gamma^{b \mbf{D}'}{}_{\mbf{F}} \gamma^{c \mbf{C}'}{}_{\mbf{E}} \sigma^{\mbf{E} \mbf{F}} 
	- \tfrac{1}{2} \gamma_{a}{}^{\mbf{C}'}{}_{\mbf{F}} \Rho_{b c} \gamma^{b \mbf{D}'}{}_{\mbf{B}} \gamma^{c \mbf{F}}{}_{\mbf{E}'} \nu^{\mbf{B} \mbf{E}'} \\ - 2 \Rho_{a c} \gamma^{c \mbf{D}'}{}_{\mbf{E}} \nu^{\mbf{E} \mbf{C}'} + (n-1) \Rho_{a b} \gamma^{b \mbf{C}'}{}_{\mbf{E}} \nu^{\mbf{E} \mbf{D}'} + \tfrac{1}{2} \Rho \gamma_{a}{}^{\mbf{C}'}{}_{\mbf{E}} \nu^{\mbf{E} \mbf{D}'} 
	+ \tfrac{1}{4} \Weyl_{a b c d} \gamma^{b \mbf{C}'}{}_{\mbf{B}} \gamma^{c d \mbf{D}'}{}_{\mbf{E}'} \nu^{\mbf{B} \mbf{E}'} \, ,
\end{multline*}
while the right-hand side reduces to
\begin{multline*}
	\gamma_{a}{}^{\mbf{C}'}{}_{\mbf{B}} \slashed{\nabla}{}^{\mbf{B}}{}_{\mbf{E}'}  \rho^{\mbf{D}'\mbf{E}'} + 2 \nabla_{a} \rho^{\mbf{C}' \mbf{D}'} - \nabla_{b} \Rho_{a c} \gamma^{b \mbf{C}'}{}_{\mbf{B}} \gamma^{c \mbf{D}'}{}_{\mbf{E}} \sigma^{\mbf{B}\mbf{E}} - (n+1) \Rho_{a b} \gamma^{b \mbf{D}'}{}_{\mbf{E}} \nu^{\mbf{E} \mbf{C}'} \\ - \tfrac{1}{4n} \slashed{\nabla}{}^{\mbf{C}'}{}_{\mbf{B}} (\Weyl \circ \sigma)_{a}^{\mbf{D}' \mbf{B}} - \tfrac{1}{16 n^2}  \gamma_{a}{}^{\mbf{D}'}{}_{\mbf{E}} \slashed{\nabla}{}^{\mbf{C}'}{}_{\mbf{B}} (\Weyl \bullet \sigma)^{\mbf{B} \mbf{E}} \, .
\end{multline*}
Thus, using these two expressions, we can solve for $\nabla_{a} \rho^{\mbf{C}' \mbf{D}'}$ in \eqref{eq:Dprol1}, and after some tensorial manipulations, we arrive at
\begin{multline}\label{eq:nabrho}
	2 (n - 1) \nabla_{a} \rho^{\mbf{C}' \mbf{D}'} = \gamma_{a}{}^{\mbf{C}'}{}_{\mbf{B}} \slashed{\nabla}{}^{\mbf{B}}{}_{\mbf{E}'}  \rho^{\mbf{D}'\mbf{E}'} + (\Cot \diamond \sigma)_{a}^{\mbf{D}' \mbf{C}'} \\ 
	+ \tfrac{1}{2} \gamma_{a}{}^{\mbf{C}'}{}_{\mbf{F}} \Rho_{b c} \gamma^{b \mbf{D}'}{}_{\mbf{B}} \gamma^{c \mbf{F}}{}_{\mbf{E}'} \nu^{\mbf{B} \mbf{E}'}   - 2 (n-1) \Rho_{a b} \gamma^{b (\mbf{C}'}{}_{\mbf{E}} \nu^{\mbf{E} \mbf{D}')} - \tfrac{1}{2} \Rho \gamma_{a}{}^{\mbf{C}'}{}_{\mbf{E}} \nu^{\mbf{E} \mbf{D}'}  \\
	- \tfrac{1}{4} (\Weyl \circ \nu)_{a}^{\mbf{C}' \mbf{D}'} - \tfrac{1}{4n} \slashed{\nabla}{}^{\mbf{C}'}{}_{\mbf{B}} (\Weyl \circ \sigma)_{a}^{\mbf{D}' \mbf{B}} - \tfrac{1}{16 n^2}  \gamma_{a}{}^{\mbf{D}'}{}_{\mbf{E}} \slashed{\nabla}{}^{\mbf{C}'}{}_{\mbf{B}} (\Weyl \bullet \sigma)^{\mbf{B} \mbf{E}} \, .
\end{multline}
Tracing this equation and solving for $\slashed{\nabla}^{\mbf{A}}{}_{\mbf{C}'} \rho^{\mbf{C}' \mbf{D}'}$, we find
\begin{multline*}
	2 (2 n - 1) \slashed{\nabla}^{\mbf{A}}{}_{\mbf{C}'} \rho^{\mbf{C}' \mbf{D}'} =   - (2n-1) \Rho_{a b} \gamma^{a \mbf{A}}{}_{\mbf{C}'} \gamma^{b (\mbf{C}'}{}_{\mbf{E}} \nu^{\mbf{E} \mbf{D}')} + (2n-1) \Rho  \nu^{\mbf{A} \mbf{D}'}  \\
	+ (\Cot \bullet \sigma)^{\mbf{D}' \mbf{A}} - \tfrac{1}{4} (\Weyl \bullet \nu)^{\mbf{A} \mbf{D}'} \\
	- \tfrac{1}{4n} \gamma^{a \mbf{A}}{}_{\mbf{C}'} \slashed{\nabla}{}^{\mbf{C}'}{}_{\mbf{B}} (\Weyl \circ \sigma)_{a}^{\mbf{D}' \mbf{B}} - \tfrac{1}{16 n^2}  \gamma^{a \mbf{A}}{}_{\mbf{C}'} \gamma_{a}{}^{\mbf{D}'}{}_{\mbf{E}} \slashed{\nabla}{}^{\mbf{C}'}{}_{\mbf{B}} (\Weyl \bullet \sigma)^{\mbf{B} \mbf{E}} \, .
\end{multline*}
Plugging this expression into \eqref{eq:nabrho} and using \eqref{eq:DircWeylsigTr} and \eqref{eq:DircWeylsigTr2} yields \eqref{eq:TwSp2prol2} as required. At this point, we have a closed system of differential equations.
\end{proof}

In addition, we obtain the following integrability condition:
\begin{lem}\label{lem:ICtwsp2}
	Let $\sigma^{\mbf{A} \mbf{B}} \in \mc{E}^{(\mbf{A} \mbf{B})}_\circ$ be a solution to the twistor equation \eqref{eq:twsp2}. Then the Weyl tensor satisfies the following integrability condition:
	\begin{equation}\label{eq:IC_TwSp2}
	\left( ( \Weyl \cdot \sigma)_{a b}^{(\mbf{C} \mbf{D})} \right)_\circ  = 0 \, ,
	\end{equation}
	where
	\begin{equation*}
		\left( ( \Weyl \cdot \sigma)_{a b}^{(\mbf{C} \mbf{D})} \right)_\circ := (\Weyl \cdot \sigma)_{a b}^{(\mbf{C} \mbf{D})}  - \tfrac{1}{n} \gamma_{[a}{}^{(\mbf{C}}{}_{\mbf{E}'} (\Weyl \circ \sigma)_{b]}^{|\mbf{E}'|\mbf{D})} - \tfrac{1}{4n^2} \gamma_{a b}{}^{(\mbf{C}}{}_{\mbf{E}} (\Weyl \bullet \sigma)^{\mbf{D}) \mbf{E}} \, .
	\end{equation*}
\end{lem}

\begin{proof}[Sketch proof]
	We first take a covariant derivative of \eqref{eq:TwSp2prol0}. We then commute the covariant derivatives in the resulting expression and we make use of \eqref{eq:TwSp2prol1} to eliminate $\nabla_{a} \nu^{\mbf{C} \mbf{D}'}$. Using the fact that $\gamma_{[a}{}^{(\mbf{B}}{}_{\mbf{D}'} \gamma_{b]}{}^{\mbf{C})}{}_{\mbf{E}'} \rho^{\mbf{D}' \mbf{E}'} = 0$ together with the expression \eqref{eq:R->WP0} yields \eqref{eq:IC_TwSp2}.
\end{proof}

\begin{rem}
	Using the transformation rule \cite[equation (C.2)]{Taghavi-Chabert2016}, we find that under a conformal change of metrics, these transform as in \eqref{eq:trans_twsp}. Making use of the transformations \eqref{eq:Sch+Cot_tr} and \eqref{eq:trans_twsp} together with commutation relations \eqref{eq:ClComrel}, we can compute the transformation rules of the tensors \eqref{eq:ClifWeyl}:
	\begin{subequations}\label{eq:ClifWeylTr}
		\begin{align}
			\wh{(\Weyl \bullet \nu)}{}^{\mbf{B} \mbf{C}'} & = (\Weyl \bullet \nu)^{\mbf{B} \mbf{C}'} +  \Upsilon^{d} \gamma_{d}{}^{\mbf{C}'}{}_{\mbf{E}} (\Weyl \bullet \sigma)^{\mbf{B} \mbf{E}} + 4 \Upsilon^{a} (\Weyl \circ \sigma)_{a}^{\mbf{C}' \mbf{B}}\, , \\
			\wh{(\Weyl \circ \nu)}{}_{a}^{\mbf{B}' \mbf{C}'} & = (\Weyl \circ \nu)_{a}^{\mbf{B}' \mbf{C}'} +  \Upsilon^{d} \gamma_{d}{}^{\mbf{C}'}{}_{\mbf{D}} (\Weyl \circ \sigma)_{a}^{\mbf{D} \mbf{B}'} + 4 \Upsilon^{d} (\Weyl \diamond \sigma)_{d a}^{\mbf{C}' \mbf{B}'} \, , \\
			\wh{(\Cot \bullet \sigma)}{}^{\mbf{C}' \mbf{B}} & = (\Cot \bullet \sigma)^{\mbf{C}'\mbf{B}} + \Upsilon^{a} (\Weyl \circ \sigma){}_{a}^{\mbf{C}' \mbf{B}} \, , \\
			\wh{(\Cot \diamond \sigma)}{}^{\mbf{B}' \mbf{C}'}_{a} & = (\Cot \diamond \sigma)^{\mbf{B}' \mbf{C}'}_{a} + \Upsilon^{d} (\Weyl \diamond \sigma){}_{d a}^{\mbf{B}' \mbf{C}'} \, .
		\end{align}
	\end{subequations}

In addition, by Lemma \ref{lem:Dsig}, we find that
\begin{align*}
	(\Weyl \bullet \sigma)^{\mbf{B} \mbf{C}} & = 0 \, , & \Longrightarrow & &  (\Cot \bullet \sigma)^{ \mbf{C}' \mbf{B}} - \tfrac{1}{4} (\Weyl \bullet \nu)^{\mbf{B} \mbf{C}'}  = 0 \, ,   \\
	(\Weyl \circ \sigma)_{a}^{\mbf{C}' \mbf{B}} & = 0 \, , & \Longrightarrow & &
	\left\{ \begin{aligned}
		(\Weyl \circ \nu)_{a}^{(\mbf{B}' \mbf{C}')} - 4 (\Cot \diamond \sigma)_{a}^{(\mbf{B}' \mbf{C}')} = 0 \, , \\
		(\Weyl \circ \nu)_{a}^{[\mbf{B}' \mbf{C}']} + 4 (\Cot \diamond \sigma)_{a}^{[\mbf{B}' \mbf{C}']} = 0 \, , \\
		(\Weyl \bullet \sigma)^{\mbf{B} \mbf{C}} = (\Cot \bullet \sigma)^{\mbf{C}' \mbf{B}} = (\Weyl \bullet \nu)^{\mbf{B} \mbf{C}'} = 0\, .
	\end{aligned}
	\right.  
\end{align*}
all of which are conformally invariant.
\end{rem}

Finally, in order to describe solutions to the twistor equation in terms of the tractor spin bundle, we introduce the linear map $\Psi_{a} : \bigcircledcirc^2 \mc{T}_{\mathrm{spin}} \longrightarrow T^* M \otimes \bigcircledcirc^2  \mc{T}_{\mathrm{spin}}$ by
\begin{multline}\label{eq:def}
	\Psi_a
	\begin{pmatrix}
		\sigma^{\mbf{B} \mbf{C}} \\
		\nu^{\mbf{B}\mbf{C}'} \\
		\rho^{\mbf{B}'\mbf{C}'}
	\end{pmatrix}
	= \\ 
	\begin{pmatrix}
		0 \\
		 \tfrac{1}{4n} (\Weyl \circ \sigma)_{a}^{\mbf{C}' \mbf{B}} + \tfrac{1}{16n^2}  \gamma_{a}{}^{\mbf{C}'}{}_{\mbf{D}} (\Weyl \bullet \sigma)^{\mbf{B} \mbf{D}} \\
		- \tfrac{1}{n} (\Cot \diamond \sigma)^{(\mbf{B}' \mbf{C}')}_{a} - \tfrac{1}{4n^2} \gamma_{a}{}^{(\mbf{B}'}{}_{\mbf{F}} (\Cot \bullet \sigma)^{\mbf{C}') \mbf{F}} + \tfrac{1}{4n} (\Weyl \circ \nu)_{a}^{(\mbf{B}' \mbf{C}')} 
		+ \tfrac{1}{16n^2} \gamma_{a}{}^{(\mbf{B}'}{}_{\mbf{F}}   (\Weyl \bullet \nu)^{\mbf{F} \mbf{C}')}
	\end{pmatrix} \, .
\end{multline}
On comparing the prolongation equations \eqref{eq:TwSp2prol} with the connection \eqref{eq:spin_tractor2} and the map $\Psi$ defined by \eqref{eq:def}, we deduce:
\begin{thm}\label{thm:prltw2sp}
	Solutions to the valence-two twistor equation \eqref{eq:twsp2} are in one-to-one correspondence
	with sections of $\bigcircledcirc^2 \mc{T}_{\mathrm{spin}}$ parallel with respect to the connection $\nabla' = \nabla + \Psi$, where $\nabla$ is the tractor spin connection \eqref{eq:spin_tractor2} and $\Psi$ is the map from $\bigcircledcirc^2 \mc{T}_{\mathrm{spin}}$ to $\bigcircledcirc^2 \mc{T}_{\mathrm{spin}} \otimes T^* M$ defined by \eqref{eq:def}.
\end{thm}

\begin{rem}
	In dimension four, the twistor equation \eqref{eq:twsp2} reduces to $\nabla_{\mbf{D'} (\mbf{A}} \sigma_{\mbf{B}\mbf{C})} = 0$ and its prolongation is given in \cite{Tod2026} in Riemannian signature, see also \cite{Penrose1967,Dunajski2010}. The integrability condition \eqref{eq:IC_TwSp2} reduces to $\Weyl_{(\mbf{A} \mbf{B} \mbf{C}}{}^{\mbf{E}} \sigma_{\mbf{D}) \mbf{E}} = 0$. Here, $\Weyl_{\mbf{A} \mbf{B} \mbf{C} \mbf{D}}$ is the anti-self-dual part of the Weyl tensor in spinorial form. This implies that when non-zero, the anti-self-dual Weyl tensor is of Petrov type D if $\sigma_{\mbf{A}\mbf{B}}$ is non-degenerate, or of Petrov type N otherwise. We may therefore regard equation \eqref{eq:IC_TwSp2} as a higher-dimensional candidate for the generalisation of the Petrov type D condition. 
\end{rem}
	
\subsection{Higher-valence spinors}\label{sec:hi-val}
The twistor equations on valence-one spinor fields \eqref{eq:twistor} and on valence-two spinor fields \eqref{eq:twsp2} generalise to higher valences: we define a \emph{twistor $\ell$-spinor} to be a section $\sigma^{\mbf{A}_1 \ldots \mbf{A}_\ell}$ of $\mc{E}^{(\mbf{A}_1 \ldots \mbf{A}_\ell)}_\circ = \bigcircledcirc^\ell S_- $, i.e.\
\begin{equation*}
	\sigma^{\mbf{A}_1 \mbf{A}_2 \ldots \mbf{A}_\ell} \gamma^{a \mbf{B}'}{}_{\mbf{A}_1} \gamma_{a}{}^{\mbf{C}'}{}_{\mbf{A}_2} = 0 \, ,
\end{equation*}
or equivalently
\begin{align*}
		\sigma^{\mbf{A}_1 \mbf{A}_2 \ldots \mbf{A}_\ell} \gamma^{(k)}_{\mbf{A}_1 \mbf{A}_2} & = 0 \, , & \mbox{for all $k \equiv n\pmod{4}$, $k<n$,} 
\end{align*}
which satisfies the conformally invariant differential equation
\begin{align}\label{eq:tw_eq_any_val}
	\nabla_b \sigma^{\mbf{A}_1 \ldots \mbf{A}_\ell} + \frac{\ell}{2(n+\ell-1)}\gamma_b{}^{(\mbf{A}_1}{}_{\mbf{C}'} \nu^{\mbf{A}_2 \ldots \mbf{A}_\ell) \mbf{C}'} & = 0 \, ,
\end{align}
where $\nu^{\mbf{A}_1 \ldots \mbf{A}_{\ell-1}  \mbf{B}'} := \gamma^{a \mbf{B}'}{}_{\mbf{C}} \nabla_a \sigma^{\mbf{A}_1 \ldots \mbf{A}_{\ell-1} \mbf{C}} \in \mc{E}^{(\mbf{A}_1 \ldots \mbf{A}_{\ell-1}) \mbf{B}'}_\circ = \bigcircledcirc^{\ell-1} S_- \circledcirc S_+ [-1]$, i.e.\
\begin{align*}
	\nu^{\mbf{A}_1 \mbf{A}_2 \ldots \mbf{A}_{\ell-1} \mbf{B}'} \gamma^{a \mbf{C}'}{}_{\mbf{A}_1} \gamma_{a}{}^{\mbf{D}}{}_{\mbf{B}'} & = - 2 \nu^{\mbf{D} \mbf{A}_2 \ldots \mbf{A}_{\ell-1} \mbf{C}'} \, .
\end{align*}
Conformal invariance can be established by making use of the fact that $\sigma^{\mbf{A}_1 \ldots \mbf{A}_\ell}$ is irreducible. In this case, the prolongation procedure is expected to yield $\ell$ spinor fields, and gives rise to a section of the $\ell$-th Cartan product of the spin tractor bundle \eqref{eq:CartanSpinTr}, parallel with respect to a certain linear connection. This story fits the Bernstein--Gel'fand--Gel'fand (BGG) machinery \cite{Bernstein1975,Cap2001}. Indeed, for any $\ell\geq 1$, equation \eqref{eq:tw_eq_any_val} is an instance of a so-called first BGG operator.	
	
	\section{Conformal Patterson--Walker spaces}\label{sec:PW}
		We briefly recall the construction given in \cite{Hammerl2019}. We shall by and large use the same notation, but will also introduce some modifications to avoid abuse of notation and make our treatment more precise.
	
	\subsection{Projective structures} \label{sec:proj_geo}
	In this section, $M$ will now denote an oriented manifold of dimension $n$. Upper and lower capital Roman indices will adorn sections of the tangent bundle $T M$ and cotangent bundle $T^* M$ respectively. We shall use the abstract index notation $\mc{E}^A = T M$ and $\mc{E}_A = T^* M$, and so on. As usual, symmetrisation and skew-symmetrisation will be denoted by round and square brackets respectively, e.g.\ $\alpha_{(A B)} = \frac{1}{2}(\alpha_{A B} + \alpha_{B A})$ and $\beta_{[A B]} = \frac{1}{2}(\beta_{A B} - \beta_{B A})$, while we shall adorn a tensor with a circle ${}_\circ$ to denote its trace-free part, e.g.\ $(T^{A}_{B})_\circ = T^{A}_{B} - \frac{1}{n}\delta^{A}_{B} T^{C}_{C}$.
	
	We endow $M$ with a projective structure $\mbf{p}$, i.e.\ an equivalence class of torsion-free affine connections that share the same geodesics as unparametrised curves. Equivalently, any pair of connections $\nabla$ and $\wh{\nabla}$ in $\mbf{p}$ differ by a one-form $\Upsilon$, i.e.\
	\begin{align}\label{eq:PrCh}
	& \wh{\nabla}_A \alpha_{B} = \nabla_{A} \alpha_{B} - 2 \Upsilon_{(A} \alpha_{B)} \, . & \mbox{for any $\alpha_{A} \in \mc{E}_{A}$,}
	\end{align}
	For each real $w$, there are associated density bundles, denoted $\mc{E}(w)$, with the property that each positive section $\sigma$ of $\mc{E}(1)$, up to a constant factor, determines a so-called \emph{special connection} $\nabla$ from the requirement that $\nabla \sigma = 0$. Equivalently, $\nabla$ preserves a volume form $\varepsilon_{A_1 \ldots A_n}$. The correspondence is effected by means of the \emph{projective volume form} $\bm{\varepsilon}_{A_1 \ldots A_n} \in \mc{E}_{A_1 \ldots A_n}(n+1)$ via $\varepsilon_{A_1 \ldots A_n} = \sigma^{-n-1} \bm{\varepsilon}_{A_1 \ldots A_n}$. Here, as elsewhere, we write $E(w)$ for $E \otimes \mc{E}(w)$, where $E$ is any vector bundle on $M$.	
	
	The curvature tensor $\Riem_{A B}{}^{C}{}_{D}$ of any special connection $\nabla$ in $\mbf{p}$ splits into its trace-free part $\Weyl_{A B}{}^{C}{}_{D}$, the so-called \emph{projective Weyl tensor}, and the \emph{projective Schouten tensor} $\Rho_{A B}$, symmetric in its indices, i.e.\
	\begin{equation}\label{eq:R=W+P}
		\Riem_{A B}{}^{D}{}_{C} = \Weyl_{A B}{}^{D}{}_{C} + 2 \, \delta^D_{[A} \Rho_{B] C} \, .
	\end{equation}
	If $\nabla$ is not special, then the Schouten tensor is no longer symmetric, and formula \eqref{eq:R=W+P} includes an additional trace term. We shall also need the projective Cotton tensor as
	\begin{equation*}
		\Cot_{A B C} = 2 \nabla_{[B} \Rho_{C] A} \, .
	\end{equation*}
	
	The projective Weyl tensor is projectively invariant, while under a change of connections of $\mbf{p}$, the projective Schouten tensor transforms as
	\begin{equation}
		\wh{\Rho}_{A B} = \Rho_{A B} - \nabla_{A} \Upsilon_{B} + \Upsilon_{A} \Upsilon_{B} \, .
	\end{equation}
	
\subsection{Associated conformal Patterson--Walker structure}\label{sec:confPW}
	We shall work on the total space of the weighted cotangent bundle $T^* M (2)$ with the zero section removed, $\wt{M} := T^* M (2) \setminus \{ 0\} \accentset{\pi}{\longrightarrow} M$. We recall that the vertical bundle $V := \ker \pi_* \subset T \wt{M}$ is fibrewise isomorphic to $T^* M(2)$, while a special connection $\nabla$ in $\mbf{p}$ determines a horizontal distribution $H$ on $\wt{M}$ fibrewise isomorphic to $T M$. For this reason, we shall use the abstract index notation $\wt{\mc{E}}_{A} = V$ and $\wt{\mc{E}}^{A} = H$. The natural pairing of $V$ and $H$ gives rise to a \emph{Patterson--Walker metric} $g$ on $\wt{M}$, of signature $(n,n)$, with the requirement that both $V$ and $H$ are totally isotropic. If $x^{A}$ are local coordinates on $M$ and $p_{A}$ are fibre coordinates on $\wt{M}$, then $g$ can be expressed as
	\begin{align*}
		g & = 2 \left(\d p_A - \Gamma_{A}{}^{C}{}_{B} p_{C} \d x^{B}\right) \odot \d x^A \, ,
	\end{align*}
	where $\Gamma_{A}{}^{C}{}_{B}$ are the Christoffel symbols of $\nabla$. Here, $\d p_A - \Gamma_{A}{}^{C}{}_{B} p_{C} \d x^{B}$ and $\d x^{A}$ annihilate $H$ and $V$ respectively.
	
	Notationally, quantities depending on the fibre coordinates $p_{A}$ will be adorned with a tilde, but in order to alleviate the notation, this will not be consistently observed. Naturally, we shall follow the abstract index notation already introduced in Section \ref{sec:twsp} in the context of conformal structures, but now adorned with tildes: thus, $\wt{\mc{E}}^a = T \wt{M}$ and $\wt{\mc{E}}_a = T^* \wt{M}$, and so on.
	
	A projective change of connections on $M$ induces a conformal change of metrics on $\wt{M}$, and the conformal structure $\mbf{c}$ thus constructed on $\wt{M}$ will be referred to as the \emph{conformal Patterson--Walker structure}. We note that for any weight $w \in \R$, the pullback of the density bundle $\pi^* \mc{E}(w)$ injects into $\wt{\mc{E}}[w]$. In particular, positive densities in $\pi^* \mc{E}(1)$ precisely consist of the conformal scales corresponding to the Patterson--Walker metrics.

	We introduce splitting operators\footnote{These were denoted $\check{\eta}^{a}_{A}$ and $\chi_{a}^{A}$ respectively in \cite{Hammerl2019}.}
	\begin{align*}
		\delta^a_A &: \wt{\mc{E}}_{a} \rightarrow \wt{\mc{E}}_{A} \, , & \delta_{a}^{A} & : \wt{\mc{E}}^{a} \rightarrow \wt{\mc{E}}^{A}  \, ,
	\end{align*}
	both unweighted, which satisfy the relations
	\begin{align*}
		\delta^a_{A} \delta_{a}^{B} & = \delta^{B}_{A} \, , 	&	\delta^a_{A} \delta_{a B} & = 0 \, , & \delta^{a A} \delta_{a}^{B} & = 0  \, . 
	\end{align*}
	Let us emphasise that lower case indices can be raised and lowered by means of $\bm{g}_{a b}$, but the upper case ones are immovable. We can view $(\delta_a^{A} \, , \delta_{a A})$ as a coframe adapted to the splitting $T \wt{M} = H \oplus V$. Under a projective change \eqref{eq:PrCh},	these transform as
	\begin{align}\label{eq-hor-proj-ch}
		\wh{\delta}_{a}^{A} & = \delta_{a}^{A} \, , &  \wh{\delta}_{a A} & = \delta_{a A} + \left( p_A \Upsilon_B - p_B \Upsilon_A \right) \delta_a^B \, .
	\end{align}
	Here, both $\delta_{a A}$ and $p_A$ carry a conformal weight of $2$.
	
	The conformal Patterson--Walker structure also admits a conformal Killing field $k^a$, which is a homothety for each Patterson--Walker metric $g$, i.e.\ $\mathsterling_k g = 2 g$. It is vertical and can be expressed as
	\begin{align*}
		& k = 2 p_{A} \parderv{}{p_A} \, , & \mbox{i.e.} &&  k_{a} = 2 p_A \delta_a^A \, .
	\end{align*}
	It satisfies
	\begin{align}\label{eq:Dk=g+m}
		\wt{\nabla}_{a} k_{b} = 2 \, \delta_{a C} \delta_{b}^{C} & = g_{a b} + \mu_{a b} \, , 
	\end{align}
	where
	\begin{equation}\label{eq:mu}
		\mu_{a b} := \wt{\nabla}_{[a} k_{b]} \, .
	\end{equation}
	
	For each Patterson--Walker metric $g$ in $\mbf{c}$, we denote its corresponding Levi-Civita connection by $\wt{\nabla}$. Then, for any vector field $\wt{v}^a = \delta^a_A \wt{v}^A + \delta^{a A} \wt{\alpha}_{A}$, we have
	\begin{subequations}
	\begin{align}
		\delta^{a A} \wt{\nabla}_{a} \wt{v}^{b} & = \left( \parderv{}{p_A} \wt{v}^B \right) \delta_B^b + \left( \parderv{}{p_A} \wt{\alpha}_B \right) \delta^{B b} \, , \label{eq:cov_der_V} \\
		\delta^{a}_{A} \wt{\nabla}_a \wt{v}^b & = \left( \nabla_{A} \wt{v}^{B} + \Gamma_{A}{}^{C}{}_{D} p_{C} \parderv{}{p_{D}} \wt{v}^{B} \right) \delta^b_B + \left( \nabla_{A} \wt{\alpha}_{B} + \Gamma_{A}{}^{C}{}_{D} p_{C} \parderv{}{p_{D}} \wt{\alpha}_{B} \right) \delta^{b B} \nonumber\\
		& \qquad  \qquad \qquad \qquad - \wt{v}^{C} \Riem_{C B}{}^{D}{}_{A} p_{D} \delta^{b B} \, , \label{eq:covD}
	\end{align}
	where $\nabla_{A}$ is the corresponding special connection in $\mbf{p}$ and $\Riem_{A B}{}^{D}{}_{C}$ its curvature. In particular, for a function of the form $\wt{f} = v^{A} p_{A} = \frac{1}{2} k_a \delta^a_A v^A$, where $v^{A}=v^{A}(x)$, we have
	\begin{align}\label{eq:covDf}
		\wt{\nabla}_a \wt{f} & = (\nabla_{A} v^{B} )p_{B} \delta_a^A  + v^{A} \delta_{a A} \, .
	\end{align}
\end{subequations}

	\begin{rem}
	The Patterson--Walker conformal structure in fact extends smoothly across the zero section, which corresponds to the zero locus of the homothety $k$. Its removal only ensures that tensor fields that are homogeneous in $p_{A}$ of negative degree are still well defined on $(\wt{M},\mbf{c})$.
\end{rem}
	
	\subsection{Spinor fields on conformal Patterson--Walker spaces}\label{sec:CPW_spinors}
	The Patterson--Walker conformal space $(\wt{M},\mbf{c}) \stackrel{\pi}{\longrightarrow} (M,\mbf{p})$ also admits a conformal spin structure and irreducible real spinor bundles $\wt{S}_\pm$. In other words, for each choice of special connection $\nabla \in \mbf{p}$, the associated Patterson--Walker space $(\wt{M},g)$ is spin, in the sense that under the assumption that $M$ is oriented, the $\SO_0(n,n)$-frame bundle lifts to a principal $\Spin_0(n,n)$-bundle --- here, $\SO_0(n,n)$ and $\Spin_0(n,n)$ are the connected components of the special orthogonal group $\SO(n,n)$ and spin group $\Spin(n,n)$ respectively. We shall review the construction below developing a spinor calculus adapted to the conformal Patterson--Walker geometry.
	
	\subsubsection{The Chevalley bundle}
	Let us choose a special connection $\nabla$ in $\mbf{p}$. Then $(\wt{M},g)$ is a Patterson--Walker geometry, where $g$ is the metric associated to $\nabla$, and $\nabla$ splits the tangent bundle $T \wt{M}$ into its horizontal and vertical parts $H$ and $V$ respectively as explained earlier. The Clifford algebra bundle $\Cl(T \wt{M},g)$ is isomorphic to $\bigwedge^\bullet T \wt{M}$ equipped with the Clifford multiplication. Following the terminology of \cite{Budinich1988}, we then define the \emph{(Chevalley) spinor bundle} over $\wt{M}$ as the $\Cl(T \wt{M})$-module bundle $\bigwedge^\bullet H$, which splits into even and odd parts $\bigwedge^{\rm{ev}} H$ and $\bigwedge^{\rm{odd}} H$ respectively.  To account for projective changes of connections and view it as a genuine spinor bundle (see Section \ref{sec:spin_str}), we must twist $\bigwedge^\bullet H$ by the inverse square root of the determinant line bundle of $H$, which is trivialised by each choice of volume form on $(M,\mbf{p})$. The spinor bundle over $(\wt{M},g)$ will thus be defined to be
	\begin{equation*}
		\wt{S} := \bigwedge^\bullet H \otimes |\bigwedge^n H|^{-\tfrac{1}{2}} \, .
	\end{equation*}	
	In addition, $\nabla$ singles out a distinguished volume form $\varepsilon$ (up to a constant factor), with the property that $\nabla \varepsilon = 0$, which pulls back to a nowhere vanishing section $\pi^* \varepsilon$ of $\bigwedge^n \Ann(V) \cong \bigwedge^n H^*$, and thus, to a nowhere vanishing section $\chi := 1 \otimes |\pi^* \varepsilon|^{\tfrac{1}{2}}$ of the trivial subbundle $\bigwedge^0 H \otimes |\bigwedge^n H|^{-\tfrac{1}{2}}$ of $\wt{S}_+$. This spinor field is thus pure, being annihilated by the vertical distribution $V$.
	
	Using the spinor abstract notation of Section \ref{sec:twsp}, this time adorned with tildes, i.e.\ $\wt{\mc{E}}^{\mbf{A}'} = \wt{S}_+$ and $\wt{\mc{E}}^{\mbf{A}} = \wt{S}_-$, we have that $V = \ker \chi^{\mbf{A}}_{a}$. It will also be convenient to fix a pure spinor $\check{\eta}_{\mbf{A}'}$ annihilated by the horizontal distribution $H$ chosen to be such that $\chi^{\mbf{A}'} \check{\eta}_{\mbf{A}'} = -\tfrac{1}{2}$. The Clifford action of $\bigwedge^\bullet T \wt{M}$ on $\chi^{\mbf{A}'}$ and $\check{\eta}_{\mbf{A}'}$ then generates the spinor space $\wt{S}$ and its dual $\wt{S}^*$. In this case, the splitting operators $\delta_{a}^{A}$ and $\delta^{a}_{A}$ on $T \wt{M}$ and $T^* \wt{M}$ induce splitting operators on $\wt{S}_\pm$ and their duals as follows:
	\begin{subequations}\label{eq:spinfr}
		\begin{align}
			\delta^{\mbf{A}}_{A} & := \delta^{a}_{A} \gamma_{a}{}^{\mbf{A}}{}_{\mbf{B'}} \chi^{\mbf{B'}} \, , & \delta^{\mbf{A}}_{A B C} & := \delta^{a}_{A} \delta^{b}_{B} \delta^{c}_{C} \gamma_{a b c}{}^{\mbf{A}}{}_{\mbf{B'}} \chi^{\mbf{B'}}	\, , & \ldots \\
			\delta_{\mbf{A}}^{A} & := \delta^{a A} \gamma_{a}{}^{\mbf{B'}}{}_{\mbf{A}} \check{\eta}_{\mbf{B'}} \, , & \delta_{\mbf{A}}^{A B C} & := \delta^{a A} \delta^{b B} \delta^{c C} \gamma_{a b c}{}^{\mbf{B'}}{}_{\mbf{A}} \check{\eta}_{\mbf{B'}} \, , & \ldots\\
			\delta^{\mbf{A'}}_{A B} & := \delta^{a}_{A} \delta^{b}_{B} \gamma_{a b}{}^{\mbf{A'}}{}_{\mbf{B'}} \chi^{\mbf{B'}} \, ,	& \delta^{\mbf{A'}}_{A B C D} & := \delta^{a}_{A} \delta^{b}_{B} \delta^{c}_{C} \delta^{d}_{D} \gamma_{a b c d}{}^{\mbf{A'}}{}_{\mbf{B'}} \chi^{\mbf{B'}} \, , & \ldots \\
			\delta_{\mbf{A'}}^{A B} & := \delta^{a A} \delta^{b B} \gamma_{a b}{}^{\mbf{B'}}{}_{\mbf{A'}} \check{\eta}_{\mbf{B'}} \, ,	&
			\delta_{\mbf{A'}}^{A B C D} & := \delta^{a A} \delta^{b B} \delta^{c C} \delta^{d D} \gamma_{a b c d}{}^{\mbf{B'}}{}_{\mbf{A'}} \check{\eta}_{\mbf{B'}} \, , & \ldots 
		\end{align}
	\end{subequations}
	and so on. 	Note that $\delta^{\mbf{A}}_{A_1 \ldots A_{\ell}}$, $\delta^{\mbf{A}'}_{A_1 \ldots A_{\ell}}$ have conformal weight $\ell$, while $\delta_{\mbf{A}}^{A_1 \ldots A_{\ell}}$ and $\delta_{\mbf{A}'}^{A_1 \ldots A_{\ell}}$ have weight $-\ell$. We may think of these as spinor frames induced from the splitting $V \oplus H$ and these provide injectors from $\bigwedge^{\rm{ev}} H$ into $\wt{S}_+$ and from $\bigwedge^{\rm{odd}} H$ into $\wt{S}_-$. The relation between $\chi^{\mbf{A}'}$ and $\pi^* \bm{\varepsilon}$ then becomes more apparent: up to a constant factor, we have
	\begin{align*}
		\delta^{A_1 \ldots A_n}_{\mbf{A}'} \bm{\varepsilon}_{A_1 \ldots A_n} & = \chi^{\mbf{B}'} \varepsilon_{\mbf{B}'\mbf{A}'} \, , & \mbox{$n$ even,} \\
	\delta^{A_1 \ldots A_n}_{\mbf{A}} \bm{\varepsilon}_{A_1 \ldots A_n} & = \chi^{\mbf{B}'} \varepsilon_{\mbf{B}'\mbf{A}} \, , & \mbox{$n$ odd,}
	\end{align*}
where $\varepsilon_{\mbf{A}'\mbf{B}'}$ and $\varepsilon_{\mbf{A}'\mbf{B}}$ are the spin invariant bilinear forms when $n$ is even and odd respectively.

	The Clifford action restricted to $T \wt{M}$ on the spinor frame and coframe becomes:
	\begin{subequations}\label{eq:spinfr_action}
		\begin{align}
			\delta^a_{B} \gamma_{a}{}^{\mbf{B}'}{}_{\mbf{A}} \delta_{\mbf{B'}}^{A_1 \ldots A_{2j}} & = 4 j \delta^{[A_1}_{B} \delta^{A_2 \ldots A_{2j}]}_{\mbf{A}} \, , & \delta^a_{B} \gamma_{a}{}^{\mbf{B}}{}_{\mbf{A}'} \delta_{\mbf{B}}^{A_1 \ldots A_{2j-1}} & = - 2 (2j - 1) \delta^{[A_1}_{B} \delta^{A_2 \ldots A_{2j-1}]}_{\mbf{A}'} \, , \\
			\delta_a^{B} \gamma^{a \mbf{A}}{}_{\mbf{B}'} \delta^{\mbf{B'}}_{A_1 \ldots A_{2j}} & = -4 j \delta_{[A_1}^{B} \delta_{A_2 \ldots A_{2j}]}^{\mbf{A}} \, , 	&	\delta_a^{B} \gamma^{a \mbf{A}'}{}_{\mbf{B}} \delta^{\mbf{B}}_{A_1 \ldots A_{2j-1}} & = - 2 (2j - 1) \delta_{[A_1}^{B} \delta_{A_2 \ldots A_{2j-1}]}^{\mbf{A}'} \, .
		\end{align}
	\end{subequations}

	In the light of these definitions, bold indices can be thought of as multi-indices. Thus, as described in \cite{Taghavi-Chabert2016}, we obtain a direct sum decomposition of each of the spinor spaces into irreducible $\SL(n)$-subbundles, where $\SL(n)$ is the stabiliser of both $\chi^{\mbf{A}'}$ and $\check{\eta}_{\mbf{A}'}$ at a point. Moreover, the spinors in \eqref{eq:spinfr} are eigenspinors of $\mu_{a b} = 2 \delta_{[a A} \delta_{b]}^{A}$ as defined by \eqref{eq:mu}. Defining
	\begin{subequations}\label{eq:spin_components}
	\begin{align}
		\wt{\sigma}^{\mbf{A}'}_{(0)} & = \wt{\sigma}^{0} \chi^{\mbf{A}'} \, , & 
		\wt{\alpha}_{\mbf{A}'}^{(0)} & = \wt{\alpha}_{0} \check{\eta}_{\mbf{A}'} \, ,  \\
		\wt{\sigma}^{\mbf{A}'}_{(2j)} & = \wt{\sigma}^{A_1 \ldots A_{2j}} \delta^{\mbf{A}'}_{A_1 \ldots A_{2j}} \, , & 
		\wt{\alpha}_{\mbf{A}'}^{(2j)} & = \wt{\alpha}_{A_1 \ldots A_{2j}} \delta_{\mbf{A}'}^{A_1 \ldots A_{2j}} \, , & j & = 1 , \ldots, \lfloor{\tfrac{n}{2}} \rfloor  \, , \\
		\wt{\sigma}^{\mbf{A}}_{(2j - 1)} & = \wt{\sigma}^{A_1 \ldots A_{2j-1}} \delta^{\mbf{A}}_{A_1 \ldots A_{2j - 1}} \, , &
		\wt{\alpha}_{\mbf{A}}^{(2j - 1)} & = \wt{\alpha}_{A_1 \ldots A_{2j-1}} \delta_{\mbf{A}}^{A_1 \ldots A_{2j - 1}} \, , & j & = 1 , \ldots, \lceil{\tfrac{n}{2}} \rceil  \, ,
	\end{align}
	\end{subequations}
	for some $\wt{\sigma}^{A_1 \ldots A_{k}} \in \wt{\mc{E}}^{[A_1 \ldots A_{k}]}[w-k]$ and $\wt{\alpha}_{A_1 \ldots A_{k}} \in \wt{\mc{E}}_{[A_1 \ldots A_{k}]}[w+k]$, $k=1,\ldots,n$, we have, for each $j$,
	\begin{subequations}\label{eq:eigenspinors}
		\begin{align}
			- \tfrac{1}{4} \mu_{a b} \gamma^{a b}{}^{\mbf{A}'}{}_{\mbf{B}'} \wt{\sigma}^{\mbf{B}'}_{(0)} & = - \tfrac{n}{2} \wt{\sigma}^{\mbf{A}'}_{(0)} &
			- \tfrac{1}{4} \mu_{a b} \gamma^{a b}{}^{\mbf{B}'}{}_{\mbf{A}'} \wt{\alpha}_{\mbf{B}'}^{(0)} & = - \tfrac{n}{2} \wt{\alpha}_{\mbf{A}'}^{(0)}  \, , \\
			- \tfrac{1}{4} \mu_{a b} \gamma^{a b}{}^{\mbf{A}'}{}_{\mbf{B}'} \wt{\sigma}^{\mbf{B}'}_{(2j)} & = - \tfrac{n-4j}{2} \wt{\sigma}^{\mbf{A}'}_{(2j)} \, , & 
			- \tfrac{1}{4} \mu_{a b} \gamma^{a b}{}^{\mbf{B}'}{}_{\mbf{A}'} \wt{\alpha}_{\mbf{B}'}^{(2j)} & = - \tfrac{n-4j}{2} \wt{\alpha}_{\mbf{A}'}^{(2j)} \, , \\
			- \tfrac{1}{4} \mu_{a b} \gamma^{a b}{}^{\mbf{A}}{}_{\mbf{B}} \wt{\sigma}^{\mbf{B}}_{(2j-1)} & = - \tfrac{n-4j + 2}{2} \wt{\sigma}^{\mbf{A}}_{(2j-1)} \, , &
			- \tfrac{1}{4} \mu_{a b} \gamma^{a b}{}^{\mbf{B}}{}_{\mbf{A}} \wt{\alpha}_{\mbf{B}}^{(2j-1)} & = - \tfrac{n-4j + 2}{2} \wt{\alpha}_{\mbf{A}}^{(2j-1)}  \, .  
		\end{align}
	\end{subequations}	
	Then,
	\begin{subequations}
		\begin{align}
			\wt{\sigma}^{\mbf{A}'} & := \wt{\sigma}^{\mbf{A}'}_{(0)} + \wt{\sigma}^{\mbf{A}'}_{(2)} + \ldots = \sum_{j=0}^{\lfloor{\tfrac{n}{2}} \rfloor} \wt{\sigma}^{\mbf{A}'}_{(2j)} \, , &
			\wt{\sigma}^{\mbf{A}} & := \wt{\sigma}^{\mbf{A}}_{(1)} + \wt{\sigma}^{\mbf{A}}_{(3)} + \ldots = \sum_{j=1}^{\lceil{\tfrac{n}{2}} \rceil} \wt{\sigma}^{\mbf{A}}_{(2j-1)} \, , \label{eq:v_exp}\\
			\wt{\alpha}_{\mbf{A}'} & := \wt{\alpha}_{\mbf{A}'}^{(0)} + \wt{\alpha}_{\mbf{A}'}^{(2)} + \ldots = \sum_{j=0}^{\lfloor{\tfrac{n}{2}} \rfloor} 	\wt{\alpha}_{\mbf{A}'}^{(2j)} \, , &
			\wt{\alpha}_{\mbf{A}} & := \wt{\alpha}_{\mbf{A}}^{(1)} + \wt{\alpha}_{\mbf{A}}^{(3)} + \ldots = \sum_{j=1}^{\lceil{\tfrac{n}{2}} \rceil} \wt{\alpha}_{\mbf{A}}^{(2j-1)} \, . \label{eq:alf_exp}
		\end{align}
	\end{subequations}
	are well-defined sections of $\wt{\mc{E}}^{\mbf{A}'}[w]$, $\wt{\mc{E}}^{\mbf{A}}[w]$, $\wt{\mc{E}}_{\mbf{A}'}[w]$ and $\wt{\mc{E}}_{\mbf{A}}[w]$ respectively. Conversely, any spinors can be expressed in terms of such expansions. In particular, any unweighted one-form $\alpha_A$ on $M$ can be lifted to $\wt{M}$ as a spinor field $\alpha_{A} \delta_{\mbf{A}}^{A}$ of conformal weight $-1$. Similarly, any vector field $v^{A} \in \mc{E}^{A}(-1)$ lifts to an unweighted spinor $v^{A} \delta^{\mbf{A}}_{A}$.
	
	While only the spinors $\chi^{\mbf{A}'}$ and $\delta^{\mbf{A}}_{A}$ are invariant, we derive the following transformation rules with reference to \eqref{eq-hor-proj-ch}:
	\begin{subequations}\label{eq:spin_ch}
		\begin{align}
			\wh{\delta}^{\mbf{A}}_{A_1 \ldots A_{2 j- 1}} & = \delta^{\mbf{A}}_{A_1 \ldots A_{2 j- 1}} - 2 (2 j - 1) (2j - 2) p_{[A_1} \Upsilon_{A_2} \delta^{\mbf{A}}_{A_3 \ldots A_{2 j- 1}]} \, ,  & j \geq 1 \, , \\
			\wh{\delta}^{\mbf{A}'}_{A_1 \ldots A_{2 j}} & = \delta^{\mbf{A}'}_{A_1 \ldots A_{2 j}} - 4 j (2j-1) p_{[A_1} \Upsilon_{A_2} \delta^{\mbf{A}'}_{A_3 \ldots A_{2 j}]} \, ,  & j \geq 1 \, ,
		\end{align}
		while for the spinor coframes
		\begin{align}
			\wh{\delta}_{\mbf{A}}^{A_1 \ldots A_{2 j- 1}} & = \delta_{\mbf{A}}^{A_1 \ldots A_{2 j- 1}} - \tfrac{1}{2} p_{B} \Upsilon_{C} \delta_{\mbf{A}}^{B C A_1 \ldots A_{2 j- 1}} \, , & j \geq 1 \, ,\\
			\wh{\delta}_{\mbf{A}'}^{A_1 \ldots A_{2 j}} & = \delta_{\mbf{A}'}^{A_1 \ldots A_{2 j}} - \tfrac{1}{2} p_{B} \Upsilon_{C} \delta_{\mbf{A}'}^{B C A_1 \ldots A_{2 j}} \, , & j \geq 1 \, , \\
			\wh{\check{\eta}}_{\mbf{A}'} & = \check{\eta}_{\mbf{A}'} - \tfrac{1}{2} p_A \Upsilon_B \delta_{\mbf{A}'}^{A B}\, .
		\end{align}
	\end{subequations}
	It then follows that up to canonical isomorphism, the definition of the Chevalley spinor bundle $\wt{S}$ does not depend on the choice of special connections in $\mbf{p}$.
	
	From these transformations, we also immediately obtain:
	\begin{lem}
		Any spinor field with components of the form $\wt{\alpha}_{[A_1 \ldots A_{\ell-1}} p_{A_\ell]}$ or $\wt{\sigma}^{A_1 \ldots A_\ell B} p_{B}$ is projectively invariant.
	\end{lem}
	
	\subsubsection{The conformal spin structure}\label{sec:spin_str}
	To view the spinor bundles defined in the previous section as arising from a genuine prolongation of the frame bundle to a $\Spin(n,n)$-principal bundle, it suffices to note that with a choice of connection in $\mbf{p}$, the splitting $T \wt{M} = H \oplus V$ is equivalent to a reduction of the structure group of $\wt{M}$ to $\GL(n)$, or even to $\SL(n)$, by virtue of the existence of a distinguished nowhere-vanishing section of $\bigwedge^n \Ann(V)$. Since $\SL(n)$ embeds into the connected component of the identity of $\Spin(n,n)$, the lift follows directly.
	
	The above argument follows the lines already given in \cite{Gualtieri2003} in the context of generalised geometry: there is a canonical $\Spin(n,n)$-structure on the \emph{generalised tangent bundle} $\mbf{T} := T M \oplus T^* M$, where $M$ is any smooth manifold. This reduces further to a $\Spin_0(n,n)$-structure when $M$ is orientable. If one now endows $M$ with a projective structure $\mbf{p}$, any choice of special connection $\nabla$ in $\mbf{p}$ allows us to identify $T \wt{M}$, together with its spin structure, with the pullback $\pi^* (T M \oplus T^* M(2))$ along $\wt{M} \stackrel{\pi}{\longrightarrow} M$. Note that the spinor bundles of \cite{Gualtieri2003} correspond to our dual spinor bundles on $(\wt{M},\mbf{c})$.
	
	\begin{rem}\label{rem:Gen_Geom}
		The analogy between Patterson--Walker spaces and generalised geometry was already exploited in \cite{Moucka2026} in the context of Courant algebroids, and can certainly be explored further, notably, regarding the \emph{real index} \cite{Kopczynski1992} and the \emph{type} of pure spinors. Interestingly, a \emph{$B$-transformation} in generalised geometry has an analogue in the conformal Patterson--Walker space, namely the change of horizontal distribution by a two-form $2 \, p_{[A} \Upsilon_{B]}$.
	\end{rem}
	
	\subsubsection{Curvature properties}
	We now give the curvature properties of the conformal Patterson--Walker geometry:
	\begin{subequations}
		\begin{align}
			\wt{\Weyl}_{a b c d} \gamma^{c d \mbf{A}'}{}_{\mbf{B}'} \chi^{\mbf{B}'} & = 0 \, , & \wt{\Weyl}_{a b c d} \delta^{a A} \delta^{c C} & = 0 \, , \label{eq:Weyl_cond}
		\end{align}
		the first of these following from the fact that $\chi^{\mbf{A}'}$ is a twistor spinor. In addition, we have that for any Patterson--Walker metric,
		\begin{align}
			\delta^{a A} \wt{\Rho}_{a b} & = 0 \, , & \wt{\Cot}_{a b c} \delta^{c C} & = 0 \, , & \delta^{a A} \delta^{b B} \wt{\nabla}_{a} \wt{\Weyl}_{b c d e} & = 0 \, . \label{eq:PW_curv_cond}
		\end{align}
	\end{subequations}
		
	\subsubsection{Further spinor fields}
	The space $(\wt{M},\mbf{c})$ is endowed with another canonical pure spinor field, denoted $\eta_{\mbf{A}}$, which annihilates a totally null $n$-plane distribution $U$, which intersects $V$ in the line distribution spanned by the vector field $k^{a}$. The relation between $k^a$, $\chi^{\mbf{A}'}$ and $\eta_{\mbf{A}}$ is given by
\begin{align}\label{eq:k_chi_eta}
	k_a = 2 \sqrt{2} \eta_{\mbf{A}} \gamma_{a}{}^{\mbf{A}}{}_{\mbf{B}'} \chi^{\mbf{B}'} \, .
\end{align}
	With respect to this spinor coframe, the spinor field $\eta_{\mbf{A}}$ annihilating $U$ can be expressed as
		\begin{align}\label{eq:eta_spinor}
			\eta_{\mbf{A}} & := \tfrac{1}{\sqrt{2}} p_{A} \delta^{A}_{\mbf{A}} \in \wt{\mc{E}}_{\mbf{A}}[1]\, ,
		\end{align}
		which is consistent with \eqref{eq:k_chi_eta}. 		
	
	\begin{rem}
		In the framework of the Patterson--Walker construction, the spinor field given by
		\begin{equation*}
			\wt{\sigma}^{\mbf{A}'} = \wt{\sigma}^{0} \chi^{\mbf{A'}} - \tfrac{1}{4} \wt{\sigma}^{A B} \delta_{A B}^{\mbf{A}'} + \ldots \, , 
		\end{equation*} 
		for some $\wt{\sigma}^{A B} \in \wt{\mc{E}}^{[A B]}[-2]$ and nowhere vanishing $\wt{\sigma}^{0}$, is pure --- here, the higher order terms depend only on $\wt{\sigma}^{A B}$ and $\wt{\sigma}^{0}$. This spinor annihilates the totally null $n$-plane distribution
		spanned by the vector fields $\wt{\sigma}^{0} \delta^{a A} - \wt{\sigma}^{A B} \delta^{a}_{B}$ of weight $-2$. In the language of generalised geometry, and with reference to Remark \ref{rem:Gen_Geom}, these spinor fields arise from the exponentiated action of a \emph{$\beta$-transformation}.
		
		Similarly, the spinor field $\wt{\sigma}^{\mbf{A}} = \wt{\sigma}^{A} \delta^{\mbf{A}}_{A}$ is pure for any $\wt{\sigma}^{A}$ and annihilates the distribution generated by $\wt{\sigma}^{A} \delta^{a}_{A}$ and $\wt{\alpha}_{A} \delta^{a A}$ for any $\wt{\alpha}_{A}$ with $\wt{\alpha}_{A} \wt{\sigma}^{A} = 0$.

		Similar remarks apply to pure spinors of the opposite chirality and their duals. For instance, the spinor field of the form $\wt{\alpha}_{\mbf{A}} = \wt{\alpha}_{A} \delta^{A}_{\mbf{A}}$ is pure and annihilates the totally null distribution spanned by vector fields of the form $\wt{\alpha}_{A} \delta^{a A}$ and $\wt{v}^{A B} \wt{\alpha}_{A} \delta^{a}_{B}$, where $\wt{v}^{A B} \in \wt{\mc{E}}^{[A B]}$.
		\end{rem}

	\subsubsection{The spin connection}
	The spin connection is induced from the Levi-Civita connection of a given metric in $\mbf{c}$.  Since $\pi^* \varepsilon$ is preserved by the Levi-Civita connection $\wt{\nabla}$ of $g$, the spinor field $\chi^{\mbf{A}'}$ is also parallel with respect to $\wt{\nabla}$. More generally, with reference to \eqref{eq:spin_components}, we have
\begin{subequations}\label{eq:covDspin}
	\begin{align}
		\delta^{a A} \wt{\nabla}_{a} \wt{\sigma}^{\mbf{B}}_{(k)} & = \left( \parderv{}{p_{A}} \wt{\sigma}^{B_1 \ldots B_k} \right) \delta_{B_1 \ldots B_k}^{\mbf{B}} \, , \label{eq:cov_spinV} \\
		\delta^{a A} \wt{\nabla}_{a} \wt{\alpha}_{\mbf{B}}^{(k)} & = \left( \parderv{}{p_{A}} \wt{\alpha}_{B_1 \ldots B_{k}} \right) \delta^{B_1 \ldots B_{k}}_{\mbf{B}} \, . \label{eq:cov_spinVd}
	\end{align}
	while if the components of $\wt{\sigma}^{\mbf{A}}$ and $\wt{\alpha}_{\mbf{A}}$ do not depend on the fibre coordinates $p_A$, we find, in analogy to \eqref{eq:covD},
		\begin{align}
			\wt{\nabla}_{a} \wt{\sigma}^{\mbf{B}}_{(k)} & = \delta_a^A \left( \nabla_{A} \sigma^{B_1 \ldots B_k} \delta_{B_1 \ldots B_k}^{\mbf{B}} + k (k -1) \sigma^{B_1 B_2 B_3 \ldots B_k} \Riem_{B_1 B_2}{}^{E}{}_{A} p_{E} \delta_{B_3 \ldots B_k}^{\mbf{B}} \right) \, , \label{eq:cov_spinH} \\
			\wt{\nabla}_{a} \wt{\alpha}_{\mbf{B}}^{(k)} & = \delta_a^A \left( \nabla_{A} \alpha_{B_1 \ldots B_{k}} \delta^{B_1 \ldots B_{k}}_{\mbf{B}} + \tfrac{1}{4} \alpha_{D_1 \ldots D_k} \Riem_{B C}{}^{E}{}_{A} p_{E} \delta^{B C D_1 \ldots D_k}_{\mbf{B}} \right) \, . \label{eq:cov_spinHd}
		\end{align}
	\end{subequations}
	Analogous formulae hold for primed spinor fields.
	
	\subsubsection{Lie derivatives of spinor fields}
	From the formula \eqref{eq:Liek} for the Lie derivative of a spinor $\wt{\sigma}^{\mbf{A}}$ of weight $w$ along $k$, working with a Patterson--Walker metric and using \eqref{eq:eigenspinors}, we obtain
	\begin{subequations}\label{eq:Liek_comp}
		\begin{align}
			\mathsterling_{k} \wt{\sigma}^{\mbf{A}'}_{(0)} & = \left( 2 p_{B}\parderv{}{p_{B}} \wt{\sigma}{}{}^{0} - \tfrac{n + 1 + 2w}{2} \wt{\sigma}^{0} \right) \chi^{\mbf{A}'} \, ,  \label{eq:Liek_0} \\
			\mathsterling_{k} \wt{\sigma}^{\mbf{A}'}_{(2j)} 
			& = \left( 2 p_{B}\parderv{}{p_{B}} \wt{\sigma}^{A_1 \ldots A_{2j}} - \tfrac{n-4j + 1 + 2w}{2} \wt{\sigma}^{A_1 \ldots A_{2j}} \right) \delta^{\mbf{A}'}_{A_1 \ldots A_{2j}}  \, , \label{eq:Liek_even} \\
			\mathsterling_{k} \wt{\sigma}^{\mbf{A}}_{(2j-1)}
			& = \left( 2 p_{B}\parderv{}{p_{B}} \wt{\sigma}^{A_1 \ldots A_{2j-1}} - \tfrac{n-4j + 3 + 2w}{2} \wt{\sigma}^{A_1 \ldots A_{2j-1}} \right) \delta^{\mbf{A}}_{A_1 \ldots A_{2j - 1}}  \, . \label{eq:Liek_odd}
		\end{align}	
	\end{subequations}
	Explicit formulae for dual spinors can readily be obtained as a consequence of the Leibniz rule.

	As a direct application of formulae \eqref{eq:Liek_comp}, we find:
	\begin{lem}\label{lem:hom}
		For any integer $\ell$, the spinors $\wt{\sigma}^{\mbf{A}'}$ and $\wt{\sigma}^{\mbf{A}}$ as given by \eqref{eq:v_exp} satisfy
		\begin{align*}
			\mathsterling_{k} \wt{\sigma}^{\mbf{A}'} & = -\tfrac{1}{2}(n+1+4\ell + 2w) \wt{\sigma}^{\mbf{A}'} \, , & 		\mathsterling_{k} \wt{\sigma}^{\mbf{A}} &= -\tfrac{1}{2}(n+3 + 4 \ell + 2w) \wt{\sigma}^{\mbf{A}} \, ,
		\end{align*}
		if and only if, for each $j$, the components $\wt{\sigma}^{A_1 \ldots A_{2j}}$ and $\wt{\sigma}^{A_1 \ldots A_{2j-1}}$ are homogeneous of degree $- j - \ell$ in $p_A$.
		
		Analogous formulae can be obtained for dual spinors.
	\end{lem}

	\subsubsection{Symmetric two-spinors}\label{sec:alg-spinor2}
	The previous section can be generalised to any weighted tensor product of $\wt{\mc{E}}^{\mbf{A}}$, and more particularly, to the irreducible bundles $\wt{\mc{E}}^{(\mbf{A} \mbf{B})}_\circ$ and $\wt{\mc{E}}^{(\mbf{A}' \mbf{B}')}_\circ$.
	
	First, we express two sections $\wt{\sigma}^{\mbf{A}' \mbf{B}'}$ and $\wt{\sigma}^{\mbf{A} \mbf{B}}$ of the symmetric tensor products $\wt{\mc{E}}^{(\mbf{A}' \mbf{B}')}$ and $\wt{\mc{E}}^{(\mbf{A} \mbf{B})}$ respectively in terms of the spinor coframes as
	\begin{subequations}\label{eq:sig_exp}
	\begin{equation}
		\wt{\sigma}^{\mbf{A}'\mbf{B}'} = \wt{\sigma}^{0} \chi^{\mbf{A}'} \chi^{\mbf{B}'} + 2 \sum_{i=1}^{\lfloor \tfrac{n}{2} \rfloor} \wt{\sigma}^{B_1 \ldots B_{2i}} \chi^{(\mbf{A}'} \delta^{\mbf{B}')}_{B_1 \ldots B_{2i}} + \sum_{i , j=1}^{\lfloor \tfrac{n}{2} \rfloor} \wt{\sigma}^{A_1 \ldots A_{2i}:B_1 \ldots B_{2j}} \delta^{(\mbf{A}'}_{A_1 \ldots A_{2i}} \delta^{\mbf{B}')}_{B_1 \ldots B_{2j}} \, ,  \label{eq:sig_exp+}
	\end{equation}
	and
	\begin{align}
		\wt{\sigma}^{\mbf{A}\mbf{B}} & =  \sum_{i, j=1}^{\lceil \tfrac{n}{2} \rceil} \wt{\sigma}^{A_1 \ldots A_{2i-1}:B_1 \ldots B_{2j-1}} \delta^{(\mbf{A}}_{A_1 \ldots A_{2i-1}} \delta^{\mbf{B})}_{B_1 \ldots B_{2j-1}} \, , \label{eq:sig_exp-}
	\end{align}
	where $\wt{\sigma}^0 \in \wt{\mc{E}}$, $\wt{\sigma}^{A_1 \ldots A_{2i}} \in \wt{\mc{E}}^{[A_1 \ldots A_{2i}]}$ and 
	\begin{align*}
		 \wt{\sigma}^{A_1 \ldots A_{2i}:B_1 \ldots B_{2j}} & \in \wt{\mc{E}}^{[A_1 \ldots A_{2i}][B_1 \ldots B_{2j}]} \, , \\
		\wt{\sigma}^{A_1 \ldots A_{2i-1}:B_1 \ldots B_{2j-1}} & \in \wt{\mc{E}}^{[A_1 \ldots A_{2i-1}][B_1 \ldots B_{2j-1}]} \, ,
	\end{align*}
	with
	\begin{align*}
		\wt{\sigma}^{A_1 \ldots A_{2i}:B_1 \ldots B_{2j}} & = \wt{\sigma}^{B_1 \ldots B_{2j}:A_1 \ldots A_{2i}} \, ,  &
		\wt{\sigma}^{A_1 \ldots A_{2i-1}:B_1 \ldots B_{2j-1}} & = \wt{\sigma}^{B_1 \ldots B_{2j-1}:A_1 \ldots A_{2i-1}} \, .
	\end{align*}
	Here, a separator $:$ was added to the set of indices for clarity.
	\end{subequations}
	
	\begin{lem}\label{lem:sym_comp}
		The symmetric spinors $\wt{\sigma}^{\mbf{A}' \mbf{B}'}$ and $\wt{\sigma}^{\mbf{A} \mbf{B}}$ given by \eqref{eq:sig_exp} are sections of the irreducible bundles $\wt{\mc{E}}^{(\mbf{A}' \mbf{B}')}_\circ$ and $\wt{\mc{E}}^{(\mbf{A} \mbf{B})}_\circ$ respectively if and only if their components satisfy
		\begin{align*}
			\wt{\sigma}^{[A_{1}:B_1 \ldots B_{\ell}]} & = 0 \, , & k = 1 , \, \ell \geq 1 \, , \\
			2 \wt{\sigma}^{A_{1} [A_{2}:B_1 \ldots B_{\ell}]} & = (\ell+2) \wt{\sigma}^{A_{1} A_2 B_1 \ldots B_\ell} \, , & k = 2 , \, \ell \geq 1 \, , \\
			k \wt{\sigma}^{A_1 \ldots A_{k-2} A_{k-1} [A_{k}:B_1 \ldots B_{\ell}]} & = (\ell+2) \wt{\sigma}^{[A_1 \ldots A_{k-2}: A_{k-1}] A_k B_1 \ldots B_\ell} \, , & k \geq 3 , \, \ell \geq 1 \, ,
		\end{align*}
		with $k,\ell$ even, respectively, odd.
	\end{lem}
	
	\begin{proof}
		It suffices to check conditions \eqref{eq:pure+} and \eqref{eq:pure-}. For definiteness, we consider the positive chirality case. To this end, we compute, with $k=2i$ and $\ell=2j$,
		\begin{equation*}
			\wt{\sigma}^{B_1 \ldots B_{\ell}} \chi^{\mbf{A}'} \delta^{\mbf{B}'}_{B_1 \ldots B_{\ell}} \gamma^{c (\mbf{C}}{}_{\mbf{A}'} \gamma_{c}{}^{\mbf{D})}{}_{\mbf{B}'} = - 2 \ell \wt{\sigma}^{B_1 B_2 \ldots B_{\ell}} \delta^{(\mbf{C}}_{B_1} \delta^{\mbf{D})}_{B_2 \ldots B_{\ell}} \, ,
		\end{equation*}
		and
		\begin{multline*}
			\wt{\sigma}^{A_1 \ldots A_{k}:B_1 \ldots B_{\ell}} \delta^{\mbf{A}'}_{A_1 \ldots A_{k}} \delta^{\mbf{B}'}_{B_1 \ldots B_{\ell}} \gamma^{c (\mbf{C}}{}_{\mbf{A}'} \gamma_{c}{}^{\mbf{D})}{}_{\mbf{B}'} = - 2 \ell \wt{\sigma}^{A_1 \ldots A_{k}:B_1 B_2 \ldots B_{\ell}} \delta^{(\mbf{C}}_{A_1 \ldots A_{k} B_1} \delta^{\mbf{D})}_{B_2 \ldots B_{\ell}} \\
			+ 2 k \wt{\sigma}^{A_1 \ldots A_{k-1} A_{k}:B_1 \ldots B_{\ell}} \delta^{(\mbf{C}}_{A_1 \ldots A_{k-1}} \delta^{\mbf{D})}_{A_{k} B_1 \ldots B_{\ell}} \, ,
		\end{multline*}
		where we have used the definition of the spinor frame \eqref{eq:spinfr}, commuting the $\gamma$-matrices and the fact that $\delta^{a}_{A} \delta_{a B} = 0$. The result now follows by linearity by considering successive components corresponding to the values $(k,\ell)$ and $(k-2,\ell+2)$.
				
		The negative chirality case is similar.
	\end{proof}
	
	\begin{rem}
	Recall from Lemma \ref{lem:subpure} that the bundle $\bigodot^2 \Ima \chi^{\mbf{A}}_a$ injects into $\wt{\mc{E}}^{(\mbf{A B})}_\circ$. Using our spinor frame, we can express a section of $\bigodot^2 \Ima \chi^{\mbf{A}}_a$ as
	\begin{align}\label{eq:sigAB}
		\wt{\sigma}^{\mbf{A}\mbf{B}} & = \wt{\sigma}^{A B} \delta^{\mbf{A}}_{A} \delta^{\mbf{B}}_{B} \, , & \mbox{for some $\wt{\sigma}^{AB} \in \wt{\mc{E}}^{(A B)}$.} 
	\end{align}
	This can be verified from \eqref{eq:pure} --- see \cite[Corollary 2.10]{Taghavi-Chabert2016}. We also note that this is consistent with Lemma \ref{lem:sym_comp}.
	\end{rem}

	The spinor covariant derivative naturally extends to any tensor product of the spinor bundles via the Leibniz rule, and similar considerations apply to the Lie derivatives. This leads to the following result extending Lemma \ref{lem:hom}:
	\begin{lem}\label{lem:hom2v}
		For any integer $\ell$, the spinor field $\wt{\sigma}^{\mbf{AB}} \in \wt{\mc{E}}^{\mbf{A}\mbf{B}}$ satisfies
		\begin{align*}
			\mathsterling_{k} \wt{\sigma}^{\mbf{AB}} & = - (n+3+2\ell) \wt{\sigma}^{\mbf{AB}} \, ,
		\end{align*}
		if and only if, for $i, j = 1 , \ldots, \lceil{\tfrac{n}{2}} \rceil$, its component $\wt{\sigma}^{A_1 \ldots A_{2i-1}:B_1 \ldots B_{2j-1}}$ with respect to the spinor frame \eqref{eq:spinfr} is homogeneous of degree $- i - j - \ell$ in $p_A$.
	\end{lem}
	
	\section{Projectively invariant differential equations and twistor spinors}\label{sec_Proj_inv_DE}
	In this section, we describe the relation between solutions to projectively invariant differential equations and solutions to the twistor equation on spinors of valence one and two. We start with the Euler equation before proceeding with the metrisability equation.
	
	\subsection{The Euler equation and twistor spinors}\label{sec:Euler}
	We shall first concern ourselves with solutions $\sigma^{A} \in \mc{E}^A (-1)$ to the Euler-type projectively invariant differential equation
\begin{align}\label{eq:Euler}
	\nabla_A\sigma^{B} - \delta^{B}_A\nu =0 \, ,
\end{align}
where $\nu := \tfrac{1}{n}\nabla_{A} \sigma^{A}$. Any solution to this equation is in one-to-one correspondence with solutions to the system of differential equations on $\sigma^{A} \in \mc{E}^A (-1)$ and $\nu \in \mc{E}(-1)$, \cite{Hammerl2019}:
\begin{subequations}
\begin{align}
	\nabla_A\sigma^{B} - \delta^{B}_A \nu & = 0 \, , \\
	\nabla_A \nu + \Rho_{A B} \sigma^{B} & = 0 \, .
\end{align}
\end{subequations}

	As an application of Lemma \ref{lem:hom} with $j=1$ and $\ell=-1$, we obtain:
\begin{lem}
	Any weighted vector field $\sigma^{A} \in \mc{E}^{A}(-1)$ lifts to a well-defined unweighted spinor field $\wt{\sigma}^{\mbf{A}} = \sigma^{A} \delta^{\mbf{A}}_A$ that satisfies
	\begin{align}
		\mathsterling_{k} \wt{\sigma}^{\mbf{A}} & = - \tfrac{n-1}{2} \wt{\sigma}^{\mbf{A}} \, . \label{eq:spin_hom}
	\end{align}
\end{lem}

Next, we show how a solution to \eqref{eq:Euler} lifts to a solution to the twistor equation:
	\begin{prop}\label{prop:up}
		A weighted vector field $\sigma^{A} \in \mc{E}^{A}(-1)$ is a solution to \eqref{eq:Euler} if and only if its lift
		\begin{equation}\label{eq:lift_tw_sp}
			\wt{\sigma}^{\mbf{B}} = \sigma^{B} \delta_{B}^{\mbf{B}} \in \wt{\mc{E}}^{\mbf{B}} \, ,
		\end{equation}
		satisfies the twistor equation \eqref{eq:twistor}.
	\end{prop}
	
	\begin{proof}
		Let $\sigma^{A}\in\mc{E}^{A}(-1)$. Then taking the covariant derivative of its lift \eqref{eq:lift_tw_sp} yields
		\begin{align*}
			\wt{\nabla}_a\wt{\sigma}^{\mbf{B}} & = (\nabla_A \sigma^{B}) \delta_a^{A} \delta_B^{\mbf{B}} & \mbox{by \eqref{eq:cov_spinH},}\\
			&=(\nabla_A \sigma^{B})_\circ \delta_a^{A} \delta_B^{\mbf{B}} + \nu \delta_a^{B} \delta_B^{\mbf{B}} \, ,
		\end{align*}
		where we have separated the trace-free part of $\nabla_{A}\sigma^{B}$ and the trace $\nu = \tfrac{1}{n} \nabla_{A}\sigma^{A}$. The first term can be seen to be trace-free with respect to contraction with $\gamma^{a \mbf{C'}}{}_{\mbf{B}}$ since
		\begin{align*}
			\delta_a^{A} \gamma^{a \mbf{A'}}{}_{\mbf{B}} \delta_B^{\mbf{B}} & = \delta_a^{A} \delta^b_{B}\gamma^{a \mbf{A'}}{}_{\mbf{B}} \gamma_b^{\mbf{B}}{}_{\mbf{C'}} \chi^{\mbf{C}'} = \delta_a^{A} \delta^b_{B}\left( - \gamma_{b}{}^{\mbf{A'}}{}_{\mbf{B}} \gamma^{a \mbf{B}}{}_{\mbf{C'}} - 2 \delta^{a}_{b} \delta_{\mbf{C}'}^{\mbf{A}'} \right) \chi^{\mbf{C}'} = -2 \delta_{A}^{B} \chi^{\mbf{A}'} \, .
		\end{align*}
		For the second term, we have, using \eqref{eq:Dk=g+m},
		\begin{align*}
			\nu \delta_a^{B} \delta_B^{\mbf{B}} = \nu \delta_a^{B} \delta_{b B} \gamma^{b \mbf{B}}{}_{\mbf{A}'} \chi^{\mbf{A}'} = \nu \left( - \delta_{a B} \delta_b^{B}  + g_{a b} \right) \gamma^{b \mbf{B}}{}_{\mbf{A}'} \chi^{\mbf{A}'} = \nu \gamma_{a}{}^{\mbf{B}}{}_{\mbf{A}'}  \chi^{\mbf{A}'} \, .
		\end{align*}
		Hence, $\sigma^{A}$ satisfies \eqref{eq:Euler}, i.e.\ $(\nabla_{A} \sigma^{B})_\circ = 0$, if and only if $\wt{\sigma}^{\mbf{B}}$ satisfies \eqref{eq:twistor} with $\wt{\nu}^{\mbf{A}'}= -\nu \chi^{\mbf{A}'}$.
	\end{proof}
	
	Characterising such lifts, we have:
		\begin{prop}\label{prop:down}
		Suppose that $\wt{\sigma}^{\mbf{A}}$ is a spinor field that satisfies the twistor equation \eqref{eq:twistor} and the eigenvalue equation \eqref{eq:spin_hom}. Then $\wt{\sigma}^{\mbf{A}}$ is the lift of a solution $\sigma^{A}\in\mc{E}^{A}(-1)$ to the Euler-type equation \eqref{eq:Euler}.
	\end{prop}
	
	\begin{proof}
		Let $\wt{\sigma}^{\mbf{A}}$ be a spinor field on $(\wt{M},\mbf{c})$ and assume that $\wt{\sigma}^{\mbf{A}}$ is of the form \eqref{eq:v_exp} with respect to some Patterson--Walker spinor frame. If $\wt{\sigma}^{\mbf{A}}$ satisfies \eqref{eq:spin_hom}, then, by Lemma \ref{lem:hom} with $\ell=-1$, each of the coefficients $\wt{\sigma}^{A_1 \ldots A_{2j-1}}$ is homogeneous of degree $1 - j$.
		
		Next, we derive the consequences of equation \eqref{eq:twistor}. Taking a second covariant derivative of \eqref{eq:twistor} and using the prolongation \eqref{eq:twistor2} leads to:
		\begin{align*}
				\wt{\nabla}_{b} \wt{\nabla}_a \wt{\sigma}^{\mbf{B}} & = \tfrac{1}{2} \wt{\Rho}_{b c} \gamma_a{}^{\mbf{B}}{}_{\mbf{D}'} \gamma^{c \mbf{D}'}{}_{\mbf{C}} \wt{\sigma}^{\mbf{C}} \, .
		\end{align*}
		By the degeneracy of the Schouten tensor \eqref{eq:PW_curv_cond} and taking the spinor components, we find that, for each integer $j \geq 1$, 
		\begin{align*}
		\parderv{{}^2}{p_{A} \partial p_{B}} \wt{\sigma}^{C_1 \ldots C_{2 j-1}}  & = 0 \, ,
		\end{align*}
		which tells us that $\wt{\sigma}^{C_1 \ldots C_{2j-1}}$ is a polynomial of degree at most $1$. Hence, by the homogeneity of the components, we find that $\wt{\sigma}^{C_1 \ldots C_{2j-1}} = 0$, for all $j \geq 2$, and $\wt{\sigma}^{C}=\sigma^{C}(x)$ for some $\sigma^{C} \in \mc{E}^{C}(-1)$.

		Finally, we return to equation \eqref{eq:twistor} to compute:
		\begin{align*}
			\wt{\nu}^{\mbf{B}'} & = \tfrac{1}{2n} \gamma^{a \mbf{B}'}{}_{\mbf{C}} \wt{\nabla}_a \wt{\sigma}^{\mbf{C}} 
			=  \tfrac{1}{2n}  \gamma^{a \mbf{B}'}{}_{\mbf{C}} (\nabla_{A} \sigma^{C}) \delta_a^A \delta_C^{\mbf{C}} 
			=  \tfrac{1}{2n} \gamma^{a \mbf{B}'}{}_{\mbf{C}} (\nabla_{A} \sigma^{C}) \delta_a^A \delta^{b}_{C}  \chi_{b}^{\mbf{C}} 
			=  - \tfrac{1}{n}  \nabla_{C} \sigma^{C} \chi^{\mbf{B}'} \, .
		\end{align*}
		Hence, putting things together, the twistor equation reads as $\delta_a^A \left( \nabla_A \sigma^{B} - \delta_A^{B} \nu \right) = 0$, where $\nu = \tfrac{1}{n} \nabla_A \sigma^A$, i.e.\ $\sigma^{B}$ satisfies \eqref{eq:Euler}, as required.
	\end{proof}

\begin{rem}
			An alternative lift of a solution $\sigma^{A} \in \mc{E}^{A}(-1)$ to \eqref{eq:Euler} was presented in \cite[Propositions 5.3 and 5.5]{Hammerl2019}, namely, as an \emph{almost Einstein scale} $\wt{\sigma} = \sigma^{A} p_{A} \in \wt{\mc{E}}[1]$ on $(\wt{M},\mbf{c})$, i.e.\ $\wt{\sigma}$ satisfies the conformally invariant differential equation
		\begin{align}\label{eq:alEsc}
			\left( \wt{\nabla}_{a} \wt{\nabla}_{b} \wt{\sigma} + \wt{\Rho}_{a b} \wt{\sigma} \right)_\circ & = 0 \, .
		\end{align}
		Off its zero set, the density $\wt{\sigma}$ defines a metric in $\mbf{c}$ that is Einstein, which must in fact be Ricci-flat in the context of the Patterson--Walker geometry.
		
		The correspondence between $\wt{\sigma}$ and $\wt{\sigma}^{\mbf{A}}$ is given by $\wt{\sigma} = \sqrt{2} \wt{\sigma}^{\mbf{A}} \eta_{\mbf{A}}$ where $\eta_{\mbf{A}}$ is the canonical spinor field given by \eqref{eq:eta_spinor}, and conversely, $\wt{\sigma}^{\mbf{A}} = \chi^{a \mbf{A}} \wt{\nabla}_{a} \wt{\sigma} - \wt{\sigma} \check{\chi}^{\mbf{A}}$, where $\check{\chi}^{\mbf{A}} = \tfrac{1}{2n}\wt{\slashed{\nabla}}{}^{\mbf{A}}{}_{\mbf{B}'} \chi^{\mbf{B}'}$ --- note that $\check{\chi}{}^{\mbf{A}}$ is identically zero for any Patterson--Walker metric in $\mbf{c}$.
\end{rem}

	\subsection{Metrisability and twistor two-spinors}\label{sec:met}
	We now turn our attention to solutions to the following projectively invariant BGG equation
	\begin{align}\label{eq:BGGmet}
		\nabla_A\sigma^{B C} - 2 \delta^{(B}_A \nu^{C)}=0 \, ,
	\end{align}
	where $\sigma^{A B} \in \mc{E}^{(A B)}(-2)$ and $\nu^C=\tfrac{1}{n+1} \nabla_B \sigma^{B C} \in \mc{E}^{C}(-2)$. It was shown in \cite{Eastwood2008a} that any solution to \eqref{eq:BGGmet} is equivalent to a solution to the prolonged system of equations on $\sigma^{A B} \in \mc{E}^{(A B)}(-2)$, $\nu^A \in \mc{E}^{A}(-2)$ and $\rho \in \mc{E}(-2)$ given by
	\begin{align*}
		\nabla_A\sigma^{BC} & = 2 \delta^{(B}_A \nu^{C)} \, , \\
		\nabla_{A} \nu^{B} & = \delta_{A}^{B} \rho - \Rho_{AC} \sigma^{B C} + \tfrac{1}{n} \Weyl_{A C}{}^{B}{}_{D} \sigma^{C D} \, , \\
		\nabla_{A} \rho & = - 2 \Rho_{AB} \nu^{B} - \tfrac{2}{n} \Cot_{B C A} \sigma^{B C} \, ,
	\end{align*}
	where $\rho = \tfrac{1}{n} \left( \nabla_{A}\nu^{A} + \Rho_{A B} \sigma^{A B} \right)$.
	
	It is well-known \cite{Liouville1889,Mikes1996} that the existence of a metric connection $\nabla \in \mathbf{p}$ is equivalent to a non-degenerate solution $\sigma^{A B}$ to \eqref{eq:BGGmet}. Here, by non-degenerate, we mean that
	\begin{equation}\label{eq:met_sc}
		\det (\sigma^{A B} ) = \frac{1}{n!} \bm{\varepsilon}_{A_1 \ldots A_{n}} \bm{\varepsilon}_{B_1 \ldots B_{n}} \sigma^{A_1 B_1}\ldots \sigma^{A_n B_n} \in \mc{E}(2)\, ,
	\end{equation}
	is nowhere vanishing. The (inverse) metric $\det(\sigma^{C D}) \sigma^{A B}$ can then be shown to be preserved by some connection $\nabla$ in $\mbf{p}$. For this reason, equation \eqref{eq:BGGmet} is often referred to as the \emph{metrisability equation} with the understanding that its solutions are assumed to be non-degenerate.

	We shall soon relate solutions of equation \eqref{eq:BGGmet} to certain suitable geometric objects on $\widetilde{M}$ following the same strategy as in Section \ref{sec:Euler}. Any symmetric two-tensor $\sigma^{A B} \in \mc{E}^{(A B)}(-2)$ on $M$ can be lifted to a symmetric spinor
	\begin{equation*}
		\wt{\sigma}^{\mbf{A} \mbf{B}} = \delta_A^{\mbf{A}} \delta_{B}^{\mbf{B}} \sigma^{A B} \in \wt{\mc{E}}^{(\mbf{A} \mbf{B})}_\circ \, .
	\end{equation*}
	This lift is well defined since $\delta^{\mbf{A}}_{A}$ is invariant under projective changes, and the fact that it is a section of $\wt{\mc{E}}^{(\mbf{A} \mbf{B})}_\circ$ follows from Lemma \ref{lem:subpure}.
	
	We shall also need a notion of non-degeneracy for such valence-two spinors:
	\begin{defn}\label{def:non_deg}
		We shall say that a spinor $\wt{\sigma}^{\mbf{A} \mbf{B}} = \wt{\sigma}^{A B} \delta^{\mbf{A}}_{A} \delta^{\mbf{B}}_{B}$ is \emph{non-degenerate}, if $\wt{\sigma}^{A B}$ is algebraically non-degenerate at every point.
	\end{defn}

	Applying Lemma \ref{lem:hom2v} with $i=j=1$ and $\ell=-2$ leads to:
	\begin{lem}
		Let $\sigma^{A B} \in \mc{E}^{(A B)}(-2)$. Then its lift $\wt{\sigma}^{\mbf{A} \mbf{B}} = \delta_A^{\mbf{A}} \delta_{B}^{\mbf{B}} \sigma^{A B} \in \wt{\mc{E}}^{(\mbf{A} \mbf{B})}$ satisfies
		\begin{align}\label{eq-Lie_spin}
			\mathsterling_k\wt{\sigma}^{\mbf{B} \mbf{C}}=-(n-1)\wt{\sigma}^{\mbf{B} \mbf{C}} \, .
		\end{align}
	\end{lem}

	Imposing differential conditions, we now have:
	\begin{prop}\label{prop:2twsp}
		A weighted symmetric tensor $\sigma^{A B} \in \mc{E}^{(A B)}(-2)$ is a solution of \eqref{eq:BGGmet} if and only if its lift
		\begin{equation}\label{eq:lift_tw_sp2}
			\wt{\sigma}^{\mbf{A}\mbf{B}} = \sigma^{A B} \delta_{A}^{\mbf{A}} \delta_{B}^{\mbf{B}} \in \wt{\mc{E}}^{(\mbf{A B})}_\circ \, ,
		\end{equation}
		satisfies the twistor equation \eqref{eq:twsp2}.
	\end{prop}
	
	\begin{proof}
		This is entirely analogous to the proof of Proposition \ref{prop:up}. Assuming that $\sigma^{AB}\in\mc{E}^{(AB)}(-2)$ is a solution to \eqref{eq:BGGmet}, we compute the covariant derivative of its lift \eqref{eq:lift_tw_sp2} to find
		\begin{align*}
			\wt{\nabla}_a \wt{\sigma}^{\mbf{B} \mbf{C}} & = (\nabla_A \sigma^{BC}) \delta_a^{A} \delta_{B}^{\mbf{B}} \delta_{C}^{\mbf{C}} & \mbox{by \eqref{eq:cov_spinH},}\\
			&= (\nabla_A \sigma^{BC})_\circ \delta_a^{A} \delta_{B}^{\mbf{B}} \delta_{C}^{\mbf{C}} + 2 \nu^{C} \delta_a^{B} \delta_{B}^{(\mbf{B}} \delta_{C}^{\mbf{C})} \, ,
		\end{align*}
		where we have split $\nabla_A \sigma^{BC}$ into its trace-free part and its trace $\nu^{C}=\tfrac{1}{n+1} \nabla_{D} \sigma^{C D}$. The first term is trace-free with respect to contraction with $\gamma^{a \mbf{C'}}{}_{\mbf{B}}$, while the second term reduces to
		\begin{align*}
			2 \nu^{C} \delta_a^{B} \delta_{B}^{(\mbf{B}} \delta_{C}^{\mbf{C})} & = 2 \delta_a^{B} \delta^{b}_{B} \chi_b^{(\mbf{B}} \delta_{C}^{\mbf{C})} \nu^{C}
			=  2 \left( - \delta_{a B} \delta^{b B} + \delta_a^b \right) \chi_b^{(\mbf{B}} \delta_{C}^{\mbf{C})} \nu^{C} 
			=  2 \chi^{\mbf{A}'} \gamma_{a}{}^{(\mbf{B}}{}_{\mbf{A}'} \delta_{C}^{\mbf{C})} \nu^{C} \, .
		\end{align*}
		Hence, $\sigma^{A B}$ satisfies \eqref{eq:BGGmet} if and only if $\wt{\sigma}^{\mbf{A B}}$ satisfies \eqref{eq:twsp2} with $\wt{\nu}^{\mbf{B}\mbf{A'}} = - 2 \, \nu^{B} \delta_{B}^{\mbf{B}} \chi^{\mbf{A}'}$.		
	\end{proof}
	
A straightforward computation will reveal:
	\begin{lem}
		Let $\wt{\sigma}^{\mbf{A}\mbf{B}}$ be the lift of a solution $\sigma^{A B}$ to the metrisability equation \eqref{eq:BGGmet}. Then the prolongation equations \eqref{eq:TwSp2prol} are satisfied with
	\begin{align*}
		\wt{\sigma}^{\mbf{B}\mbf{C}} & = \sigma^{B C} \delta^{\mbf{B}}_{B} \delta^{\mbf{C}}_{C} \, , &
		\wt{\nu}^{\mbf{B}\mbf{C}'} & = - 2 \nu^{B} \delta^{\mbf{B}}_{B} \chi^{\mbf{C}'} \, , &
		\wt{\rho}^{\mbf{B}'\mbf{C}'} & = 2 \rho \chi^{\mbf{B}'} \chi^{\mbf{C}'} \, .
	\end{align*}
and the curvature conditions
\begin{subequations} 
	\begin{align}
		(\wt{\Weyl} \bullet \wt{\sigma})^{\mbf{B} \mbf{C}} & = 0 \, , \label{eq:sp_curv1} \\
		(\wt{\Weyl} \circ \wt{\nu})_{a}^{(\mbf{B}' \mbf{C}')} & = 0 \, , \label{eq:sp_curv2}
	\end{align}
\end{subequations}
where the latter holds only with respect to a Patterson--Walker conformal scale.
\end{lem}

	We also characterise those solutions to \eqref{eq:twsp2} arising from solutions to \eqref{eq:BGGmet}:	
	\begin{prop}\label{prop:met-tw-sp}
		Let $\wt{\sigma}^{\mbf{A} \mbf{B}}$ be a section of $\wt{\mc{E}}^{(\mbf{A} \mbf{B})}_\circ$ that satisfies the twistor equation \eqref{eq:twsp2}, the eigenvalue equation \eqref{eq-Lie_spin} and the curvature condition \eqref{eq:sp_curv1}. Then $\wt{\sigma}^{\mbf{A} \mbf{B}} = \sigma^{A B} \delta_{A}^{\mbf{A}} \delta_{B}^{\mbf{B}}$ for some solution $\sigma^{AB}\in\mc{E}^{(AB)}(-2)$ to equation \eqref{eq:BGGmet}.
	\end{prop}
	
	\begin{proof}
		We work with respect to the Patterson--Walker spinor frame \eqref{eq:spinfr} and express $\wt{\sigma}^{\mbf{A B}}$ as in \eqref{eq:sig_exp-}. If $\wt{\sigma}^{\mbf{A B}}$ satisfies \eqref{eq-Lie_spin}, then, by Lemma \ref{lem:hom2v} with $\ell=-2$, each of the coefficients $\wt{\sigma}^{A_1 \ldots A_{2i-1}:B_1 \ldots B_{2j-1}}$ must be homogeneous of degree $2 - i - j$. 
		
		Turning now to the consequences of the twistor equation, we take two covariant derivatives of \eqref{eq:twsp2} and substitute the prolongation equations \eqref{eq:TwSp2prol} into the resulting formulae. Then, using our assumption \eqref{eq:sp_curv1} on the curvature together with the curvature properties \eqref{eq:Weyl_cond} and \eqref{eq:PW_curv_cond}, we arrive at the expression:
		\begin{multline}\label{eq:difficult}
			\delta^{a A} \delta^{b B} \delta^{c C} \wt{\nabla}_{a}\wt{\nabla}_{b} \wt{\nabla}_{c} \wt{\sigma}^{\mbf{C} \mbf{D}} = \delta^{a A} \delta^{b B} \delta^{c C} \left( - \tfrac{1}{4n} \gamma_{c}{}^{(\mbf{D}}{}_{\mbf{F}'} \gamma_{b}{}^{\mbf{E})}{}_{\mbf{G}'} (\wt{\Weyl} \circ \wt{\nu})_{a}^{\mbf{F}' \mbf{G}'} \right. \\
			\left. - \tfrac{1}{8n} \gamma_{c}{}^{(\mbf{D}}{}_{\mbf{F}'} \wt{\Weyl}_{b d e f} \gamma^{d \mbf{F}'}{}_{\mbf{G}} \gamma^{e f \mbf{E})}{}_{\mbf{H}} \left( \gamma_{a}{}^{\mbf{G}}{}_{\mbf{A}'} \wt{\nu}^{\mbf{H}\mbf{A}'} + \gamma_{a}{}^{\mbf{H}}{}_{\mbf{A}'} \wt{\nu}^{\mbf{G}\mbf{A}'} \right) \right) \, .
		\end{multline}
		We proceed to show that the right-hand side of the equality is zero. To see this, we contract both sides with $\gamma^{(n)}_{d_1 \ldots d_n \mbf{D} \mbf{E}}$ --- note that this is the only Cartan map which pairs non-trivially with the left-hand side. By symmetry considerations, we also conclude that the right-hand side of \eqref{eq:difficult} will then be a linear combination of terms of the form
		\begin{align*}
			\bm{g}_{a b} \wt{\Weyl}_{d_1 d_2 c}{}^{e} \wt{\nu}_{e d_3 \ldots d_n} \, ,  && \bm{g}_{a d_1} \wt{\Weyl}_{b d_2 c}{}^{e} \wt{\nu}_{e d_3 d_4 \ldots d_n} \, , \\
			\bm{g}_{a b} \wt{\Weyl}_{d_1 d_2}{}^{e f} \wt{\mu}_{e f c d_3 \ldots d_n} \, ,  && \bm{g}_{a b} \wt{\Weyl}_{d_1 c}{}^{e f} \wt{\mu}_{e f d_2 \ldots d_n} \, , && \wt{\Weyl}_{d_1 a b}{}^{e} \wt{\mu}_{e c d_2 \ldots d_n} \, , 
		\end{align*}
		where $a$, $b$ and $c$ are symmetrised and $d_1$, \ldots, $d_n$ are skew-symmetrised, and
		\begin{align*}
			\wt{\nu}_{a_1 \ldots a_{n-1}} & := (-1)^{n-1} \gamma^{(n-1)}_{a_1 \ldots a_{n-1} \mbf{B}\mbf{C}'} \wt{\nu}^{\mbf{B}\mbf{C}'}  \, , &
			\wt{\mu}_{a_1 \ldots a_{n+1}} & := (-1)^{n+1} \gamma^{(n+1)}_{a_1 \ldots a_{n+1} \mbf{B}\mbf{C}'} \wt{\nu}^{\mbf{B}\mbf{C}'} \, .
		\end{align*}
		Terms of the form $\bm{g}_{a d_1} \wt{\Weyl}_{d_2 d_3 b}{}^{e} \wt{\nu}_{e c d_4 \ldots d_n}$ and $\bm{g}_{a d_1} \wt{\Weyl}_{d_2 b}{}^{e f} \wt{\mu}_{e f c d_3 \ldots d_n}$, which one may expect, in fact do not occur. On contraction with $\delta^{a A} \delta^{b B} \delta^{c C}$, all these terms must vanish by virtue of \eqref{eq:Weyl_cond} and the fact that $V$ is totally isotropic. Thus, the right-hand side of \eqref{eq:difficult} is identically zero, and we find that, for each all $i, j \geq 1$, the components of $\wt{\sigma}^{\mbf{A B}}$ satisfy
		\begin{align*}
			\parderv{{}^3}{p_{C} \partial p_{D} \partial p_{E}} \wt{\sigma}^{A_1 \ldots A_{2 i-1}:B_1 \ldots B_{2 j-1}}  & = 0 \, ,
		\end{align*}
		and so each $\wt{\sigma}^{A_1 \ldots A_{2 i-1}:B_1 \ldots B_{2 j-1}}$ is a polynomial of degree at most $2$. But, from our knowledge of the homogeneity of the components as stated at the beginning of the proof, we find $\wt{\sigma}^{A_1 \ldots A_{2 i-1}:B_1 \ldots B_{2j-1}} = 0$, for all $i + j \geq 3$, and $\wt{\sigma}^{A B} = \sigma^{A B}(x)$ for some $\sigma^{A B} \in \mc{E}^{(A B)}(-2)$.
		
		Next, we compute
		\begin{align*}
			(n+1) \wt{\nu}^{\mbf{A} \mbf{B}'} & = \gamma^{a \mbf{B}'}{}_{\mbf{C}} \wt{\nabla}_a \wt{\sigma}^{\mbf{C} \mbf{A}} \\
			& = \gamma^{a \mbf{B}'}{}_{\mbf{C}} (\wt{\nabla}_a \wt{\sigma}^{C A}) \delta_{C}^{\mbf{C}} \delta_{A}^{\mbf{A}} \\
			& = \gamma^{a \mbf{B}'}{}_{\mbf{C}} (\wt{\nabla}_a \wt{\sigma}^{C A}) \delta^c_{C} \chi_c^{\mbf{C}} \delta_{A}^{\mbf{A}} \\
			& = (\wt{\nabla}_a \wt{\sigma}^{C A}) \delta^c_{C} \left( - \gamma_c{}^{\mbf{B}'}{}_{\mbf{C}} \chi^{a \mbf{C}} - 2 \delta_c^a \chi^{\mbf{B}'} \right) \delta_{A}^{\mbf{A}} \\
			& = - 2 (\nabla_C \sigma^{CA}) \delta_{A}^{\mbf{A}} \chi^{\mbf{B}'} \, ,
		\end{align*}
		i.e.\ $\wt{\nu}^{\mbf{C} \mbf{D}'}= - 2 \, \wt{\nu}^{\mbf{C}}\chi^{\mbf{D}'}$ where $\wt{\nu}^{\mbf{C}} = \tfrac{1}{n+1} \nabla_A \sigma^{CA} \delta_{C}^{\mbf{C}}$. Thus, returning to the twistor equation, we find
		\begin{align*}
		\delta_a^A \left( \nabla_A \sigma^{B C} - 2 \delta_A^{(B} \nu^{C)} \right) & = 0 \, ,
		\end{align*}
		i.e.\ $\sigma^{B C}$ satisfies \eqref{eq:BGGmet}, as required.
	\end{proof}
	
	Now, taking into account the non-degeneracy of the solution $\sigma^{A B}$, Proposition \ref{prop:met-tw-sp} immediately leads to Theorem \ref{thm:met}.
	
	\begin{rem}\label{rem:met4}
		The analysis when $n=2$ simplifies by virtue of the fact that $\Ima \chi^{\mbf{A}}_a = \wt{S}_-$, and thus $\bigodot^2 \Ima \chi^{\mbf{A}}_a = \wt{S}_- \odot \wt{S}_-$. Lowering the indices using the weighted volume form $\bm{\varepsilon}_{AB} \in \mc{E}_{[AB]}(3)$ and its inverse $\bm{\varepsilon}^{AB} \in \mc{E}^{[AB]}(-3)$, equation \eqref{eq:BGGmet} reduces to $\nabla_{(A} \sigma_{BC)} = 0$. The spinor lift $\sigma_{\mbf{B} \mbf{C}} := \sigma_{B C} \delta_{\mbf{B}}^{B} \delta_{\mbf{C}}^{C}$ then satisfies $\nabla_{\mbf{A}'(\mbf{A}} \sigma_{\mbf{B} \mbf{C})} = 0$.
	\end{rem}

\subsection{Alternative lifts of weighted symmetric $(2,0)$-tensors}\label{sec:alt_lift}
We briefly comment on other types of lifts that can be constructed from a symmetric tensor $\sigma^{A B}$ of weight $-2$ --- we do not assume that $\sigma^{A B}$ satisfies the metrisability equation \eqref{eq:BGGmet} in general unless indicated. In general, $\sigma^{A B}$ lifts to $(\wt{M},\mbf{c})$ as
		\begin{enumerate}
			\item the density $\wt{\sigma} = \sigma^{A B} p_{A} p_{B} \in \wt{\mc{E}}[2]$. In particular, off its zero set, a positive square-root of $\wt{\sigma}$ singles out a metric in$\mbf{c}$. Being homogeneous of degree two in $p_{A}$, we conjecture that $\sigma^{A B}$ satisfies \eqref{eq:BGGmet} if and only if $\wt{\sigma}$ satisfies the third-order conformally invariant differential equation
			\begin{equation}\label{eq:3o_c}
				\left( \wt{\nabla}_{(a} \wt{\nabla}_{b} \wt{\nabla}_{c)} \wt{\sigma} + 4 \wt{\Rho}_{(a b} \wt{\nabla}_{c)} \wt{\sigma} + 2 \wt{\sigma} \wt{\nabla}_{(a} \wt{\Rho}_{b c)} \right)_\circ = 0 \, ,
			\end{equation}
			and possibly, additional integrability conditions involving the projective Weyl curvature.
			Condition \eqref{eq:3o_c} tells us that the Schouten tensor of the metric determined by $\wt{\sigma}$ satisfies $\left( \wt{\nabla}_{(a} \wt{\Rho}_{b c)} \right)_\circ = 0$ off the zero set of $\wt{\sigma}$.
			\item the spinor field $\wt{\sigma}^{\mbf{A}} = \sigma^{A B} p_{B} \delta^{\mbf{A}}_{A} \in \wt{\mc{E}}^{\mbf{A}}[1]$. Being homogeneous of degree one in $p_{A}$, we conjecture that $\sigma^{A B}$ satisfies \eqref{eq:BGGmet} if and only if off its zero set, $\wt{\sigma}^{\mbf{A}}$ satisfies the second-order conformally invariant differential equation
			\begin{equation*}
				\left(\wt{\nabla}_{(a} \wt{\nabla}_{b)} \wt{\sigma}^{\mbf{C}} + \wt{\Rho}_{a b} \wt{\sigma}^{\mbf{C}} \right)_\circ = 0 \, ,
			\end{equation*}
			where the ring $\circ$ here denotes the part of the tensor that is trace-free with respect to any metric in $\mbf{c}$ and Clifford multiplication --- in other words, the equation is completely irreducible. Conformal invariance can be shown using \cite[equation (C.2)]{Taghavi-Chabert2016}.
		\end{enumerate} 

In the case, where $(M,\mbf{p})$ is metrisable, the determinant of $\sigma^{A B}$ provides a nowhere-vanishing projective scale $\sigma$ of weight two --- see display \eqref{eq:met_sc}. One may then impose additional projective differential conditions on $\sigma$ or its powers:
	\begin{enumerate}
		\item A positive square-root $\tau \in \mc{E}(1)$ of $\sigma$ may satisfy the projectively invariant differential equation
		\begin{align}\label{eq:alRicfl}
			\nabla_{(A} \nabla_{B)} \tau + \Rho_{A B} \tau = 0 \, ,
		\end{align}
		whereby, it defines a Ricci-flat connection off its zero set. As shown in \cite[Proposition 5.3]{Hammerl2019}, a solution to \eqref{eq:alRicfl} lifts to an almost Einstein scale $\wt{\tau}$ on $(\wt{M},\mbf{c})$ with associated Ricci-flat metric off its zero set --- see equation \eqref{eq:alEsc}.
		\item The density $\sigma$ itself could satisfy the projectively invariant differential equation
	\begin{align}\label{eq:dens3od}
	\nabla_{(A} \nabla_{B} \nabla_{C)} \sigma + 4 \Rho_{(A B} \nabla_{C)} \sigma + 2 \sigma \nabla_{(A} \Rho_{B C)} = 0 \, .
	\end{align}
		Clearly, off its zero set, $\sigma$ determines a connection $\nabla$ in $\mbf{p}$ with the property that $\nabla_{(A} \Rho_{B C)} = 0$.
	\end{enumerate}

 In fact, the relation between equations \eqref{eq:dens3od} and \eqref{eq:3o_c} is given as follows:
\begin{prop}
	A density $\sigma \in \mc{E}(2)$ satisfies equation \eqref{eq:dens3od} if and only if its pullback  $\wt{\sigma} \in \wt{\mc{E}}[2]$ satisfies equation \eqref{eq:3o_c}.
\end{prop}

\begin{proof}
	Note that off its zero set any density $\sigma \in \mc{E}(2)$ defines a connection $\nabla$ in $\mbf{p}$ that yields a Patterson--Walker metric $g$ with Levi-Civita connection $\wt{\nabla}$ off the zero set of the lift $\wt{\sigma}$ of $\sigma$. Since the Schouten tensor is given by $\wt{\Rho}_{a b} = \delta_{a}^{A} \delta_{b}^{B} \Rho_{A B}$, we have that $\wt{\nabla}_{a} \wt{\Rho}_{b c} = \delta_{a}^{A} \delta_{b}^{B} \delta_{c}^{C} \nabla_{A} \Rho_{B C}$. Hence $\left(\wt{\nabla}_{(a} \wt{\Rho}_{b c)} \right)_\circ = 0$ if and only if $\nabla_{(A} \Rho_{B C)} = 0$, as required.
\end{proof}

\section{Zero-rest-mass fields from projective data}\label{sec:zrm}
In this section, we shall consider solutions $\wt{\sigma} \in \wt{\mc{E}}[-n+1]$ to the conformally invariant \emph{ultrahyperbolic wave equation}
\begin{subequations}\label{eq:zrm}
\begin{align}\label{eq:hyp_wave}
	\left( \bm{g}^{a b} \wt{\nabla}_{a} \wt{\nabla}_{b} + (1 - n) \wt{\Rho} \right) \wt{\sigma} = 0 \, .
\end{align}
More generally, sections $\wt{\sigma}^{\mbf{A}'_{1} \ldots \mbf{A}'_{j}}$ of $\wt{\mc{E}}_\circ^{(\mbf{A}'_{1} \ldots \mbf{A}'_{j})}[-n-j+1]$ and $\wt{\sigma}^{\mbf{A}_{1} \ldots \mbf{A}_{j}}$ of $\wt{\mc{E}}_\circ^{(\mbf{A}_1 \ldots \mbf{A}_j)}[-n-j+1]$ that satisfy
	\begin{align}
			\wt{\slashed{\nabla}}{}^{\mbf{A}}{}_{\mbf{B}'} \wt{\sigma}^{\mbf{B}' \mbf{A}'_{2} \ldots \mbf{A}'_{j}} & = 0 \, , \label{eq:+zrm} \\
			\wt{\slashed{\nabla}}{}^{\mbf{A}'}{}_{\mbf{B}} \wt{\sigma}^{\mbf{B} \mbf{A}_{2} \ldots \mbf{A}_{j}} & = 0 \, , \label{eq:-zrm}
	\end{align}
	\end{subequations}
respectively, are referred to as \emph{zero-rest-mass (zrm) fields} of helicity $\tfrac{j}{2}$ and $-\tfrac{j}{2}$ respectively. By extension, solutions to the ultrahyperbolic wave equations \eqref{eq:hyp_wave} will be referred to as zrm fields of helicity $0$. When $j=1$, equations \eqref{eq:+zrm} and \eqref{eq:-zrm} are called \emph{Weyl--Dirac equations}.

For $j>2$, generalising the Buchdahl condition from dimension four, the integrability condition for their existence is given by \cite[Lemma 5.16]{Taghavi-Chabert2016} (see also \cite{Hughston1988})
\begin{align}\label{eq:Buchdahl}
	\gamma^{a \mbf{A}'}{}_{\mbf{C}_1} \gamma^{b \mbf{B}'}{}_{\mbf{C}_2} \wt{\Weyl}_{a b c d} \gamma^{c d (\mbf{C}_3}{}_{\mbf{D}} \wt{\sigma}^{\mbf{C}_4 \ldots \mbf{C}_j) \mbf{C}_{1} \mbf{C}_{2} \mbf{D}} = 0 \, ,
\end{align}
and similarly for primed spinor fields.

\subsection{Solutions to the ultrahyperbolic wave equation}
We shall presently relate solutions to these equations to projective data. We start with the case $j=0$.
\begin{prop}\label{prop:ultrahyper_wave}
	Let $\wt{\sigma} \in \wt{\mc{E}}[-n+1]$ be a density on a conformal Patterson--Walker geometry and suppose that $\wt{\sigma}$ is a polynomial in $p_{A}$ of degree $d \geq 0$, i.e.\
	\begin{equation}\label{eq:hyp_wave_sol_l}
		\wt{\sigma} = \sigma^{B_1 \ldots B_d} p_{B_1} \ldots p_{B_d} \, ,
	\end{equation}
	for some $\sigma^{B_1 \ldots B_d} \in \mc{E}^{(B_1 \ldots B_d)}(-n+1-2d)$. Then
	\begin{equation}\label{eq:ev_uhywave}
		\mathsterling_{k} \wt{\sigma} = (n + 2d - 1) \wt{\sigma} \, . 
	\end{equation}
	Further, $\wt{\sigma}$ satisfies the ultrahyperbolic wave equation \eqref{eq:hyp_wave} if and only if $\sigma^{B_1 \ldots B_d}$ is divergence-free, i.e.\ it satisfies the projectively invariant equation
	\begin{equation}\label{eq:divfree}
		\nabla_{B} \sigma^{B C_2 \ldots C_d} = 0 \, .
	\end{equation}
\end{prop}

\begin{proof}
	This is a straightforward computation: with $\wt{\sigma}$ as given, we find
	\begin{multline*}
		\wt{\nabla}_{a} \wt{\nabla}_{b} \wt{\sigma} = \delta_{a}^{A} \delta_{b}^{B} \nabla_{A} \nabla_{B} \sigma^{C_1 \ldots C_d} p_{C_1} \ldots p_{C_d} \\
		+ 2 d \delta_{(a}^{A} \delta_{b) B} \nabla_{A} \sigma^{B C_2 \ldots C_d} p_{C_2} \ldots p_{C_d} + d (d - 1) \delta_{a A} \delta_{b B} \sigma^{A B C_3 \ldots C_d} p_{C_3} \ldots p_{C_d} \, ,
	\end{multline*}
	and the result follows by contracting with $\bm{g}^{a b}$ and the fact that $\wt{\Rho} = 0$ for any Patterson--Walker metric in $\mbf{c}$. The invariance of \eqref{eq:divfree} can readily be checked using the transformation rule \eqref{eq:PrCh} under a projective change of connections in $\mbf{p}$. Computating \eqref{eq:ev_uhywave} is straightforward.
\end{proof}

\begin{rem}
	It is clear that under sufficient regularity conditions, any density $\wt{\sigma}$ of weight $-n+1$ can be expanded as a power series where each term must be of the form \eqref{eq:hyp_wave_sol_l} for some $d$.
\end{rem}

\subsection{Solutions to the Weyl--Dirac equation}
Next, we deal with the case $j=1$. We can play the same game as in the case of the wave equation by considering solutions with polynomial expansions in $p_{A}$, except that we now have to take care of the invariance of the lift of the various projective objects coming into play.

In what follows, a separator $:$ is added to some of the sets of indices for clarity.
\begin{prop}\label{prop:WeylDirac}
	Suppose that $\wt{\sigma}^{\mbf{A}} \in \wt{\mc{E}}^{\mbf{A}}[-n]$ and $\wt{\sigma}^{\mbf{A}'} \in \wt{\mc{E}}^{\mbf{A}'}[-n]$ are of the form
	\begin{subequations}
	\begin{align}\label{eq:zrm-}
		\wt{\sigma}^{\mbf{A}} & = \wt{\sigma}^{A_1 \ldots A_{2j-3}} \delta_{A_1 \ldots A_{2j-3}}^{\mbf{A}} + \wt{\sigma}^{A_1 \ldots A_{2j-1}} \delta_{A_1 \ldots A_{2j-1}}^{\mbf{A}} \, , & j > 1 \, , \\
		\wt{\sigma}^{\mbf{A}'} & = \wt{\sigma}^{A_1 \ldots A_{2j-2}} \delta_{A_1 \ldots A_{2j-2}}^{\mbf{A}'} + \wt{\sigma}^{A_1 \ldots A_{2j}} \delta_{A_1 \ldots A_{2j}}^{\mbf{A}'} \, , & j > 0 \, ,
	\end{align}
	where, for $d \geq 0$,
	\begin{align}
		\wt{\sigma}^{A_1 \ldots A_{k}} & = (d + k-1) \sigma^{A_1 \ldots A_{k}:B_1 \ldots B_d} p_{B_1} \ldots p_{B_d} \, , \label{eq:zrm_comp1} \\
		\wt{\sigma}^{A_1 \ldots A_{k-2}} & = (-1)^k 2 k (k-1) \nabla_{C} \sigma^{C A_1 \ldots A_{k-2} B_0:B_1 \ldots B_d} p_{B_0} p_{B_1} \ldots p_{B_d} \, , \label{eq:zrm_comp2}
	\end{align}
	\end{subequations}
	for some $\sigma^{A_1 \ldots A_{k}:B_1 \ldots B_d} \in \mc{E}^{[A_1 \ldots A_{k}](B_1 \ldots B_d)}(-n-k-2d)$ satisfying the Young tableau symmetry
	\begin{equation}\label{eq:sym_zrm-}
		\sigma^{[A_1 \ldots A_{k} : B_1] B_2 \ldots B_d} = 0 \, .
	\end{equation}
	Here $k=2j-1$ for $\wt{\sigma}^{\mbf{A}}$ and $k=2j$ for $\wt{\sigma}^{\mbf{A}'}$.
	
	Then the definitions of $\wt{\sigma}^{\mbf{A}}$ and $\wt{\sigma}^{\mbf{A}'}$ are independent of the choice of connection $\nabla$ in $\mbf{p}$, and
	\begin{align}\label{eq:ev_WeylDirac}
		& \mathsterling_{k} \wt{\sigma}^{\mbf{A}} = \tfrac{1}{2}(n + 4d + 4j - 3) \wt{\sigma}^{\mbf{A}} \, , & 		& \mathsterling_{k} \wt{\sigma}^{\mbf{A}'} = \tfrac{1}{2}(n + 4d + 4j - 1) \wt{\sigma}^{\mbf{A}'} \, . 
	\end{align}
	Further, they satisfy the Weyl--Dirac equation \eqref{eq:-zrm}, respectively \eqref{eq:+zrm}, if and only if
	either $d=0$, or for $d>0$, the following projectively invariant conditions are satisfied:
	\begin{subequations}\label{eq:cond_zrm-}
	\begin{align}
		\nabla_{A} \sigma^{B_1 B_2 \ldots B_{k}:A C_2 \ldots C_d} & = 0 \, , \\ 
		\Weyl_{C D}{}^{(B_0|}{}_{E} \sigma^{C D A_2 \ldots A_{k-2} |B_1: B_2 \ldots B_d) E} & = 0 \, , & \mbox{for $k>2$ only.} \label{eq:Weyl_cond_WD}
	\end{align}
	\end{subequations}
\end{prop}

\begin{proof}
	For definiteness, we deal with $\wt{\sigma}^{\mbf{A}}$ only. First, the well-definedness of the spinor field \eqref{eq:zrm-} follows from the transformation rule \eqref{eq:spin_ch} under projective changes of connections, which is offset by that of \eqref{eq:zrm_comp2} using \eqref{eq:PrCh}.
	
	Next, let us fix $j>1$ and compute
	\begin{multline*}
		\wt{\slashed{\nabla}}{}^{\mbf{A}'}{}_{\mbf{B}} \left( \wt{\sigma}^{B_1 \ldots B_{2j-1}} \delta_{B_1 \ldots B_{2j-1}}^{\mbf{B}} \right) = d (d + 2j -2) \,  \sigma^{B_1 \ldots B_{2j-1}: B_{2j} C_2 \ldots C_{d}} p_{C_2} \ldots p_{C_d} \delta_{B_1 \ldots B_{2j-1} B_{2j}}^{\mbf{A}'} \\
		- 2 (2j-1) \left(  \nabla_{A} \wt{\sigma}^{A B_2 \ldots B_{2j-1}} \delta_{B_2 \ldots B_{2j-1}}^{\mbf{A}'} \right. \\
		\left.
		+ (2j-1) (2j-2) \wt{\sigma}^{B_1 B_2 B_3 B_4 \ldots B_{2j-1}} \Riem_{B_1 B_2}{}^{E}{}_{B_3} p_{E} \delta_{B_4 \ldots B_{2j-1}}^{\mbf{A}'} \right)
		\, ,
\end{multline*}
where we have used \eqref{eq:cov_spinH}, \eqref{eq:spinfr} and \eqref{eq:spinfr_action}. By the symmetry property \eqref{eq:sym_zrm-} and the Bianchi identity, the first and third terms vanish respectively, and we are left with
\begin{multline}\label{eq:int1}
	\wt{\slashed{\nabla}}{}^{\mbf{A}'}{}_{\mbf{B}} \left( \wt{\sigma}^{B_1 \ldots B_{2j-1}} \delta_{B_1 \ldots B_{2j-1}}^{\mbf{B}} \right) = - 2 (2j-1) (d + 2j -2) \nabla_{A} \sigma^{A B_2 \ldots B_{2j-1}:C_1 \ldots C_d} p_{C_1} \ldots p_{C_d} \delta_{B_2 \ldots B_{2j-1}}^{\mbf{A}'}  \, .
\end{multline}

Similarly, we compute
		\begin{multline}\label{eq:int2}
		\wt{\slashed{\nabla}}{}^{\mbf{A}'}{}_{\mbf{B}} \left( \wt{\sigma}^{B_1 \ldots B_{2j-3}} \delta_{B_1 \ldots B_{2j-3}}^{\mbf{B}} \right) = 
		- 2 (2j-3) \nabla_{A} \wt{\sigma}^{A B_2 \ldots B_{2j-3}} \delta_{B_2 \ldots B_{2j-3}}^{\mbf{A}'}  \\
		-2 (2j-1) (2j-2)  \nabla_{D} \sigma^{D B_1 \ldots B_{2j-3} B_0:C_1 \ldots C_d} p_{C_1} \ldots p_{C_d} \delta_{B_0 B_1 \ldots B_{2j-3}}^{\mbf{A}'} \\ -2 d (2j-1) (2j-2) \nabla_{D} \sigma^{D B_1 \ldots B_{2j-3} C_1:B_0 C_2 \ldots C_d}  p_{C_1} p_{C_2} \ldots p_{C_d} \delta_{B_0 B_1 \ldots B_{2j-3}}^{\mbf{A}'} \, ,
	\end{multline}
	where we have used the Bianchi identity to eliminate the curvature term.
	Using our assumption \eqref{eq:zrm_comp2}, the first term on the right-hand side becomes
	\begin{align}
		\nabla_{D} \wt{\sigma}^{D A_2 \ldots A_{2j-3}} & = -2(2j-1)(2j-2)\nabla_{D} \nabla_{C} \sigma^{C D A_2 \ldots A_{2j-3} B_0:B_1 \ldots B_d} p_{B_0} p_{B_1} \ldots p_{B_d} \nonumber \\
		& = -d(2j-1)(2j-2)\Riem_{D C}{}^{B_1}{}_{E} \sigma^{C D A_2 \ldots A_{2j-3} B_0: E B_2 \ldots B_d} p_{B_0} p_{B_1} \ldots p_{B_d} \nonumber \\
		& = -d(2j-1)(2j-2) \Weyl_{D C}{}^{B_1}{}_{E} \sigma^{C D A_2 \ldots A_{2j-3} B_0: E B_2 \ldots B_d} p_{B_0} p_{B_1} \ldots p_{B_d} \label{eq:int3}
	\end{align}
	where we have made use of the Bianchi identities and the symmetry properties \eqref{eq:sym_zrm-}. On the other hand, using \eqref{eq:sym_zrm-}, the last two terms of \eqref{eq:int2} reduce to
	\begin{multline*}
		2 (2j-1) (d +2j -2) \nabla_{D} \sigma^{D B_0 B_1 \ldots B_{2j-3} :C_1 \ldots C_d}  p_{C_1} \ldots p_{C_d} \delta_{B_0 B_1 \ldots B_{2j-3}}^{\mbf{A}'} \\ 
		-2 d (2j-1) \nabla_{D} \sigma^{B_0 B_1 \ldots B_{2j-3} C_1:D C_2 \ldots C_d}  p_{C_1} \ldots p_{C_d} \delta_{B_0 B_1 \ldots B_{2j-3}}^{\mbf{A}'} \, .
	\end{multline*}

	Thus, putting together \eqref{eq:int1}, \eqref{eq:int2} and \eqref{eq:int3}, and using \eqref{eq:zrm_comp2}, we find
	\begin{multline*}
		\wt{\slashed{\nabla}}{}^{\mbf{A}'}{}_{\mbf{B}} \wt{\sigma}^{\mbf{B}} = -2 d (2j-1) \nabla_{D} \sigma^{B_0 B_1 \ldots B_{2j-3} C_1:D C_2 \ldots C_d}  p_{C_1} \ldots p_{C_d} \delta_{B_0 B_1 \ldots B_{2j-3}}^{\mbf{A}'}  \\
		- 2d (2j-1)(2j-2)(2j-3)  \Weyl_{C D}{}^{B_1}{}_{E} \sigma^{C D A_2 \ldots A_{2j-3} B_0:E B_2 \ldots B_d} p_{B_0} p_{B_1} \ldots p_{B_d} \delta^{\mbf{A}'}_{A_2 \ldots A_{2j-3}} 
		\, .
	\end{multline*}
	We now conclude that $\wt{\sigma}^{\mbf{A}}$ satisfies the Weyl--Dirac equation if and only if either $d=0$ or the conditions \eqref{eq:cond_zrm-} are satisfied, as claimed.
	
	The positive helicity case follows similar lines. The eigenvalue equations \eqref{eq:ev_WeylDirac} can be computed using \eqref{eq:Liek_comp}.
\end{proof}

With a little tweaking of the proof of the previous proposition, we establish:
\begin{prop}\label{prop:WeylDirac_d>0}
	Suppose that $\wt{\sigma}^{\mbf{A}} \in \wt{\mc{E}}^{\mbf{A}}[-n]$ is of the form
	\begin{align*}
		\wt{\sigma}^{\mbf{A}} & = \wt{\sigma}^{A} \delta_{A}^{\mbf{A}} \, , & \mbox{where} &&
		\wt{\sigma}^{A} & = \sigma^{A:B_1 \ldots B_d} p_{B_1} \ldots p_{B_d} \, ,
	\end{align*}
	for some $\sigma^{A:B_1 \ldots B_d} \in \mc{E}^{(A B_1 \ldots B_d)}(-n-1-2d)$, $d\geq0$. Then the definition of $\wt{\sigma}^{\mbf{A}}$ is independent of the choice of connection $\nabla$ in $\mbf{p}$, and
	\begin{equation*}
	\mathsterling_{k} \wt{\sigma}^{\mbf{A}} = \tfrac{1}{2}(n + 4d + 1) \wt{\sigma}^{\mbf{A}} \, . 
	\end{equation*}	
	Further, $\wt{\sigma}^{\mbf{A}}$ satisfies the Weyl--Dirac equation \eqref{eq:-zrm} if and only if
	\begin{align*}
		\nabla_{C} \sigma^{C :B_1 \ldots B_d} & = 0 \, .
	\end{align*}
\end{prop}

Similarly, one can show:
\begin{prop}\label{prop:WeylDirac'_d>0}
	Suppose that $\wt{\sigma}^{\mbf{A}'} \in \wt{\mc{E}}^{\mbf{A}'}[-n]$ is of the form
	\begin{align*}
		\wt{\sigma}^{\mbf{A}'} & = \wt{\sigma} \chi^{\mbf{A}'} \, , & \mbox{where} &&
		\wt{\sigma} = \sigma^{B_1 \ldots B_d} p_{B_1} \ldots p_{B_d} \, ,
	\end{align*}
	for some $\sigma^{B_1 \ldots B_d} \in \mc{E}^{(B_1 \ldots B_d)}(-n-2d)$, $d \geq 0$. Then
	\begin{equation*}
		\mathsterling_{k} \wt{\sigma}^{\mbf{A}'} = \tfrac{1}{2}(n + 4d - 1) \wt{\sigma}^{\mbf{A}'} \, . 
	\end{equation*}	
	Further, $\wt{\sigma}^{\mbf{A}'}$ satisfies the Weyl--Dirac equation \eqref{eq:+zrm} if and only if $d=0$, i.e.\ $\wt{\sigma}$ is the pullback of a density of weight $-n$ on $(M,\mbf{p})$.
\end{prop}

For clarity, we give zrm fields for the values $k\leq3$ and $d=0$:
\begin{align*}
	\wt{\sigma}^{\mbf{A}} & = \sigma^{A} \delta^{\mbf{A}}_{A} \, , & \wt{\sigma}^{\mbf{A}'} & = \sigma \chi^{\mbf{A}'} \, , \\
	\wt{\sigma}^{\mbf{A}} & = -6 \nabla_{C} \sigma^{C A B} p_{B} \delta^{\mbf{A}}_{A} + \sigma^{A B C} \delta^{\mbf{A}}_{A B C} \, , & \wt{\sigma}^{\mbf{A}'} & = 4 \nabla_{B} \sigma^{B A} p_{A} \chi^{\mbf{A}'} + \sigma^{A B} \delta^{\mbf{A}'}_{A B} \, ,
\end{align*}
where $\nabla_{A} \sigma^{A} = 0$ by Proposition \ref{prop:WeylDirac_d>0}.

\subsection{Solutions to the zero-rest-mass equation of higher valence}
For zero-rest-mass fields of higher valence, i.e.\ $j>1$, obtaining polynomial solutions follows the same line of reasoning as for the previous cases. However, their formulations are rather involved, and for this reason, we will focus only on specific ans\"{a}tze in the following discussion.

\begin{prop}\label{prop:-zrm_j}
	Suppose that $\wt{\sigma}^{\mbf{A}_{1} \ldots \mbf{A}_{j}} \in \wt{\mc{E}}_\circ^{(\mbf{A}_1 \ldots \mbf{A}_j)}[-n-j+1]$ is of the form
	\begin{align}\label{eq:-zrm_j}
		\wt{\sigma}^{\mbf{A}_{1} \ldots \mbf{A}_{j}} = \sigma^{A_{1} \ldots A_{j}} \delta^{\mbf{A}_1}_{A_1} \ldots \delta^{\mbf{A}_j}_{A_j} \, ,
	\end{align}
	where $\sigma^{A_{1} \ldots A_{j}} \in \mc{E}^{(A_{1} \ldots A_{j})}(-n-2j+1)$. Then
	\begin{equation*}
		\mathsterling_{k} \wt{\sigma}^{\mbf{A}_{1} \ldots \mbf{A}_{j}} = \left( (n-1)(1-\tfrac{j}{2}) + j \right) \wt{\sigma}^{\mbf{A}_{1} \ldots \mbf{A}_{j}} \, . 
	\end{equation*}	
	Further, $\wt{\sigma}^{\mbf{A}_1 \ldots \mbf{A}_j}$ satisfies the zrm field equation \eqref{eq:-zrm} if and only if $\sigma^{A_{1} \ldots A_{j}} $ is divergence-free, i.e.\
	\begin{align}\label{eq:divfreeG}
		\nabla_{B} \sigma^{B A_2 \ldots A_{j}} = 0 \, .
	\end{align}
\end{prop}

\begin{proof}[Sketch proof]
	First, that the spinor field defined by \eqref{eq:-zrm_j} is a section of $\wt{\mc{E}}_\circ^{(\mbf{A}_1 \ldots \mbf{A}_j)}[-n-j+1]$ follows from a straightforward extension of Lemma \ref{lem:subpure}. Adapting the proof of Proposition \ref{prop:WeylDirac}, by notably applying the Leibniz rule, establishes the claim.
\end{proof}

\begin{rem}
	Using the properties of the conformal curvature \eqref{eq:Weyl_cond}, one can check that for $j>2$, condition \eqref{eq:Buchdahl} is automatically satisfied by spinor fields of the form \eqref{eq:-zrm_j}.
\end{rem}

	Recall that a $j$-spinor field $\wt{\sigma}^{\mbf{A}_{1} \ldots \mbf{A}_{j}} \in \wt{\mc{E}}_\circ^{(\mbf{A}_1 \ldots \mbf{A}_j)}[-n-j+1]$ is said to be \emph{null} if it is of the form
	\begin{equation*}
		\wt{\sigma}^{\mbf{A}_1 \ldots \mbf{A}_{j}} = \wt{\psi} \, \wt{\sigma}^{\mbf{A}_1} \ldots \wt{\sigma}^{\mbf{A}_j} \, ,
	\end{equation*}
	for some pure spinor field $\wt{\sigma}^{\mbf{A}}$ and density $\wt{\psi} \in \wt{\mc{E}}[-n-j+1]$.
	
	The Robinson theorem \cite{Robinson1961,Hughston1988} tells us that locally, the totally null $n$-plane distribution annihilated by $\wt{\sigma}^{\mbf{A}}$ is integrable if and only if there exists a rescaling of $\wt{\sigma}^{\mbf{A}_1 \ldots \mbf{A}_{j}}$ that satisfies the zrm field equations. This fact can be highlighted as a corollary of Proposition \ref{prop:-zrm_j}.
	
\begin{cor}\label{cor:-zrm_j}
	Assume that $\wt{\sigma}^{\mbf{A}_{1} \ldots \mbf{A}_{j}} \in \wt{\mc{E}}_\circ^{(\mbf{A}_1 \ldots \mbf{A}_j)}[-n-j+1]$, $j \geq 2$, is of the form \eqref{eq:-zrm_j} where
	\begin{align}\label{eq:null}
		\sigma^{A_1 \ldots A_j}  = \psi \, \sigma^{A_1} \ldots \sigma^{A_j} \, ,
	\end{align}
	for some nowhere-vanishing density $\psi$ of weight $-n-(w+2)j+1$ on $(M,\mbf{p})$ and $\sigma^{A} \in \mc{E}^{A}(w)$. In particular, $\sigma^{\mbf{A}} = \sigma^{A} \delta^{\mbf{A}}_{A}$ is a pure spinor field. Suppose that $\wt{\sigma}^{\mbf{A}_1 \ldots \mbf{A}_j}$ satisfies the zrm field equation \eqref{eq:-zrm}. Then $\sigma^{A}$ generates a congruence of geodesics on $(M,\mbf{p})$, i.e.\
	\begin{align}\label{eq:geod}
		(\sigma^{C} \nabla_{C} \sigma^{[A}) \sigma^{B]} = 0 \, . 
	\end{align} 
	
	Conversely, any congruence of geodesics generated by some $\sigma^{A} \in \mc{E}^{A}(w)$ gives rise to a zrm field of the form \eqref{eq:-zrm_j} with \eqref{eq:null}.
\end{cor}

\begin{proof}
	The proof follows the same lines as \cite{Hughston1988} --- it is easier. From \eqref{eq:divfreeG} and \eqref{eq:null}, we have that $\wt{\sigma}^{\mbf{A}_{1} \ldots \mbf{A}_{j}}$ satisfies the zrm field equations \eqref{eq:-zrm} if and only if
	\begin{align*}
		0 & = (\sigma^{B} \nabla_{B} \psi ) \sigma^{A_2} \ldots \sigma^{A_j} + \psi \, (\nabla_{B} \sigma^{B} )\sigma^{A_2}  \ldots \sigma^{A_j} + (j-1) \psi \, (\sigma^{B} \nabla_{B} \sigma^{(A_2}) \sigma^{A_3} \ldots \sigma^{A_j)} \, .
	\end{align*}
	We immediately see that tensoring with $\sigma^{C}$ and skewing over $A_2 C$ then implies \eqref{eq:geod}, i.e.\ $\sigma^{A}$ is geodesic.
	
	Conversely, if $\sigma^{A}$ is geodesic, i.e.\ satisfies \eqref{eq:geod}, then $\sigma^{B} \nabla_{B} \sigma^{A} = f \sigma^{A}$ for some density $f$ of weight $w$, and it suffices to find a nowhere vanishing density $\psi$ that satisfies
	\begin{equation*}
		\sigma^{B} \nabla_{B} \ln \psi =  - \nabla_{B} \sigma^{B} - (j-1) f \, .
	\end{equation*}
	Integrating along the geodesics then determines $\psi$ up to a multiplicative density constant along them. It then follows that the spinor field defined by \eqref{eq:-zrm_j} with \eqref{eq:null} satisfies the zrm field equations \eqref{eq:-zrm}.
\end{proof}

\begin{rem}
	Geometrically, the corollary can be understood as follows: the pure spinor field $\sigma^{\mbf{A}} = \sigma^{A} \delta^{\mbf{A}}_{A}$ determines a totally null $n$-plane distribution $N$ that intersects $V$ in a rank-$(n-1)$ distribution. By the Robinson theorem, locally, $N$ is involutive if and only if the associated $j$-spinor field satisfies the zrm equations. Considering that $V$ is already involutive, this is equivalent to the quotient $(N + V)/V \cong N/(N \cap V)$ descending to a line distribution on $(M,\mbf{p})$. This distribution is then tangent to geodesics by virtue of the fact that the leaves of the foliation tangent to $N$ are totally geodesic. 
\end{rem}

For zrm fields of positive helicity, the construction is somewhat more delicate, and we must deal with the cases $j=2$ and $j>2$ separately.
\begin{prop}\label{prop:+zrm2}
	Suppose that $\wt{\sigma}^{\mbf{A}'_{1} \mbf{A}'_{2}} \in \wt{\mc{E}}_\circ^{(\mbf{A}'_1 \mbf{A}'_2)}[-n-1]$ is of the form
	\begin{align}\label{eq:+zrm_2}
		\wt{\sigma}^{\mbf{A}'_{1} \mbf{A}'_{2}} = \sigma^{B_{1} B_{2}} p_{B_{1}} p_{B_{2}} \chi^{\mbf{A}'_1} \chi^{\mbf{A}'_2} + 2 \sigma^{B_{1}:A_{2} B_{2}} p_{B_{1}} \chi^{(\mbf{A}'_1}  \delta^{\mbf{A}'_{2})}_{A_{2} B_{2}}  + \sigma^{A_{1} B_{1}:A_{2} B_{2}} \delta^{\mbf{A}'_{1}}_{A_{1} B_{1}} \delta^{\mbf{A}'_{2}}_{A_2 B_2} \, ,
	\end{align}
	where $\sigma^{A_{1} B_{1}:A_{2} B_{2}} \in \mc{E}^{[A_{1} B_{1}][A_{2} B_{2}]}(-n-5)$, with Riemann symmetries, is arbitrary, and we define
	\begin{align*}
		\sigma^{B_{1}:A_{2} B_{2}} & := 4 \nabla_{A_1} \sigma^{A_1 B_1:A_2 B_2} \, , \\
		\sigma^{B_{1} B_{2}} & := 2 \nabla_{A_2} \sigma^{B_1:A_2 B_2}
		+ 4 \sigma^{C D:A_2 B_2} \Riem_{C D}{}^{B_1}{}_{A_2} \\
		& = 8 \nabla_{A_2} \nabla_{A_1} \sigma^{A_1 B_1:A_2 B_2}
		+ 4 \sigma^{C D:A_2 B_2} \Riem_{C D}{}^{B_1}{}_{A_2}\, .
	\end{align*}
	Then $\sigma^{B_{1}:A_{2} B_{2}} \in \mc{E}^{B_1 [A_2 B_2]}(-n-5)$, with $\sigma^{[B_{1}:A_{2} B_{2}]} = 0$ and $\sigma^{B_{1} B_{2}} \in \mc{E}^{(B_1 B_2)}(-n-5)$. The definition of $\wt{\sigma}^{\mbf{A}'_{1} \mbf{A}'_{2}}$ does not depend on the choice of connection in $\mbf{p}$, and
	\begin{equation}\label{eq:ev_+zrm_2}
		\mathsterling_{k} \wt{\sigma}^{\mbf{A}'_{1} \mbf{A}'_{2}} = 4 \, \wt{\sigma}^{\mbf{A}'_{1} \mbf{A}'_{2}} \, . 
	\end{equation}
	Further, $\wt{\sigma}^{\mbf{A}'_{1} \mbf{A}'_{2}}$ satisfies the zrm field equation \eqref{eq:+zrm}.
\end{prop}
\begin{proof}
	That the spinor field defined by \eqref{eq:+zrm_2} is a section of  $\wt{\mc{E}}_\circ^{(\mbf{A}'_1 \mbf{A}'_2)}[-n-1]$ follows from Lemma \ref{lem:sym_comp}, while the claim on the symmetries of $\sigma^{B_{1}:A_{2} B_{2}}$ and $\sigma^{B_{1} B_{2}}$ follow from their definitions. For the latter, this can be checked by commuting the covariant derivatives. That this expression is well defined under a projective change of connections follows from the usual transformation rules.
	
	We now compute the Dirac operator on each of the terms of \eqref{eq:+zrm_2}:
	\begin{align*}
		\wt{\slashed{\nabla}}{}^{\mbf{B}}{}_{\mbf{A}_1'} \left(\sigma^{A_{1} B_{1}:A_{2} B_{2}} \delta^{\mbf{A}'_{1}}_{A_{1} B_{1}} \delta^{\mbf{A}'_{2}}_{A_2 B_2} \right) & = - 4 \nabla_{A_1} \sigma^{A_1 B_1:A_2 B_2} \delta_{B_1}^{\mbf{B}} \delta^{\mbf{A}_2'}_{A_2 B_2} - 8 \sigma^{C D:A_2 B_2} \Riem_{C D}{}^{E}{}_{A_2} p_{E} \delta^{\mbf{B}}_{B_2} \chi^{\mbf{A}_2'} \, , \\
		\wt{\slashed{\nabla}}{}^{\mbf{B}}{}_{\mbf{A}_1'} \left(2 \, \sigma^{B_{1}:A_{2} B_{2}} p_{B_1} \chi^{(\mbf{A}'_{1}} \delta^{\mbf{A}'_{2})}_{A_2 B_2} \right) & = \sigma^{B_{1}:A_{2} B_{2}} \delta^{\mbf{B}}_{B_1} \delta^{\mbf{A}'_2}_{A_{2} B_{2}} - 4 \nabla_{A_2} \sigma^{B_1:A_2 B_2} p_{B_1} \delta_{B_2}^{\mbf{B}} \chi^{\mbf{A}'_2} \, , \\
		\wt{\slashed{\nabla}}{}^{\mbf{B}}{}_{\mbf{A}_1'} \left(\sigma^{B_{1}B_{2}} p_{B_1} p_{B_2} \chi^{\mbf{A}'_{1}} \chi^{\mbf{A}'_{2}} \right) & = 2 \sigma^{B_{1} B_{2}} p_{B_1} \delta^{\mbf{B}}_{B_2} \chi^{\mbf{A}'_2} \, . 
	\end{align*}
	The result follows by comparing the terms in the given expansion \eqref{eq:+zrm_2}.
	
	Finally, the eigenvalue equations \eqref{eq:ev_+zrm_2} can be computed using \eqref{eq:Liek_comp}.
\end{proof}

Unlike the case $j=2$, the case $j>2$ involves the Buchdahl integrability condition \eqref{eq:Buchdahl} and this is expected to be reflected by algebraic relations between the projective Weyl tensor and the polynomial coefficients. We therefore focus on the projectively flat case, or equivalently, conformally flat case.
\begin{prop}\label{prop:+zrm_j}
	Suppose that $(M,\mbf{p})$ is projectively flat and $\wt{\sigma}^{\mbf{A}'_{1} \ldots \mbf{A}'_{j}} \in \wt{\mc{E}}_\circ^{(\mbf{A}'_1 \ldots \mbf{A}'_j)}[-n-j+1]$ is of the form
	\begin{align}\label{eq:+zrm_j}
		\wt{\sigma}^{\mbf{A}'_{1} \ldots \mbf{A}'_{j}} = \sum_{d=0}^{j} {j \choose d} \sigma^{B_{1} \ldots B_{d}:A_{d+1} B_{d+1}:\ldots:A_{j} B_{j}} p_{B_{1}} \ldots p_{B_{d}} \chi^{(\mbf{A}'_1} \ldots \chi^{\mbf{A}'_d} \delta^{\mbf{A}'_{d+1}}_{A_{d+1} B_{d+1}} \ldots \delta^{\mbf{A}'_{j})}_{A_j B_j} \, ,
	\end{align}
	where $\sigma^{A_{1} B_{1}:\ldots:A_{j} B_{j}} \in \mc{E}^{[A_{1} B_{1}]\ldots[A_{j} B_{j}]}(-n-3j+1)$, with Young tableau symmetries of two rows and $j$ columns, is arbitrary, and we define recursively, for $d \geq 1$,
	\begin{multline*}
		d \sigma^{B_{1} B_{2} \ldots B_{d}:A_{d+1} B_{d+1}:\ldots:A_{j} B_{j}} := 4 \nabla_{A_d} \sigma^{B_{1} B_{2} \ldots B_{d-1}:A_{d} B_{d}:A_{d+1} B_{d+1}:\ldots:A_{j} B_{j}} \\
		- 16 (d-1) \sigma^{B_{1} \ldots B_{d-2}:C B_{d-1}:A_{d}B_{d}:\ldots:A_{j} B_{j}} \Rho_{A_{d} C} \, .
	\end{multline*}
	 Then the definition of $\wt{\sigma}^{\mbf{A}'_{1} \ldots \mbf{A}'_{j}}$ does not depend on the choice of connection in $\mbf{p}$,  and
	 \begin{equation}\label{eq:ev_+zrm_j}
	 	\mathsterling_{k} \wt{\sigma}^{\mbf{A}'_{1} \ldots \mbf{A}'_{j}} = \left( (n-1)(1-\tfrac{j}{2}) + 2j \right) \wt{\sigma}^{\mbf{A}'_{1} \ldots \mbf{A}'_{j}} \, . 
	 \end{equation}
	 Further, $\wt{\sigma}^{\mbf{A}'_{1} \ldots \mbf{A}'_{j}}$ satisfies the zrm field equation \eqref{eq:+zrm}.
\end{prop}

\begin{proof}[Sketch proof]
	That the spinor field defined by \eqref{eq:+zrm_j} is a section of  $\wt{\mc{E}}_\circ^{(\mbf{A}'_1 \ldots \mbf{A}'_j)}[-n-j+1]$ follows from Lemma \ref{lem:sym_comp} applied to each pair of skewed indices and using linearity and symmetry.
	That this expression is well defined under a projective change of connections follows from the usual transformation rules.
	
	For fixed $d$ and $j$, we compute the Dirac operator on a given term:
	\begin{multline*}
		\wt{\slashed{\nabla}}{}^{\mbf{B}}{}_{\mbf{A}_1'} \left( {j \choose d} \sigma^{B_{1} \ldots B_{d}:A_{d+1} B_{d+1}:\ldots:A_{j} B_{j}} p_{B_{1}} \ldots p_{B_{d}} \chi^{(\mbf{A}'_1} \ldots \chi^{\mbf{A}'_d} \delta^{\mbf{A}'_{d+1}}_{A_{d+1} B_{d+1}} \ldots \delta^{\mbf{A}'_{j})}_{A_j B_j} \right) = \\
		d {j-1 \choose d-1} \sigma^{B_{1} B_{2} \ldots B_{d}:A_{d+1} B_{d+1}:\ldots:A_{j} B_{j}} p_{B_{2}} \ldots p_{B_{d}}  \delta^{\mbf{B}}_{B_{1}} \chi^{(\mbf{A}'_2} \ldots \chi^{\mbf{A}'_{d}} \delta^{\mbf{A}'_{d+1}}_{A_{d+1} B_{d+1}} \ldots \delta^{\mbf{A}'_{j})}_{A_j B_j} \\ 
		- 4 {j-1 \choose d} \nabla_{A_{d+1}}\sigma^{B_{1} \ldots B_{d}:A_{d+1} B_{d+1}:A_{d+2} B_{d+2}:\ldots:A_{j} B_{j}} p_{B_{1}} \ldots p_{B_{d}} \\
		\cdot \delta^{\mbf{B}}_{B_{d+1}} \chi^{(\mbf{A}'_2} \ldots \chi^{\mbf{A}'_{d+1}} \delta^{\mbf{A}'_{d+2}}_{A_{d+2} B_{d+2}} \ldots \delta^{\mbf{A}'_{j})}_{A_j B_j}  \\
		+ 16 {j-1 \choose d}(j-d-1) \sigma^{B_{1} \ldots B_{d}:A_{d+1} B_{d+1}:A_{d+2} B_{d+2}:\ldots:A_{j} B_{j}} p_{B_{1}} \ldots p_{B_{d}} p_{B_{d+1}} \Rho_{A_{d+1} A_{d+2}}  \\
		\cdot \delta^{\mbf{B}}_{B_{d+2}} \chi^{(\mbf{A}'_2} \ldots \chi^{\mbf{A}'_{d+2}} \delta^{\mbf{A}'_{d+3}}_{A_{d+3} B_{d+3}} \ldots \delta^{\mbf{A}'_{j})}_{A_j B_j}  \, .
	\end{multline*}
	In the course of the computation, we used the Young tableau symmetries of the tensor fields under consideration.
	The result now follows by comparing the terms in the given expansion \eqref{eq:+zrm_j}.
	
	Finally, formulae \eqref{eq:Liek_comp} lead to the eigenvalue equations \eqref{eq:ev_+zrm_j}.
\end{proof}

\begin{rem}
	In the conformally flat holomorphic setting, zero-rest-mass fields can also be produced by means of the Penrose transform using cohomology classes of holomorphic line bundles in \emph{twistor space}, defined to be the space of all totally null self-dual $n$-planes \cite{Eastwood1981,Baston1989}. Incidentally, this is also the projectivisation of the pure tractor spinor bundle. In the real smooth category, smooth transforms are also available at least in low dimensions, see e.g.\ \cite{Bailey1999,Sparling2007,Mason2012,Mason2023}. On the other hand, after complexification, since the projective manifold $(M,\mbf{p})$ arises as the leaf space of the twistor spinor $\chi^{\mbf{A}'}$, it can be realised as a complex variety in twistor space \cite{Hughston1988,TaghaviChabert2017}. It would be interesting to investigate the relation between the Penrose transform approach and the present constructions.
\end{rem}

\appendix

\section{Anti-self-dual conformal Killing--Yano forms}\label{sec:ASD_CKY}
Let $(M,\mbf{c})$ be a conformal manifold of dimension $2n$. For the time being, we assume that $\mbf{c}$ has signature $(p,q)$, i.e.\ $p$ plus eigenvalues and $q$ minus eigenvalues, for any non-negative integers $p$ and $q$ with $p+q=2n$. Recall \cite{Yano1952a,Yano1952,Semmelmann2001,Gover2008} that a \emph{conformal Killing--Yano $n$-form} is a weighted $n$-form $\sigma_{a_1 \ldots a_n} \in \mc{E}_{[a_1 \ldots a_n]}[n+1]$ that satisfies the conformally invariant equation
\begin{align}\label{eq:CKY_n-form}
	\nabla_{c} \sigma_{a_1 \ldots a_n} & = \mu_{c a_1 \ldots a_n} + n \bm{g}_{c [a_1} \nu_{a_2 \ldots a_n]} \, ,
\end{align}
where
\begin{subequations}
	\begin{align}
		\mu_{a_1 \ldots a_{n+1}} & = \nabla_{[a_1} \sigma_{a_2 \ldots a_{n+1}]} \in \mc{E}_{[a_1 \ldots a_{n+1}]}[n+1] \, , \label{eq:dsigma} \\
		\nu_{a_1 \ldots a_{n-1}} & = \tfrac{1}{n+1} \nabla^{b} \sigma_{b a_1 \ldots a_{n-1}} \in \mc{E}_{[a_1 \ldots a_{n-1}]}[n-1] \, . \label{eq:delsigma}
	\end{align}
\end{subequations}
Equation \eqref{eq:CKY_n-form} is overdetermined, and it is shown in \cite[Theorem 3.9]{Gover2008} that, with some notational differences, the prolongation is given by
\begin{subequations}
	\begin{align}
		\nabla_{c} \sigma_{a_1 \ldots a_n} & = \mu_{c a_1 \ldots a_n} + n \bm{g}_{c [a_1} \nu_{a_2 \ldots a_n]} \, , \label{eq:prl1} \\
		\nabla_{c} \mu_{a_1 \ldots a_{n+1}} & = (n+1) \left( \bm{g}_{c [a_1} \rho_{a_2 \ldots a_{n+1}]} - \Rho_{c [a_1} \sigma_{a_2 \ldots a_{n+1}]} - \tfrac{1}{2} \Weyl_{[a_1 a_2 |c}{}^{b} \sigma_{b|a_3 \ldots a_{n+1}]} \right) \, , \label{eq:prl2} \\
		\nabla_{c} \nu_{a_1 \ldots a_{n-1}} & = - \rho_{c a_1 \ldots a_{n-1}} - \Rho_{c}{}^{d} \sigma_{d a_1 \ldots a_{n-1}} \nonumber \\
		& \qquad \qquad \qquad + \tfrac{(n-1)(n-2)}{2n^2}\left( \Weyl_{c [a_1}{}^{d e} \sigma_{|d e| a_2 \ldots a_{n-1}]} - \Weyl_{[a_1 a_2 |}{}^{d e} \sigma_{d e c| a_3 \ldots a_{n-1}]} \right) \, , \label{eq:prl3} \\
		\nabla_{c} \rho_{a_1 \ldots a_n} & = n \Rho_{c [a_1} \nu_{a_2 \ldots a_n]} - \Rho_{c}{}^{d} \mu_{d a_1 a_2 \ldots a_n} - \Cot_{[a_1|c}{}^{d} \sigma_{d|a_2 \ldots a_n]} - \Cot^{d}{}_{c [a_1} \sigma_{|d|a_2 \ldots a_n]} \nonumber \\
		& \quad + \tfrac{1}{2n} \left( 2 \Cot^{d}{}_{c [a_1} \sigma_{|d|a_2 \ldots a_n]} + (n-1) \left( \Cot^{d}{}_{[a_1 a_2} \sigma_{|d c| a_3 \ldots a_n]} + \bm{g}_{c [a_1} \Cot_{a_2}{}^{d e} \sigma_{|d e|a_3 \ldots a_n]} \right) \right) \nonumber \\
		& \quad \quad + \tfrac{n-1}{2n} \left( - \tfrac{1}{2} (\nabla_{c} \Weyl_{[a_1 a_2}{}^{d e}) \sigma_{|d e|a_3 \ldots a_n]} + (n-1) \Weyl_{[a_1 a_2 | c}{}^{d} \nu_{d |a_3 \ldots a_n]} \right. \nonumber \\
		& \quad \quad \quad \left. + \Weyl_{c [a_1}{}^{d e} \mu_{|d e| a_2 \ldots a_n]} - \Weyl_{ [a_1 a_2}{}^{d e} \mu_{|d e c| a_3 \ldots a_n]}  \right)  \, , \label{eq:prl4}
	\end{align}
\end{subequations}
where
\begin{align}\label{eq:rho}
	\rho_{a_1 \ldots a_n} & = - \nabla_{[a_1} \nu_{a_2 \ldots a_{n}]} - \Rho_{[a_1}{}^{d} \sigma_{|d|a_2 \ldots a_{n}]} \in \mc{E}_{[a_1 \ldots a_n]}[n-1] \, .
\end{align}

The integrability condition for the existence of such a form is \cite[Lemma 3.1]{Gover2008}
\begin{multline}\label{eq:IC-CKYn}
	\Weyl_{a_1 a_2 c_1}{}^{d} \sigma_{d c_2 a_3 \ldots a_n} + \Weyl_{c_1 c_2 a_1}{}^{d} \sigma_{d a_2 a_3 \ldots a_n} \\
	+ \tfrac{n-2}{n} \bm{g}_{a_1 c_1} \left( \Weyl_{c_2 a_2}{}^{d e} \sigma_{d e a_3 \ldots a_n} - \Weyl_{a_2 a_3}{}^{d e} \sigma_{d e c_2 a_4 \ldots a_n} \right) = 0 \, ,
\end{multline}
where each of the tuples of indices $a_1 \ldots a_n$  and $c_1 c_2$ are skewed over. It is obtained by comparing $2 \nabla_{[c_1} \nabla_{c_2]} \sigma_{a_1 \ldots a_n} = - n \Riem_{c_1 c_2}{}^{d}{}_{[a_1} \sigma_{|d| a_2 \ldots a_n]}$ with the derivative of \eqref{eq:prl1} computed by means of \eqref{eq:prl2} and \eqref{eq:prl3}: the terms involving $\rho$ and $\Rho$ cancel identically.

\subsection{(Anti-)self-dual $n$-forms}
Next, we focus on the case where $\sigma$ is either self-dual or anti-self-dual. Following our convention \eqref{eq:Hodge_st_conv}, the Hodge duality operator on $n$-forms satisfies
\begin{align*}
	\star^2 \sigma & = (-1)^{n+q} \sigma \, .
\end{align*}
This means that:
\begin{itemize}
	\item When $n+q$ is even, $\mc{E}_{[a_1 \ldots a_n]}[w] = \mc{E}^+_{[a_1 \ldots a_n]}[w] \oplus \mc{E}^-_{[a_1 \ldots a_n]}[w]$ where $\mc{E}^+_{[a_1 \ldots a_n]}[w]$ and $\mc{E}^-_{[a_1 \ldots a_n]}[w]$ are the eigenbundles of $\star$ corresponding to the respective eigenvalues $+1$ and $-1$.
	\item When $n+q$ is odd, $\C \otimes \mc{E}_{[a_1 \ldots a_n]}[w] = \mc{E}^+_{[a_1 \ldots a_n]}[w] \oplus \mc{E}^-_{[a_1 \ldots a_n]}[w]$ where $\mc{E}^+_{[a_1 \ldots a_n]}[w]$ and $\mc{E}^-_{[a_1 \ldots a_n]}[w]$ are the eigenbundles of $\star$ corresponding to the respective eigenvalues $+\i$ and $-\i$.
\end{itemize}

For definiteness, we henceforth assume that $n+q$ is even, which is always true in split signature, i.e.\ $p=q=n$, so that the existence of real-valued self-dual and anti-self-dual $n$-forms is guaranteed. We shall restrict ourselves to the case where $\sigma_{a_1 \ldots a_n} \in \mc{E}_{[a_1 \ldots a_n]} [n+1]$ is either self-dual or anti-self-dual, i.e.\
\begin{equation*}
	\star \sigma_{a_1 \ldots a_n} = \tfrac{1}{n!} \sigma_{b_1 \ldots b_n} \bm{\varepsilon}^{b_1 \ldots b_n}{}_{a_1 \ldots a_n} = \pm \sigma_{a_1 \ldots a_n} \, .
\end{equation*}
In this case, we find that
\begin{align}\label{eq:mu*nu}
	\star \nu & = \pm (-1)^{n+1} \mu  \, , & \star \mu & = \pm (-1)^q \nu  \, ,
\end{align}
where $\mu_{a_1 \ldots a_{n+1}}$ and $\nu_{a_1 \ldots a_{n-1}}$ are defined by \eqref{eq:dsigma} and \eqref{eq:delsigma} respectively.

Let us take the trace of \eqref{eq:prl2} and solve for $\rho_{a_1\ldots a_n}$:
\begin{equation}
	\rho_{a_1 \ldots a_{n}} = \tfrac{1}{n} \nabla^{c} \mu_{c a_1 \ldots a_n} + \tfrac{1}{n} \Rho \sigma_{a_1 \ldots a_n} - \Rho_{[a_1}{}^{c} \sigma_{|c|a_2 \ldots a_n]} - \tfrac{n-1}{2n} \Weyl_{[a_1 a_2}{}^{c d} \sigma_{|c d|a_3 \ldots a_n]} \, . \label{eq:prl2Tr}
\end{equation}
Then taking the Hodge dual of this expression and comparing with \eqref{eq:rho}, we find
\begin{align*}
	(\star \rho)_{a_1 \ldots a_n} & = \mp \left(\rho_{a_1 \ldots a_n} + \tfrac{n-1}{2n} \Weyl_{[a_1 a_2}{}^{b c} \sigma_{|b c| a_3 \ldots a_n]} \right) \, .
\end{align*}
This proves:
\begin{lem}\label{lem:ASDrho}
	Suppose that $\star \sigma = \pm \sigma$ is a conformal Killing--Yano $n$-form. The weighted $n$-form $\rho_{a_1 \ldots a_n}$ defined by \eqref{eq:rho} splits into self-dual and anti-self-dual parts,
	\begin{align*}
		\rho_{a_1 \ldots a_n} & = \rho^{+}_{a_1 \ldots a_n} + \rho^{-}_{a_1 \ldots a_n} \, ,
	\end{align*}
	where
	\begin{align*}
		\rho^{\pm}_{a_1 \ldots a_n} & = - \tfrac{n-1}{4n} \Weyl_{[a_1 a_2}{}^{b c} \sigma_{|b c| a_3 \ldots a_n]} \, , &
		\rho^{\mp}_{a_1 \ldots a_n} & = \rho_{a_1 \ldots a_n} + \tfrac{n-1}{4n} \Weyl_{[a_1 a_2}{}^{b c} \sigma_{|b c| a_3 \ldots a_n]} \, .
	\end{align*}
\end{lem}

Next, we take the covariant derivative of the expression for $\rho^\mp$ so that using equation \eqref{eq:prl1}, we arrive at
\begin{multline*}
	\nabla_{c} \rho^{\mp}_{a_1 \ldots a_n} = \nabla_{c} \rho_{a_1 \ldots a_n} + \tfrac{n-1}{4n} \left( \left( \nabla_{c} \Weyl_{[a_1 a_2}{}^{d e} \right) \sigma_{|d e| a_3 \ldots a_n]} \right. \\
	\left. + \Weyl_{[a_1 a_2}{}^{d e} \mu_{|d e c| a_3 \ldots a_n]} + 2 \Weyl_{[a_1 a_2| c}{}^{d} \nu_{d| a_3 \ldots a_n]} + (n-2) \bm{g}_{c [a_1} \Weyl_{a_2 a_3}{}^{d e} \nu_{|d e| a_4 \ldots a_n]} \right) \, .
\end{multline*}
In particular, we may modify our original $\rho$ into $\rho^\mp$. Substituting this expression into the prolongation equation \eqref{eq:prl4} leads to:
\begin{prop}\label{prop:prol_CKYnASD}
	Let $(M,\mbf{c})$ be a conformal manifold of signature $(p,q)$ where $p+q=2n$ and $n+q$ is even. There is a one-to-one correspondence between (anti-)self-dual solutions to the conformal Killing--Yano equation on $n$-forms and solutions to the following system of differential equations on $\sigma^\pm_{a_1 \ldots a_n} \in \mc{E}^\pm_{[a_1 \ldots a_n]}[n+1]$, $\nu_{a_1 \ldots a_{n-1}} \in \mc{E}_{[a_1 \ldots a_{n-1}]}[n-1]$ and $\rho^\mp_{a_1 \ldots a_n} \in \mc{E}^\mp_{[a_1 \ldots a_n]}[n-1]$:
	\begin{subequations}\label{eq:prlN}
		\begin{align}
			\nabla_{c} \sigma^\pm_{a_1 \ldots a_n} & = \mu_{c a_1 \ldots a_n} + n \bm{g}_{c [a_1} \nu_{a_2 \ldots a_n]} \, , \label{eq:prlN1} \\
			\nabla_{c} \nu_{a_1 \ldots a_{n-1}} & = - \rho^\mp_{c a_1 \ldots a_{n-1}} - \Rho_{c}{}^{d} \sigma^\pm_{d a_1 \ldots a_{n-1}} \nonumber \\
			& \qquad  + \tfrac{n-1}{4n^2}\left( 2 (n-1) \Weyl_{c [a_1}{}^{d e} \sigma^\pm_{|d e| a_2 \ldots a_{n-1}]} - (n-2) \Weyl_{[a_1 a_2}{}^{d e} \sigma^\pm_{|d e c| a_3 \ldots a_{n-1}]} \right) \, , \label{eq:prlN3} \\
			\nabla_{c} \rho^\mp_{a_1 \ldots a_n} & = n \Rho_{c [a_1} \nu_{a_2 \ldots a_n]} - \Rho_{c}{}^{d} \mu_{d a_1 a_2 \ldots a_n} - \Cot_{[a_1|c}{}^{d} \sigma^\pm_{d|a_2 \ldots a_n]} - \tfrac{n-1}{n} \Cot^{d}{}_{c [a_1} \sigma^\pm_{|d|a_2 \ldots a_n]} \nonumber \\
			& \quad + \tfrac{n-1}{2n} \left( \Cot^{d}{}_{[a_1 a_2} \sigma^\pm_{|d c| a_3 \ldots a_n]} + \bm{g}_{c [a_1} \Cot_{a_2}{}^{d e} \sigma^\pm_{|d e|a_3 \ldots a_n]} \right) \nonumber \\
			& \quad \quad + \tfrac{n-1}{2n} \left( n  \Weyl_{[a_1 a_2 | c}{}^{d} \nu_{d |a_3 \ldots a_n]} + \tfrac{n-2}{2}  \bm{g}_{c [a_1} \Weyl_{a_2 a_3}{}^{d e} \nu_{|d e|a_4 \ldots a_n]} \right) \nonumber \\
			& \quad \quad \quad + \tfrac{n-1}{2n} \left( \Weyl_{c [a_1}{}^{d e} \mu_{|d e| a_2 \ldots a_n]} - \tfrac{1}{2} \Weyl_{ [a_1 a_2}{}^{d e} \mu_{|d e c| a_3 \ldots a_n]}  \right)  \, , \label{eq:prlN4}
		\end{align}
	\end{subequations}
	where $\mu = \pm (-1)^{n+1} \star \nu$.
\end{prop}

\begin{rem}
	Equivalently, we could replace \eqref{eq:prlN3} by its Hodge dual:
	\begin{multline}
		\nabla_{c} \mu_{a_1 \ldots a_{n+1}}  = (n+1) \left( \bm{g}_{c [a_1} \rho^\mp_{a_2 \ldots a_{n+1}]} - \Rho_{c [a_1} \sigma^\pm_{a_2 \ldots a_{n+1}]} \right. \\
		\left. - \tfrac{n-1}{4n} \bm{g}_{c [a_1}\Weyl_{a_2 a_3}{}^{d e} \sigma^\pm_{|d e| a_4 \ldots a_{n+1}]} - \tfrac{1}{2} \Weyl_{[a_1 a_2 |c}{}^{d} \sigma^\pm_{d|a_3 \ldots a_{n+1}]} \right) \, . \label{eq:prlN2}
	\end{multline}
\end{rem}

\begin{rem}
	Using equations \eqref{eq:prl3} and \eqref{eq:prl2Tr} together with Lemma \ref{lem:ASDrho}, or alternatively, equations \eqref{eq:prlN3} and \eqref{eq:prlN2}, we find
	\begin{align*}
		\nabla_{[c} \nu_{a_1 \ldots a_{n-1}]} & = - \rho^\mp_{c a_1 \ldots a_{n-1}} - \Rho_{[c}{}^{d} \sigma^\pm_{|d| a_1 \ldots a_{n-1}]} + \tfrac{n-1}{4n} \Weyl_{[c a_1}{}^{d e} \sigma^\pm_{|d e| a_2 \ldots a_{n-1}]} \, , \\
		\nabla^{c} \mu_{c a_2 \ldots a_{n+1}} & = n \rho^\mp_{a_2 \ldots a_{n+1}} - \Rho \sigma^\pm_{a_2 \ldots a_{n+1}} + n \Rho_{[a_2|}{}^{c} \sigma^\pm_{c|a_3 \ldots a_{n+1}]} + \tfrac{n-1}{4} \Weyl_{[a_2 a_3}{}^{b c} \sigma^\pm_{|b c| a_4 \ldots a_{n+1}]} \, .
	\end{align*}
	Taking the (anti-)self-dual parts of these, we derive expressions for $\rho^\mp_{a_1 \ldots a_{n}}$:
	\begin{subequations}\label{eq:Lapsig}
		\begin{align}
			\rho^\mp_{a_1 a_2 \ldots a_{n}} & = \left( \tfrac{1}{n} \nabla^{c} \mu_{c a_1 \ldots a_n} - \Rho_{[a_1}{}^{c} \sigma^\pm_{|c|a_2 \ldots a_n]} \right)_\mp \, , \\
			\rho^\mp_{a_1 a_2 \ldots a_{n}} & = \left( - \nabla_{[a_1} \nu_{a_2 \ldots a_{n}]} - \Rho_{[a_1|}{}^{c} \sigma^\pm_{c |a_2 \ldots a_{n}]} \right)_\mp \, .
		\end{align}
	\end{subequations}
\end{rem}

\begin{rem}\label{rem:CKYtrans}
	We note that under a conformal change of metrics, we have the corresponding transformations of the above tensors:
	\begin{subequations}\label{eq:CKYtrans}
	\begin{align}
		\wh{\sigma}^\pm_{a_1 \ldots a_n} & = \sigma^\pm_{a_1 \ldots a_n} \, , \\
		\wh{\mu}_{a_1 \ldots a_{n+1}} & = \mu_{a_1 \ldots a_{n+1}} + (n+1) \Upsilon_{[a_1} \sigma^\pm_{a_2 \ldots a_{n+1}]} \, , \\
		\wh{\nu}_{a_1 \ldots a_{n-1}} & = \nu_{a_1 \ldots a_{n-1}} + \Upsilon^{b} \sigma^\pm_{b a_1 \ldots a_{n-1}} \, , \\
		\wh{\rho}^\mp_{a_1 \ldots a_{n}} & = \rho^\mp_{a_1 \ldots a_{n}} - n \Upsilon_{[a_1} \nu_{a_2 \ldots a_{n}]} + \Upsilon^{b} \mu_{b a_1 \ldots a_{n}} - n \Upsilon_{[a_1} \Upsilon^{b} \sigma^\pm_{|b|a_2 \ldots a_{n}]} + \tfrac{1}{2} \Upsilon_{b} \Upsilon^{b} \sigma^\pm_{a_1 a_2 \ldots a_{n}} \, .
	\end{align}
	\end{subequations}
	The system \eqref{eq:prlN} is invariant under these.
\end{rem}

\subsection{Relation to twistor two-spinors}
At present, we relate (anti-)self-dual conformal Killing--Yano $n$-forms to twistor two-spinors. In fact, we shall identify the prolongation equations \eqref{eq:TwSp2prol} of the twistor two-spinor equation to those \eqref{eq:prlN} of the conformal Killing--Yano equation. With no loss of generality, we deal with the negative chirality case only.

We let $\sigma^{\mbf{A} \mbf{B}} \in \mc{E}^{(\mbf{A} \mbf{B})}_\circ$, and let $\nu^{\mbf{A} \mbf{B}'} \in \mc{E}^{\mbf{A} \mbf{B}'}_\circ[-1]$ and $\rho^{\mbf{A}' \mbf{B}'} \in \mc{E}^{(\mbf{A}' \mbf{B}')}_\circ[-2]$ be given by \eqref{eq:nu_def} and \eqref{eq:rho_def} respectively. Then letting
\begin{subequations}\label{eq:irred_spinor_n}
	\begin{align}
		\sigma^-_{a_1 \ldots a_n} & := \gamma^{(n)}_{a_1 \ldots a_n \mbf{B}\mbf{C}} \sigma^{\mbf{B}\mbf{C}} \in \mc{E}^-_{[a_1 \ldots a_n]}[n+1] \, , \label{eq:sp->form1}
	\end{align}
	we find that
	\begin{align}
		\nu_{a_1 \ldots a_{n-1}} & := (-1)^{n-1} \gamma^{(n-1)}_{a_1 \ldots a_{n-1} \mbf{B}\mbf{C}'} \nu^{\mbf{B}\mbf{C}'} \in \mc{E}_{[a_1 \ldots a_{n-1}]}[n-1] \, , \label{eq:sp->form3} \\
		\mu_{a_1 \ldots a_{n+1}} & := (-1)^{n+1} \gamma^{(n+1)}_{a_1 \ldots a_{n+1} \mbf{B}\mbf{C}'} \nu^{\mbf{B}\mbf{C}'} \in \mc{E}_{[a_1 \ldots a_{n+1}]}[n+1] \, , \label{eq:sp->form2} \\
		\rho^{+}_{a_1 \ldots a_{n}} & := (-1)^n \gamma^{(n)}_{a_1 \ldots a_n \mbf{B}'\mbf{C}'} \rho^{\mbf{B}'\mbf{C}'} \in \mc{E}^+_{[a_1 \ldots a_n]}[n-1] \, , \label{eq:sp->form4}
	\end{align}
\end{subequations}
are given by \eqref{eq:delsigma}, \eqref{eq:dsigma} and \eqref{eq:Lapsig} respectively. As expected, both $\nu_{a_1 \ldots a_{n-1}}$ and its Hodge dual $\star \nu_{a_1 \ldots a_{n+1}}$ can be encoded as a single spinor $\nu^{\mbf{A} \mbf{B}'}$ of conformal weight $-1$, and with these normalisations, \eqref{eq:mu*nu} holds with the lower sign.

\begin{lem}\label{lem:twsp-CKY}
	There is a one-to-one correspondence between positive, resp.\ negative, chiral solutions to the valence-two twistor spinor equation and self-dual, resp.\ anti-self-dual, solutions to the conformal Killing--Yano equation.
\end{lem}

\begin{proof}	
	We first note that for any $\nu^{\mbf{A} \mbf{B}'} \in \mc{E}^{\mbf{A} \mbf{B}'}_\circ[-1]$, we have that
	\begin{equation}\label{eq:twsp2-CKY}
		\gamma_a{}^{\mbf{B}}{}_{\mbf{D}'} \nu^{\mbf{C} \mbf{D}'} \gamma^{(n)}_{b_1 \ldots b_n \mbf{B} \mbf{C}} = - \mu_{a b_1 \ldots b_n} - n \bm{g}_{a [b_1} \nu_{b_2 \ldots b_n]} \, ,
	\end{equation}
	where $\nu_{a_1 \ldots a_{n-1}}$ and $\mu_{a_1 \ldots a_{n+1}}$ are defined by \eqref{eq:sp->form3} and \eqref{eq:sp->form2} respectively.
	
	Now suppose $\sigma^{\mbf{A} \mbf{B}} \in \mc{E}^{(\mbf{A} \mbf{B})}_\circ$ satisfies the twistor equation \eqref{eq:twsp2} with $\nu^{\mbf{A} \mbf{B}'} := \tfrac{1}{n+1} \slashed{\nabla}{}^{\mbf{B}'}{}_{\mbf{C}} \sigma^{\mbf{C} \mbf{A}} \in \mc{E}_\circ^{\mbf{A} \mbf{B}'}[-1]$. Contracting \eqref{eq:twsp2} with $\gamma^{(n)}_{b_1 \ldots b_n \mbf{B} \mbf{C}}$ and using \eqref{eq:twsp2-CKY} yields the conformal Killing--Yano equation \eqref{eq:CKY_n-form} for $\sigma^-_{a_1 \ldots a_n}$, with $\nu_{a_1 \ldots a_{n-1}}$ and $\mu_{a_1 \ldots a_{n+1}}$ given by \eqref{eq:sp->form3} and \eqref{eq:sp->form2}.
	
	Conversely, suppose that $\sigma^-_{a_1 \ldots a_n}$ is an anti-self-dual $n$-form that satisfies the conformal Killing--Yano equation \eqref{eq:CKY_n-form} with $\mu_{a_1 \ldots a_{n+1}}$ and $\nu_{a_1 \ldots a_{n-1}}$ given by \eqref{eq:dsigma} and \eqref{eq:delsigma} respectively, and such that \eqref{eq:mu*nu} holds. Since these tensors are irreducible, they can be uniquely expressed by spinor fields $\sigma^{\mbf{A} \mbf{B}} \in \mc{E}^{(\mbf{A} \mbf{B})}_\circ$ and $\nu^{\mbf{A} \mbf{B}'} \in \mc{E}_\circ^{\mbf{A} \mbf{B}'}[-1]$ such that \eqref{eq:sp->form1}, \eqref{eq:sp->form3} and \eqref{eq:sp->form2} hold. We note that this implies \eqref{eq:twsp2-CKY}. We then observe that
	\begin{align*}
		\left( \nabla_a\sigma^{\mbf{B} \mbf{C}} + \gamma_a{}^{\mbf{B}}{}_{\mbf{D}'} \nu^{\mbf{C} \mbf{D}'} \right) \gamma^{(k)}_{b_1 \ldots b_{k} \mbf{B} \mbf{C}} & = 0 \, , & \mbox{for $k \equiv n \pmod{4}$, $k < n$,}
	\end{align*}
	by the irreducibility of $\sigma^{\mbf{A} \mbf{B}}$ and $\nu^{\mbf{A} \mbf{B}'}$, and
	\begin{align*}
	\left( \nabla_a\sigma^{\mbf{B} \mbf{C}} + \gamma_a{}^{\mbf{B}}{}_{\mbf{D}'} \nu^{\mbf{C} \mbf{D}'} \right) \gamma^{(n)}_{b_1 \ldots b_{n} \mbf{B} \mbf{C}} & = \nabla_{a} \sigma^-_{b_1 \ldots b_n} - \mu_{a b_1 \ldots b_n} - n \bm{g}_{a [b_1} \nu_{b_2 \ldots b_n]} = 0 \, ,
	\end{align*}
	since $\sigma^{-}_{a_1 \ldots a_n}$ satisfies the conformal Killing--Yano equation by assumption. It thus immediately follows that $\sigma^{\mbf{A}\mbf{B}}$ satisfies \eqref{eq:twsp2}.
	
	The opposite chirality case follows the same lines.
\end{proof}

Since the valence-two twistor equation and the conformal Killing--Yano equation on (anti-)self-dual $n$-forms are equivalent, their respective prolongations can be identified by means of the Cartan maps \eqref{eq:Cartan_maps}, as we shall soon proceed to show. We shall need the following identities, which can be deduced from \cite[equations (B.52a), (B.52b), (B.55b) and (B.55c)]{Penrose1986}:
\begin{align*}
	\gamma_{c d}{}^{\mbf{B}}{}_{\mbf{E}} \gamma^{(n+1)}_{a_1 \ldots a_{n+1} \mbf{B} \mbf{C}'} & =
	\begin{cases}
		- \gamma^{(2)}_{c d \mbf{E} \mbf{B}} \gamma_{a_1 \ldots a_{n+1}}{}^{\mbf{B}}{}_{\mbf{C}'}  & \mbox{for $n$ even,} \\
		- \gamma^{(2)}_{c d \mbf{E} \mbf{B}'} \gamma_{a_1 \ldots a_{n+1}}{}^{\mbf{B}'}{}_{\mbf{C}'} & \mbox{for $n$ odd,}
	\end{cases} \\
	\gamma_{c}{}^{\mbf{B}'}{}_{\mbf{E}} \gamma^{(n)}_{a_1 \ldots a_{n} \mbf{B}' \mbf{C}'} & =
	\begin{cases}
		- \gamma^{(1)}_{c \mbf{E} \mbf{B}'} \gamma_{a_1 \ldots a_{n}}{}^{\mbf{B}'}{}_{\mbf{C}'}  & \mbox{for $n$ even,} \\
		- \gamma^{(1)}_{c \mbf{E} \mbf{B}} \gamma_{a_1 \ldots a_{n}}{}^{\mbf{B}}{}_{\mbf{C}'} & \mbox{for $n$ odd.}
	\end{cases}
\end{align*}
In the identities below, $a$ denotes the index of the covariant derivative, and $b_1 \ldots b_n$ are skew-symmetrised.
\begin{itemize}
	\item First, the equivalence between \eqref{eq:TwSp2prol0} and \eqref{eq:prlN1} was already established in Lemma \ref{lem:twsp-CKY}.
	\item Next, contracting \eqref{eq:TwSp2prol1} with $(-1)^{n-1} \gamma^{(n-1)}_{b_1 \ldots b_{n-1} \mbf{B} \mbf{C}'}$ and using the identities
	\begin{align*}
		(-1)^{n-1} \gamma_{a}{}^{\mbf{B}}{}_{\mbf{D}'} \rho^{\mbf{C}'\mbf{D}'} \gamma^{(n-1)}_{b_1 \ldots b_{n-1} \mbf{B} \mbf{C}'} & = \rho^+_{a b_1 \ldots b_{n-1}} \, , \\
		(-1)^{n-1} \Rho_{a c} \gamma^{c \mbf{C}'}{}_{\mbf{D}} \sigma^{\mbf{B}\mbf{D}} \gamma^{(n-1)}_{b_1 \ldots b_{n-1} \mbf{B} \mbf{C}'} & = \Rho_{a}{}^{d} \sigma^-_{d b_1 \ldots b_{n-1}} \, , \\
		(-1)^{n-1} (\Weyl \circ \sigma)_{a}^{\mbf{C}' \mbf{B}} \gamma^{(n-1)}_{b_1 \ldots b_{n-1} \mbf{B} \mbf{C}'} & = - 2(n-1) \Weyl_{a[b_1}{}^{d_1 d_2} \sigma^-_{|d_1 d_2|b_2 \ldots b_{n-1}]} \, , \\
		(-1)^{n-1} \gamma_{a}{}^{\mbf{C}'}{}_{\mbf{D}} (\Weyl \bullet \sigma)^{\mbf{B} \mbf{D}} \gamma^{(n-1)}_{b_1 \ldots b_{n-1} \mbf{B} \mbf{C}'} & = 4 (n-1) \left( 2 \Weyl_{a [b_1}{}^{d_1 d_2} \sigma^-_{|d_1 d_2|b_2 \ldots b_{n-1}]} \right. \nonumber \\
		& \qquad \qquad \left. + (n-2) \Weyl_{[b_1 b_2}{}^{d_1 d_2} \sigma^-_{|d_1 d_2 a| b_3 \ldots b_{n-1}]} \right) \, ,
	\end{align*}
	establishes the equivalence between \eqref{eq:TwSp2prol1} and \eqref{eq:prlN3}.
	\item Finally, contracting \eqref{eq:TwSp2prol2} with $(-1)^n \gamma^{(n)}_{b_1 \ldots b_{n} \mbf{B}' \mbf{C}'}$ and using the identities
	\begin{align*}
		(-1)^{n} \Rho_{a c} \gamma^{c \mbf{B}'}{}_{\mbf{D}} \nu^{\mbf{D}\mbf{C}'} \gamma^{(n)}_{b_1 \ldots b_n \mbf{B}' \mbf{C}'} & = - n \Rho_{a [b_1} \nu_{b_2 \ldots b_n]} + \Rho_{a}{}^{d} \mu_{d b_1 \ldots b_n} \, , \\
		(-1)^{n} (\Cot \diamond \sigma)^{\mbf{B}' \mbf{C}'}_{a} \gamma^{(n)}_{b_1 \ldots b_n \mbf{B}' \mbf{C}'} & = - n \left( \Cot_{[b_1|a}{}^{d} \sigma^-_{d|b_2 \ldots b_{n}]} + \Cot^{d}{}_{a[b_1} \sigma^-_{|d|b_2 \ldots b_{n}]} \right) \, , \\
		(-1)^{n} \gamma_{a}{}^{\mbf{B}'}{}_{\mbf{F}} (\Cot \bullet \sigma)^{\mbf{C}' \mbf{F}} \gamma^{(n)}_{b_1 \ldots b_n \mbf{B}' \mbf{C}'} & = 2n (n-1) \left( \Cot^{d}{}_{[b_1 b_2} \sigma^-_{|d a| b_3 \ldots b_n]} + \bm{g}_{a [b_1} \Cot_{b_2}{}^{d_1 d_2} \sigma^-_{|d_1 d_2| b_3 \ldots b_n]} \right) \nonumber \\
		& \qquad + 4n \Cot^{d}{}_{a [b_1} \sigma^-_{|d| b_2 \ldots b_n]} \, , \\
		(-1)^{n} (\Weyl \circ \nu)_{a}^{\mbf{B}' \mbf{C}'} \gamma^{(n)}_{b_1 \ldots b_n \mbf{B}' \mbf{C}'} & = - 2n (n-1) \Weyl_{[b_1 b_2|a}{}^{d} \nu_{d| b_3 \ldots b_{n}]} - 2n \Weyl_{a [b_1}{}^{d_1 d_2} \mu_{|d_1 d_2| b_2 \ldots b_{n}]} \, , \\
		(-1)^{n} \gamma_{a}{}^{\mbf{B}'}{}_{\mbf{F}}   (\Weyl \bullet \nu)^{\mbf{F} \mbf{C}'} \gamma^{(n)}_{b_1 \ldots b_n \mbf{B}' \mbf{C}'} & = - 4n (n-1)(n-2) \bm{g}_{a [b_1} \Weyl_{b_2 b_3}{}^{d_1 d_2} \nu_{|d_1 d_2| b_4 \ldots b_{n}]} \nonumber   \\
		& \qquad   + 4 n \left( 2 \Weyl_{a [b_1}{}^{d_1 d_2} \mu_{|d_1 d_2|b_2 \ldots b_{n}]} + (n-1) \Weyl_{[b_1 b_2}{}^{d_1 d_2} \mu_{|d_1 d_2 a| b_3 \ldots b_{n}]} \right) \, ,
	\end{align*}
	establishes the equivalence between \eqref{eq:TwSp2prol2} and \eqref{eq:prlN4}.
\end{itemize}

\begin{rem}
	Alternatively, we may contract \eqref{eq:TwSp2prol1} with $(-1)^{n+1} \gamma^{(n+1)}_{b_1 \ldots b_{n+1} \mbf{B} \mbf{C}'}$ to show that \eqref{eq:TwSp2prol1} is equivalent to \eqref{eq:prlN2}.
\end{rem}

We can play the same game regarding the integrability condition \eqref{eq:IC_TwSp2} for the existence of a twistor two-spinor, which reads
\begin{equation*}
	(\Weyl \cdot \sigma)_{a_1 a_2}^{(\mbf{B} \mbf{C})} - \tfrac{1}{n} \gamma_{[a_1}{}^{(\mbf{B}}{}_{\mbf{E}'} (\Weyl \circ \sigma)_{a_2]}^{|\mbf{E}'| \mbf{C})} - \tfrac{1}{4n^2} \gamma_{a_1 a_2}{}^{(\mbf{B}}{}_{\mbf{E}} (\Weyl \bullet \sigma)^{\mbf{C}) \mbf{E}} = 0 \, .
\end{equation*}
Under the Cartan map $\gamma^{(n)}_{b_1 \ldots b_n \mbf{B} \mbf{C}}$ it becomes $-2(n-1)$ times the left-hand side of the integrability condition \eqref{eq:IC-CKYn}, with $(c_1 c_2)$ renamed $(a_1 a_2)$ and $(a_1 \ldots a_n)$ renamed $(b_1 \ldots b_n)$, thanks to the identities:
\begin{align*}
	(\Weyl \cdot \sigma)_{a_1 a_2}^{\mbf{B} \mbf{C}} \gamma^{(n)}_{b_1 \ldots b_n \mbf{B} \mbf{C}} & = - 2 n \Weyl_{a_1 a_2 b_1}{}^{d} \sigma^-_{d b_2 \ldots b_n} \, , \\
	\gamma_{[a_1}{}^{\mbf{B}}{}_{\mbf{E}'} (\Weyl \circ \sigma)_{a_2]}^{\mbf{E}' \mbf{C}} \gamma^{(n)}_{b_1 \ldots b_n \mbf{B} \mbf{C}} & = 2 n(n-1) \Weyl_{b_1 b_2 a_1}{}^{d} \sigma^-_{d a_2 b_3 \ldots b_n} - 2 n \Weyl_{a_1 a_2 b_1}{}^{d} \sigma^-_{d b_2 \ldots b_n} \nonumber \\
	& \qquad \qquad
	+ 2n (n-1) \bm{g}_{b_1 a_1} \Weyl_{a_2 b_2}{}^{d e} \sigma^-_{d e b_3 \ldots b_n} \, , \\
	\gamma_{a_1 a_2}{}^{\mbf{B}}{}_{\mbf{E}} (\Weyl \bullet \sigma)^{\mbf{C} \mbf{E}} \gamma^{(n)}_{b_1 \ldots b_n \mbf{B} \mbf{C}} & = - 8 n (n-1) (n-2) \bm{g}_{b_1 a_1} \Weyl_{b_2 b_3}{}^{d e} \sigma^-_{d e a_2 b_4 \ldots b_n} \nonumber  \\
	& \qquad \qquad - 16 n (n-1) \bm{g}_{b_1 a_1} \Weyl_{a_2 b_2}{}^{d e} \sigma^-_{d e b_3 \ldots b_n} \, ,
\end{align*}
where each of the tuples of indices $b_1 \ldots b_n$  and $a_1 a_2$ are skewed over.

We finally note that equations \eqref{eq:CKYtrans} are the images under the Cartan maps of the transformation rules \eqref{eq:trans_twsp}.

\subsection{Conformal Killing--Yano $n$-forms on Patterson--Walker geometries}\label{sec:CKYn_PW}
We can now return to the Patterson--Walker construction of Section \ref{sec:PW}, whose notation we shall follow, and make contact with the results of Section \ref{sec:met} in terms of anti-self-dual conformal Killing--Yano $n$-forms.

In the light of the bundle isomorphism $\wt{\mc{E}}^{(\mbf{A}\mbf{B})}_\circ \cong \wt{\mc{E}}_{[a_1 \ldots a_n]}^-[n+1]$, we may identify $\bigodot^2 \Ima \chi^{\mbf{A}}_a$ as a subbundle of $\wt{\mc{E}}_{[a_1 \ldots a_n]}^-[n+1]$. Explicitly, the valence-two spinor $\wt{\sigma}^{\mbf{A}\mbf{B}}$ given by \eqref{eq:sigAB} yields the anti-self-dual $n$-form
\begin{equation*}
	\wt{\sigma}_{a_1 \ldots a_n} = n \delta_{[a_1 |B|} \delta_{a_2}^{A_2} \ldots  \delta_{a_n]}^{A_n} \bm{\varepsilon}_{C A_2 \ldots A_n} \wt{\sigma}^{B C} \, ,
\end{equation*}
where $\bm{\varepsilon}_{A_1 A_2 \ldots A_n}$ is the pullback of the weighted volume form from $(M,\mbf{p})$ to $(\wt{M},\mbf{c})$, and $\wt{\sigma}^{B C} \in \wt{\mc{E}}^{(B C)}[-2]$. With this identification, we immediately obtain the following corollary to Theorem \ref{thm:met}:
\begin{cor}\label{cor:CKYn_PW}
A projective manifold $(M,\mbf{p})$ is metrisable if and only if its conformal Patterson--Walker space $(\wt{M},\mbf{c})$ admits a non-degenerate anti-self-dual conformal Killing--Yano $n$-form $\wt{\sigma}$ satisfying the eigenvalue equation $\mathsterling_k \wt{\sigma}=-(n-1) \wt{\sigma}$ and the curvature condition
	\begin{align*}
		\wt{\Weyl}_{[a_1 a_2}{}^{c d} \wt{\sigma}_{|c d|a_3 \ldots a_n]} & = 0 \, .
	\end{align*}
\end{cor}

	\printbibliography
	
\end{document}